\documentclass[11pt,a4paper]{article}
\usepackage[a4paper,margin=2.6cm]{geometry}
\usepackage[T1]{fontenc}
\usepackage{lmodern}
\usepackage{amsmath,amssymb,amsthm,mathtools}
\usepackage{authblk,enumitem}
\usepackage[marginal]{footmisc}
\usepackage{microtype}
\usepackage[hidelinks,bookmarksnumbered]{hyperref}
\hypersetup{pdftitle={The Lov\'asz--Simonovits conjecture on minimum clique counts},
 pdfauthor={Jianfeng Hou, Caiyun Hu, Hezhi Wang}}
\newcommand{\authoremail}[2]{\mbox{\href{mailto:#1}{#1} (#2)}}

\setlist{topsep=3pt,itemsep=3pt,parsep=0pt,leftmargin=*}
\setlist[enumerate,1]{label=\textup{(\arabic*)},ref=\arabic*}
\newtheorem{theorem}{Theorem}[section]
\newtheorem{lemma}[theorem]{Lemma}
\newtheorem{claim}[theorem]{Claim}
\newtheorem{corollary}[theorem]{Corollary}
\newtheorem{proposition}[theorem]{Proposition}
\newtheorem{conjecture}[theorem]{Conjecture}
\allowdisplaybreaks[1]
\title{\bfseries The Lov\'asz--Simonovits conjecture on minimum clique counts}
\author[1]{Jianfeng Hou}
\author[1]{Caiyun Hu}
\author[1]{Hezhi Wang}
\affil[1]{Center for Discrete Mathematics, Fuzhou University, Fujian, China}
\date{December 25, 2026}

\begin{document}
\maketitle
\begingroup
\renewcommand{\thefootnote}{}
\footnotetext[0]{\raggedright\textit{E-mail addresses:}
  \authoremail{jfhou@fzu.edu.cn}{J.~Hou},
  \authoremail{hucaiyun.fzu@gmail.com}{C.~Hu},
  \authoremail{wanghezhi128@gmail.com}{H.~Wang}.}
\endgroup

\begin{abstract}
We establish an exact counterpart of the clique density theorem,
thereby proving the Lov\'asz--Simonovits conjecture.
We determine the minimum number of $r$-cliques in a graph
with $n$ vertices and $e$ edges for all $n$ when $r=3$ and for all
sufficiently large $n$ when $r\geq4$ is fixed, uniformly over
$0\leq e\leq\binom{n}{2}$.
Moreover, we characterise all extremal graphs whenever the minimum is
positive and extend our results to a range in which $r$ may grow with $n$.
The key ingredient is a sharp structural inequality
that captures the integer constraints of triangle minimisation.
By controlling the logarithmic coefficients of independence
polynomials in terms of the same structural quantity,
we establish a connection between exact triangle minimisation
and extremal problems for larger cliques.
\end{abstract}
\smallskip

\begingroup
\setlength{\parskip}{0pt}
\par
\endgroup

\section{Introduction}\label{sec:intro}

\subsection{From asymptotic clique density to exact extremal theory}

A fundamental problem in extremal graph theory is to determine the minimum
number of copies of a fixed graph $H$ in a host graph of prescribed order and size.
The clique density theorem~\cite{Razborov, Nikiforov, Reiher} provides an asymptotic solution
when $H$ is a clique. The corresponding exact extremal problem,
however, involves integer constraints that are invisible in the asymptotic theory.
We resolve this problem by establishing a sharp structural inequality
that governs triangle minimisation and, through the independence polynomial
of the complement, controls higher-order clique counts.

All graphs are finite and simple. For a graph $G$, let
$v(G)=|V(G)|$ and $e(G)=|E(G)|$ denote its \emph{order}
and \emph{size}, respectively.
A graph with $n$ vertices and $e$ edges is called
an \emph{$(n,e)$-graph}.
For an integer $r\geq2$, let $K_r$ denote the complete graph
of order $r$ and $N_r(G)$ the number of unlabelled copies
of $K_r$ in $G$.
For integers $r\geq3$, $n\geq1$ and $0\leq e\leq\binom n2$,
the famous \emph{Erd\H{o}s--Rademacher problem}
(see~\cite{LPS,LP}) asks to determine
\[
 g_r(n,e)=\min\{N_r(G):G\text{ is an }(n,e)\text{-graph}\}.
\]
A graph attaining this minimum is called \emph{extremal}.

The problem originates in an unpublished theorem of
Rademacher from 1941 (see~\cite{Erdos}), which states that $g_3(n,\lfloor n^2/4\rfloor+1)=\lfloor n/2\rfloor$ for
$n\geq3$.  By Tur\'an's theorem~\cite{Turan}, $g_r(n,e)=0$ if and only if
$e\leq t_{r-1}(n)$, where $t_{r-1}(n)$ denotes the size of the balanced complete $(r-1)$-partite graph $T_{r-1}(n)$ on $n$ vertices
(called the \emph{Tur\'an graph}). We thus focus on the range $e>t_{r-1}(n)$.

The asymptotic version of this problem, commonly referred to
as the clique density problem, has played a central role
in the development of extremal graph theory. For $p\in[0,1]$, the \emph{clique density function} is
\begin{equation}\label{eq:clique-density-function}
 \phi_r(p)=\inf\left\{
 \liminf_{j\to\infty}\frac{r!N_r(G_j)}{v(G_j)^r}:
 v(G_j)\to\infty,\ \frac{2e(G_j)}{v(G_j)^2}\to p
 \right\},
\end{equation}
where the infimum ranges over graph sequences. Following early work of Goodman~\cite{Goodman}, Nordhaus and
Stewart~\cite{NordhausStewart}, and Bollob\'as~\cite{Bollobas},
Lov\'asz and Simonovits~\cite{LS1,LS2} conjectured an explicit
formula for $\phi_r$. It was established by Razborov~\cite{Razborov}
for $r=3$, by Nikiforov~\cite{Nikiforov} for $r=4$, and by
Reiher~\cite{Reiher} in general.

\begin{theorem}[Clique density theorem]\label{thm:clique-density}
Let $r\geq3$ and $0<p<1$. Let $\ell\geq2$ satisfy
$1-1/(\ell-1)<p\leq1-1/\ell$, and let $a\geq b>0$ satisfy
$(\ell-1)a+b=1$ and $(\ell-1)a^2+b^2=1-p$. Then
\begin{equation}\label{eq:continuous-clique-count}
 \phi_r(p)=r!\left(\binom{\ell-1}{r}a^r+
 \binom{\ell-1}{r-1}a^{r-1}b\right),
\end{equation}
with $\phi_r(0)=0$, $\phi_r(1)=1$ and the convention
$\binom us=0$ for integers $u\geq0$ and $s\notin\{0,\ldots,u\}$.
\end{theorem}

The bound in \eqref{eq:continuous-clique-count} is attained
asymptotically by complete $\ell$-partite graphs with part proportions
$a,\ldots,a,b$. Replacing each vertex of an $(n,e)$-graph $G$ by an
independent set of size $m$ and each edge by a complete bipartite graph
preserves homomorphism densities, so
\begin{equation}\label{eq:finite-density-bound}
 N_r(G)\geq\frac{n^r}{r!}\phi_r(2e/n^2).
\end{equation}
The corresponding stability theory was established for triangles by
Pikhurko and Razborov~\cite{PR} and for all fixed clique orders by
Kim, Liu, Pikhurko and Sharifzadeh~\cite{KLPS}.

The continuous bound does not determine the integer part sizes or the
distribution of deleted edges; stability determines the structure only
up to $o(n^2)$ edge changes.
These limitations are particularly significant as the edge density tends
to one, when the number of parts can grow while their sizes remain bounded.
Recent sharp relations between clique densities~\cite{MWZ,LLZ} and the
local clique density theorem~\cite{LLWW} further develop the asymptotic
theory. Our interest is in the exact relation between triangle and
higher-clique minimisation.

\subsection{The exact clique extremal problem and main results}

For a pair $(n,e)$ with $e>0$,  the \emph{Tur\'an index}
$k=k(n,e)$ is the unique integer in $[n]:=\{1, 2,\ldots,n\}$ with
$t_{k-1}(n)<e\leq t_k(n)$. Let $\mathcal K$ be the family of graphs obtained from a complete
multipartite graph by adding a triangle-free graph inside one part. Set
\[
 h_r^*(n,e)=\min\{N_r(G):G\in\mathcal K\text{ is an }(n,e)\text{-graph}\},
\]
which is well-defined by the construction below (and the edgeless
graph for $e=0$).

\begin{conjecture}[Lov\'asz--Simonovits~\cite{LS1,LS2}]\label{conj:LS}
For each fixed $r\geq3$ and all sufficiently large $n$, we have $g_r(n,e)=h_r^*(n,e)$
for every $0\leq e\leq\binom n2$.
\end{conjecture}

Lov\'asz and Simonovits~\cite{LS1,LS2} proved the conjecture for fixed
$k\geq r\geq3$ and large $n$ when $0<e-t_{k-1}(n)\leq\alpha n^2$
for some $\alpha=\alpha(k,r)>0$ (see also~\cite{Mubayi,PY}).
For fixed $\varepsilon>0$ and large $n$, Liu, Pikhurko and
Staden~\cite{LPS} settled the triangle problem, including equality,
for $e\leq\binom n2-\varepsilon n^2$.
Liu and Pikhurko~\cite{LP} determined $h_r^*(n,e)$ for all $r\geq3$
and disproved the stronger conjecture of Pikhurko and Razborov~\cite{PR}
that every extremal graph lies in $\mathcal K$ for fixed $r\geq4$
and large $n$.

We first describe the finite extremal constructions
and then state our main results. Let $k\ge r\ge 3$ and
$t_{k-1}(n)<e\le t_k(n)$.
Define
\[
    b^*
    =\min\big\{
        s\in [n]:
        s(n-s)+t_{k-1}(n-s)\ge e
    \big\}.
\]
Let $F^*$ be the complete $k$-partite graph with last part of size $b^*$
and remaining part sizes $a_1^*\geq\cdots\geq a_{k-1}^*$ balanced on
$n-b^*$ vertices. Put $m^*=e(F^*)-e$. By minimality of $b^*$,
$0\leq m^*\leq a_{k-1}^*-b^*$ (see Section~\ref{sec:preliminaries}).
Deleting any $m^*$ edges between the last two parts gives a
\emph{canonical graph} in $\mathcal K$.

\medskip
\noindent\textbf{Extremal families.}
Following~\cite{LPS,LP}, we define three families
$\mathcal H_i^*=\mathcal H_i^*(n,e)$, $i=0,1,2$.
\begin{itemize}
\item $\mathcal H_1^*$: replace the subgraph of $F^*$ induced by the last
part and some part $i<k$ by a triangle-free graph on the same vertices
with $a_i^*b^*-m^*$ edges, requiring $a_i^*=a_{k-1}^*$ if $m^*>0$.

\item $\mathcal H_0^*$: all members of $\mathcal H_1^*$ and, if $b^*=1$,
the graphs obtained by merging the last two parts of $F^*$ (deleting all
edges between them) and adding a total of $a_{k-1}^*-m^*$ edges inside
parts of size $a_{k-1}^*+1$, so that the added edges form a triangle-free graph.

\item $\mathcal H_2^*$: all $k$-partite members of $\mathcal H_1^*$ and
the following graphs. Starting from $F^*$, if $m^*=0$ and $a_1^*\geq b^*+2$,
one may first move a vertex from the first to the last part and take the
complete $k$-partite graph on the new partition. Delete edges until $e$
remain, each between the last part and a smallest of the other parts.
Each vertex of the last part may lose neighbours in at most one other part.
\end{itemize}

Our main theorem establishes the exact minimum and confirms the equality
classifications conjectured in~\cite[Conjecture~1.11]{LPS}
and~\cite[Conjecture~1.3]{LP}; it also permits $r$ to grow with $k$.

\begin{theorem}\label{thm:main}
Let $3\leq r\leq n$ and $t_{r-1}(n)<e\leq\binom n2$, so that $k\geq r$.
\begin{enumerate}[label=\textup{(\roman*)},ref=\textup{(\roman*)},leftmargin=2.5em]
\item\label{thm:main:i}
For $r=3$, we have $g_3(n,e)=h_3^*(n,e)$ for every $n$.
The extremal graphs are precisely the members of $\mathcal H_0^*\cup\mathcal H_2^*$.
\item\label{thm:main:ii}
There is an absolute constant $c>0$ such that if $4\leq r\leq ck$,
then $g_r(n,e)=h_r^*(n,e)$ and the extremal graphs are precisely the members
of $\mathcal H_1^*\cup\mathcal H_2^*$.
\item\label{thm:main:iii}
For each fixed $r\geq4$ there exists $n_0=n_0(r)$ such that for all
$n\geq n_0$ and all $t_{r-1}(n)<e\leq\binom n2$, we have
$g_r(n,e)=h_r^*(n,e)$, and the extremal graphs are precisely the
members of $\mathcal H_1^*\cup\mathcal H_2^*$.
\end{enumerate}
\end{theorem}

\begin{corollary}\label{cor:LS}
Conjecture~\ref{conj:LS} holds.
\end{corollary}

\subsection{Proof strategy}\label{sec:strategy}

The proof has two main ingredients: a sharp structural inequality
for triangle minimisation and a comparison of higher clique counts
through the logarithm of the independence polynomial of the complement.

For a graph $G$ and a vertex $v\in V(G)$, write
$N_G(v)=\{u\in V(G):uv\in E(G)\}$ and $d_G(v)=|N_G(v)|$ for its
neighbourhood and degree. Write $\overline G$ for the complement of $G$.
Let $P(G)$ count the unordered triples of vertices inducing a path on three vertices. For an $(n,e)$-graph $G$ with $n>0$, counting triangles through their edges gives
\begin{equation}\label{eq:intro-triangle-defect}
\begin{aligned}
 3N_3(G)
 =\sum_{v\in V(G)}d_G(v)^2-ne+P(\overline G)
 =\frac{4e^2}{n}-ne+
    \sum_{v\in V(G)}\left(d_G(v)-\frac{2e}{n}\right)^2+P(\overline G).
\end{aligned}
\end{equation}
Indeed, for an edge $uv$, the number of common neighbours is
$d_G(u)+d_G(v)-n$ plus the number of vertices adjacent to neither endpoint.
Summing the latter term counts triples with exactly one edge in $G$, or
induced paths in $\overline G$.
Discarding the last two nonnegative terms gives the classical lower bound
$N_3(G)\geq e(4e-n^2)/(3n)$.

The identity \eqref{eq:intro-triangle-defect} separates the deviation from  the classical lower bound into degree variation
and the failure of the complement to be a disjoint union of cliques.
To make the first contribution sensitive to integer part sizes, for an integer
$D\geq1$ and a graph $J$ we introduce the structural cost
\begin{equation}\label{eq:intro-cost}
 \mathcal E_D(J)=\sum_{v\in V(J)}
 (d_J(v)+1-D)(d_J(v)-D)+P(J).
\end{equation}
Both terms on the right-hand side of~\eqref{eq:intro-cost} are nonnegative, and $\mathcal E_D(J)=0$ if and only if $J$ is a disjoint
union of cliques of orders $D$ and $D+1$.
By~\eqref{eq:intro-triangle-defect}, at fixed order and size, minimising
$\mathcal E_D(J)$ is equivalent to minimising the number of independent triples in $J$
(see~\eqref{eq:cost-triples}).

Adding a component $K_D$ or $K_{D+1}$ to $J$ preserves $\mathcal E_D(J)$ and
decreases $e(J)-Dv(J)$ by $C_D=\mathsf{T}_D$, where
$\mathsf{T}_j=\binom{j+1}{2}$ for integers $j\geq0$. \hypertarget{def-residue}{}Consider the residue
\[
 h_D(J)=(e(J)-Dv(J))\bmod C_D
 \quad\text{in }\{0,\ldots,C_D-1\}.
\]
We partition $[0,C_D]$ at the points
\begin{equation}\label{eq:residue-partition}
 0=\mathsf T_0<\mathsf T_1<\cdots<\mathsf T_D=C_D.
\end{equation}
For each integer $0\leq h<C_D$, there is a unique $x\in\{0,\ldots,D-1\}$
such that $\mathsf T_x\leq h<\mathsf T_{x+1}$.
Since $\mathsf T_{x+1}-\mathsf T_x=x+1$, the integer $q=h-\mathsf T_x$
satisfies $0\leq q\leq x$. Thus $h$ has a unique representation
$h=\mathsf T_x+q$ with $0\leq q\leq x\leq D-1$.
\hypertarget{def-RD}{}Define
\[
 R_D(h)=(D-x)x(x+1)+(2D-2-3x)q.
\]

Our structural inequality states that
\begin{equation}\label{eq:intro-residue}
 \mathcal E_D(J)\geq R_D(h_D(J))
\end{equation}
for every integer $D\geq1$ and every finite graph $J$
(Theorem~\ref{thm:residue}).
The bound is sharp for each residue: equality is attained by the graph
obtained from the disjoint union of $K_D$ and $K_{D-x}$ by inserting
$q$ edges between the two cliques.

The key advantage of \eqref{eq:intro-residue} is that it holds without
restrictions on the order or size of $J$, allowing us to exploit
vertex deletions and duplications in its proof.
Taking $D=a_{k-1}^*$, the complement of a canonical graph attains
equality, yielding the exact triangle minimum.
The characterisation of equality and a weighted version of
the inequality then provide the structural foundation for
our treatment of higher-order cliques.

To exploit \eqref{eq:intro-residue}  for higher cliques, let $i_j(J)$ denote the
number of independent sets of size $j$ in $J$, with $i_0(J)=1$ and $i_j(J)=0$ for $j<0$ or $j>v(J)$.
Define its \emph{independence polynomial} and its \emph{logarithmic coefficients} by
\[
    F_J(z)=\sum_{j\geq0}i_j(J)z^j,
    \qquad L_j(J)=[z^j]\log F_J(z).
\]
Here $[z^j]f(z)$ denotes the coefficient of $z^j$ in
the formal power series $f(z)$ and the logarithm is formal.
Since $N_r(G)=i_r(\overline G)$, the problem is to minimise a coefficient
of the independence polynomial (cf.~\cite{CR}).

For graphs $J,H$ of the same order and size, the first two coefficients
of the logarithm agree: $L_1(J)=v(J)$ and
$L_2(J)=-v(J)/2-e(J)$. Using the expansion of the formal logarithm,
$L_3(J)-L_3(H)=i_3(J)-i_3(H)$, and hence
\[
 L_3(J)-L_3(H)=\frac{\mathcal E_D(J)-\mathcal E_D(H)}3.
\]
The third coefficient thus records precisely the triangle cost.
Using the connected expansion of the logarithm (cf.~\cite{SS,PatelRegts}),
we show that the same cost controls all higher coefficients: for graphs
$J,H$ of the same order and size, and an integer $D\geq1$ such that both
maximum degrees are at most $24D-1$,
\[
 |L_j(J)-L_j(H)|\leq (10\,000D)^{j-3}
 \bigl(\mathcal E_D(J)+\mathcal E_D(H)\bigr),
 \qquad j\geq4.
\]

A formal interpolation then bounds the higher-order contributions when
$Dr/n$ is small (Lemma~\ref{thm:coefficient}). Since $D=a_{k-1}^*$
is comparable to $n/k$, the relevant parameter is $r/k$.

Triangle and higher-clique minimisers need not coincide. The comparison
controls the cost of a higher-clique minimiser: if the average part size is
bounded, integrality forces equality in the structural inequality; if both
$k$ and $n/k$ grow, the weighted inequality yields a nearly multipartite
partition. For fixed $k$, clique density stability supplies the initial
partition. An exact comparison with the canonical graph completes the
proof in the latter two regimes.

\subsection{Organization of the paper}

Section~\ref{sec:preliminaries} establishes canonical counting identities
and multipartite comparisons. Sections~\ref{sec:triangles} and~\ref{sec:uniform}
develop the arithmetic inequality and the logarithmic coefficient estimates.
Section~\ref{sec:comparison} proves the exact comparison used in
Sections~\ref{sec:growth} and~\ref{sec:fixed} to complete the proof.

\section{Preliminaries}\label{sec:preliminaries}

We first introduce some notation and definitions.  Let $G$ be a graph and $U, W$ be two disjoint subsets of $V(G)$.  Let $G[U]$ denote the subgraph  induced by $U$,
and $G-U$ the  subgraph induced by $V(G)\setminus U$.
For $v\in V(G)$ we write $G-v$ for $G-\{v\}$. Put $N_G[v]=N_G(v)\cup\{v\}$ and write
$\widehat d_G(v)=|N_G[v]|=d_G(v)+1$ for the \emph{closed degree} of $v$.
The maximum degree is denoted by $\Delta(G)$.
Write $d_G(v,U)=|N_G(v)\cap U|$ and
$\overline e_G(U)=\binom{|U|}{2}-e(G[U])$. For distinct vertices $u,v$, $G+uv$ and $G-uv$ denote the insertion
and deletion of the edge $uv$, respectively, when applicable.
Let $e_G(U,W)$ be the number of edges with one end in $U$ and the other in $W$. A clique is \emph{transversal} with respect to a vertex partition of $G$ if it meets each part
in at most one vertex. An edge is \emph{internal} if its endpoints lie in the same
part and \emph{crossing} otherwise. The \emph{maximum internal degree} is the maximum,
over vertices, of the number of neighbours in their own part.  Subscripts are omitted when the underlying graph is clear.

Throughout, $r$ denotes the target clique order; indices such as $j$ refer
to auxiliary clique orders or polynomial coefficients as specified.
In the structural inequalities, $D$ denotes a positive integer reference size.
We use $\mathbf 1_{\mathcal A}$ for the indicator of a condition $\mathcal A$.

All asymptotic statements are along the indicated sequences of parameters.
For $g\geq0$, $f=O(g)$ means $|f|\leq Cg$ for a constant $C$ eventually,
and $f=o(g)$ means $|f|\leq\varepsilon g$ eventually for every $\varepsilon>0$.
For nonnegative $f,g$, $f=\Omega(g)$ means
$g=O(f)$, and $f=\Theta(g)$ (or $f\asymp g$) means both.
We write $f\sim g$ if $f/g\to1$.
Subscripts on asymptotic notation indicate permitted dependence of constants;
where parameters are fixed, implicit constants may depend on them.

For a vector $\boldsymbol{x}=(x_1,\ldots,x_\ell)$,
let
\[
    E_j(\boldsymbol{x})
    =\sum_{1\le i_1<\cdots<i_j\le\ell}
        x_{i_1}\cdots x_{i_j}
\]
denote the \emph{$j$th elementary symmetric polynomial}.
For positive integers $x_1,\ldots,x_\ell$, write
$K_{x_1,\ldots,x_\ell}$ for the complete $\ell$-partite graph with those part sizes.
Then $E_j(x)$ counts its $j$-cliques.
Define
\[
 \mathcal N_r(x;e)
 =E_r(x)-(E_2(x)-e)E_{r-2}(x_3,\ldots,x_k).
\]
Whenever $0\leq E_2(x)-e\leq x_1x_2$,
this is the number of copies of $K_r$ in the graph
obtained from the complete $k$-partite graph with
part sizes $x$ by deleting $E_2(x)-e$ edges between
its first two parts.
Write $x_{\widehat i}$ and $x_{\widehat i\widehat j}$ for the vectors
obtained from $x$ by omitting the indicated coordinates, and $a^{[h]}$ for
the vector of $h$ copies of $a$.

Recall the parameters $k$, $b^*$, $a_{i}^*$ for $i\in [k-1]$ and $m^*$
defined in Section~\ref{sec:intro}. For $0\leq s\leq\lfloor n/k\rfloor$, put
\[
   F_k(s)=s(n-s)+t_{k-1}(n-s).
\]
Here $F_k(0)=t_{k-1}(n)$ and $F_k(\lfloor n/k\rfloor)=t_k(n)$.
Hence $b^*\leq\lfloor n/k\rfloor$ and $m^*=F_k(b^*)-e$.
Moving one vertex from a largest part of $T_{k-1}(n-s+1)$ to the last part
of size $s-1$ gives
\[
 F_k(s)-F_k(s-1)=\left\lfloor\frac{n-s}{k-1}\right\rfloor-s+1
 \qquad(1\leq s\leq\lfloor n/k\rfloor).
\]
It follows from $F_k(b^*-1)<e$ that
\begin{equation}\label{EQ:bound-m*}
 0\leq m^*\leq a_{k-1}^*-b^*.
\end{equation}

We will use the following restricted extremal theorem, including its equality cases.

\begin{theorem}[Liu--Pikhurko~\cite{LP}]\label{thm:restricted}
For $k\geq r\geq3$ and $t_{k-1}(n)<e\leq t_k(n)$, we have
\[
 h_r^*(n,e)=E_r(a_1^*,\ldots,a_{k-1}^*,b^*)
 -m^*E_{r-2}(a_1^*,\ldots,a_{k-2}^*).
\]
For $r\geq4$, the minimisers in $\mathcal K$ are precisely the members of
$\mathcal H_1^*$, and every member of $\mathcal H_2^*$ also has $h_r^*(n,e)$ copies of $K_r$.
\end{theorem}

\begin{lemma}\label{lem:first-difference}
Let $k\geq r\geq3$ and $t_{k-1}(n)<e\leq t_k(n)$. Then
\begin{equation}\label{eq:first-difference}
 h_r^*(n,e)-h_r^*(n,e-1)=E_{r-2}(a_1^*,\ldots,a_{k-2}^*).
\end{equation}
Here, if $e-1=t_{k-1}(n)$, we take $h_r^*(n,e-1)=N_r(T_{k-1}(n))$.
Moreover, let $G$ be a canonical graph obtained by deleting $m^*$ edges
between the parts of sizes $a_{k-1}^*$ and $b^*$. For every remaining
edge $uv$ between these two parts, we have
\begin{equation}\label{eq:canonical-union}
 |N_{\overline G}[u]\cup N_{\overline G}[v]|=a_{k-1}^*+b^*.
\end{equation}
\end{lemma}

\begin{proof}
Put $a=a_{k-1}^*$ and $b=b^*$. Let $G$ be an $n$-vertex graph
obtained from the complete $k$-partite graph with part sizes
$a_1^*,\ldots,a_{k-1}^*,b$ by deleting $m^*$ edges between the last two parts.
By Theorem~\ref{thm:restricted}, we have $N_r(G)=h_r^*(n,e)$.
It follows from~\eqref{EQ:bound-m*} that there is an edge $uv$ between
the last two parts. We have
\[
 N_r(G)-N_r(G-uv)=E_{r-2}(a_1^*,\ldots,a_{k-2}^*).
\]

To prove~\eqref{eq:first-difference}, it suffices to show
$N_r(G-uv)=h_r^*(n,e-1)$. Indeed, recall that $F_k(b-1)<e$.
If $e-1>F_k(b-1)$, then the canonical part sizes remain unchanged when
$e$ is decreased by one, while the number of deleted edges increases
from $m^*$ to $m^*+1$. We are done. Suppose that $e-1=F_k(b-1)$.
Note that $m^*=a-b$. Hence the bipartite graph induced by the last
two parts of $G-uv$ has $a+b$ vertices and $ab-m^*-1=(a+1)(b-1)$ edges.
Replacing this bipartite graph by $K_{a+1,b-1}$ preserves all clique
counts, since both graphs are triangle-free and have the same order
and size. If $b>1$, the resulting graph is a canonical graph for $(n,e-1)$
and we are done. Otherwise the resulting graph is $T_{k-1}(n)$.

Finally, in $\overline G$, the last two parts each induce a clique and
have no edges to the remaining parts. Hence the union of the closed
neighbourhoods of $u$ and $v$ is precisely the union of these two parts,
which proves~\eqref{eq:canonical-union}.
\end{proof}

We first extend the result of Liu and Pikhurko~\cite{LP}
to all $k$-partite $(n,e)$-graphs.

\begin{lemma}\label{thm:multipartite}
If $k\geq r\geq3$ and $G$ is a $k$-partite $(n,e)$-graph, then $N_r(G)\geq h_r^*(n,e)$. For
$r\geq4$, equality implies $G\in\mathcal H_1^*\cup\mathcal H_2^*$.
\end{lemma}

\begin{proof}
Let $G$ be a $k$-partite $(n,e)$-graph with part sizes
$x_1\leq\cdots\leq x_k$, and let $H$ be the complete
$k$-partite graph with the same partition.
Put $C_{ij}=E_{r-2}(x_{\widehat i\widehat j})$.
For $1\leq i<j\leq k$, let $M_{ij}$ denote the number of
edges of $H$ between parts $i$ and $j$ that are missing in $G$. Then $e(H)=E_2(x)$.
Put $ M=\sum_{i<j}M_{ij}=E_2(x)-e.$
Merging the first two parts of $H$ yields a complete
$(k-1)$-partite graph with $E_2(x)-x_1x_2$ edges.
By Tur\'an's theorem, $E_2(x)-x_1x_2\leq t_{k-1}(n)<e$, which implies
\begin{equation}\label{EQ:bound-M<x1x2}
 0\mathrel{\leq} M<x_1x_2.
\end{equation}

Each missing edge between parts $i$ and $j$ belongs to
exactly $C_{ij}$ copies of $K_r$ in $H$.
We have
\begin{equation}\label{PEQ:Nr(G)-easy-missing-edge}
 N_r(G)\geq E_r(x)-\sum_{i<j}M_{ij}C_{ij}
 \geq E_r(x)-MC_{12},
\end{equation}
where the last inequality follows from $C_{ij}\leq C_{12}$
for every $i<j$. By~\eqref{EQ:bound-M<x1x2}, we can obtain an $(n,e)$-graph
$G'\in\mathcal K$ from $H$ by deleting $M$ edges between
the first two parts.
Since each copy of $K_r$ in $H$ contains at most one deleted edge,
we have $N_r(G')=E_r(x)-MC_{12}$.
Combining this with~\eqref{PEQ:Nr(G)-easy-missing-edge}
and Theorem~\ref{thm:restricted}, we obtain
\[
 N_r(G)\geq N_r(G')\geq h_r^*(n,e).
\]

Suppose now that $r\geq4$ and $N_r(G)=h_r^*(n,e)$.
Then equality holds throughout~\eqref{PEQ:Nr(G)-easy-missing-edge}.
In particular, no copy of $K_r$ in $H$ contains two missing edges
of $G$, and $C_{ij}=C_{12}$ whenever $M_{ij}>0$. For distinct $i,j,\ell\in[k]$, we have $ C_{ij}=E_{r-2}(x_{\widehat i\widehat j\widehat\ell})+x_\ell E_{r-3}(x_{\widehat i\widehat j\widehat\ell})$, and then
\[
 C_{ij}-C_{i\ell}
 =(x_\ell-x_j)E_{r-3}(x_{\widehat i\widehat j\widehat\ell}).
\]
Recall that $k\geq r\ge 4$, which implies $E_{r-3}(x_{\widehat i\widehat j\widehat\ell})>0$.
Now suppose that $M_{ij}>0$ for some $i<j$.
If $x_i>x_1$, then $C_{1j}>C_{ij}$.
Similarly, if $x_j>x_2$, choosing
$\ell\in\{1,2\}\setminus\{i\}$ gives $C_{i\ell}>C_{ij}$.
Both contradict $C_{ij}=C_{12}$.
Thus $x_i=x_1$ and $x_j=x_2$, and hence every missing edge
joins two parts of sizes $x_1$ and $x_2$.

If all missing edges lie between a single pair of parts,
then $G\in\mathcal K$ and applying Theorem~\ref{thm:restricted}
yields that $G\in\mathcal H_1^*$. Suppose that $G\notin\mathcal H_1^*$.  We must have $x_2=x_3$ and $M\geq2$.
Put $v=x_1$ and $u=x_2=x_3$.

Recall that $G'\in\mathcal K$ and $N_r(G')=h_r^*(n,e)$.
By Theorem~\ref{thm:restricted}, we have $G'\in\mathcal H_1^*$.
We use this to determine the part sizes of $G$.
On the one hand, the first two parts, say $A_1$ and $A_2$,
induce in $\overline{G'}$ two cliques of orders $v$ and $u$,
respectively, joined by exactly $M$ edges.
Since $0<M<uv$ by~\eqref{EQ:bound-M<x1x2} and $M\geq2$,
$\overline{G'}[A_1\cup A_2]$ is the unique connected
noncomplete component of $\overline{G'}$.
On the other hand, by the definition of $\mathcal H_1^*$,
there is a vertex set $B$ of size $a_i^*+b^*$ for some $i<k$
such that $G'[B]$ is triangle-free with $a_i^*b^*-m^*$ edges,
and $\overline{G'}-B$ consists of disjoint cliques whose orders
are the remaining canonical part sizes.
Since the complement of a triangle-free graph, if disconnected,
consists of two disjoint cliques, $\overline{G'}[B]$ must be
connected and coincide with the unique noncomplete component
of $\overline{G'}$. Thus $B=A_1\cup A_2$.

Writing $a=a_i^*$, we therefore have
$u+v=a+b^*$ and $uv-M=ab^*-m^*$.
Consequently,
\begin{equation}\label{eq:missing-edge-count}
 M=m^*-(u-a)(u-b^*).
\end{equation}
Moreover, $x_3,\ldots,x_k$ are the remaining canonical
large part sizes, so $u=x_3\geq a_{k-1}^*$.

We next show that the part sizes and the number of missing
edges of $G$ satisfy one of the two configurations in the
definition of $\mathcal H_2^*$.

Suppose that $m^*>0$.
By the definition of $\mathcal H_1^*$, we have
$a=a_{k-1}^*$ and hence $u\geq a$.
If $u>a$, then combining \eqref{EQ:bound-m*} and \eqref{eq:missing-edge-count}, we have $ M\leq m^*-(a-b^*+1)<0,$
a contradiction.
Thus $u=a$, $v=b^*$ and $M=m^*$.
Hence
\begin{equation}\label{EQ:size-part-k-partite-equal}
 (x_1,\ldots,x_k)=(b^*,a_{k-1}^*,\ldots,a_1^*).
\end{equation}

Assume that $m^*=0$.
Since $M>0$, it follows from~\eqref{eq:missing-edge-count}
that $b^*<u<a$. Together with
\[
 a_{k-1}^*\leq u<a\leq a_1^*\leq a_{k-1}^*+1,
\]
this yields
\begin{equation}\label{EQ:size-part-k-partite-differ-one}
 a=a_1^*,\qquad u=a_1^*-1,\qquad v=b^*+1,
 \qquad M=a_1^*-b^*-1.
\end{equation}
Thus the part sizes of $G$ are obtained from the canonical
ones by moving one vertex from a largest part to the
smallest part.

It remains to verify that the distribution of the missing
edges in $G$ satisfies the conditions in the definition of
$\mathcal H_2^*$.
If $m^*>0$, then by~\eqref{EQ:bound-m*}
and~\eqref{EQ:size-part-k-partite-equal}, we have
\[
u-v=a_{k-1}^*-b^*\geq m^*>0.
\]
If $m^*=0$, then by~\eqref{EQ:size-part-k-partite-differ-one}
and $M\geq2$, we have $u-v=M-1>0$.
Thus, in both cases, $A_1$ is the unique smallest part
and $u=a_{k-1}^*$.

Recall that every missing edge joins two parts of sizes
$v$ and $u$. Hence all missing edges lie between $A_1$
and parts of size $a_{k-1}^*$.
Moreover, no vertex of $A_1$ can be incident with missing
edges to two distinct parts, since otherwise these two
edges would extend to a common copy of $K_r$ in $H$,
contradicting equality in the first inequality
of~\eqref{PEQ:Nr(G)-easy-missing-edge}.

Therefore $G$ satisfies all the conditions in the
definition of $\mathcal H_2^*$.
This completes the proof.
\end{proof}

\begin{lemma}\label{lem:transfer}
Let $k\geq r\geq3$ and let $x=(x_1,\ldots,x_k)$ be a
sequence of positive integers with $x_1\leq\cdots\leq x_k$
and $\sum_{i=1}^k x_i=n$.
Suppose that $t_{k-1}(n)<e\leq E_2(x)$.
Put $M=E_2(x)-e$ and $g=x_3-x_2$.
For an integer $1\leq t<x_2$, let
\[
 x'=(x_1,x_2-t,x_3+t,x_4,\ldots,x_k)
 \qquad\text{and}\qquad
 M'=E_2(x')-e.
\]
If $0\leq M'\leq x_1(x_2-t)$, then
$\mathcal N_r(x';e)\geq h_r^*(n,e)$ and
\begin{equation}\label{eq:transfer}
 \mathcal N_r(x';e)-\mathcal N_r(x;e)
 =tE_{r-3}(x_4,\ldots,x_k)
 \bigl[(g+t)(x_3-x_1+t)-M\bigr].
\end{equation}
\end{lemma}

\begin{proof}
Let $H$ and $H'$ be the complete $k$-partite graphs
with part sizes $x$ and $x'$, respectively.
Then
\[
 E_2(x')-E_2(x)
 =(x_2-t)(x_3+t)-x_2x_3=-t(g+t),
\]
which implies that
\begin{equation}\label{eq:transfer-missing}
 M'=M-t(g+t).
\end{equation}

By the assumption on $M'$, deleting $M'$ edges between
the first two parts of $H'$ yields an $(n,e)$-graph
$G'\in\mathcal K$ with
$N_r(G')=\mathcal N_r(x';e)$.
By Theorem~\ref{thm:restricted}, we have
$\mathcal N_r(x';e)\geq h_r^*(n,e)$.

It remains to prove~\eqref{eq:transfer}.
Note that
\[
\begin{aligned}
 E_r(x')-E_r(x)
 &=\bigl((x_2-t)(x_3+t)-x_2x_3\bigr)
   E_{r-2}(x_1,x_4,\ldots,x_k)\\
 &=-t(g+t)E_{r-2}(x_1,x_4,\ldots,x_k).
\end{aligned}
\]
Moreover, expanding with respect to the first coordinate
in each of the following elementary symmetric polynomials,
we obtain
\[
\begin{aligned}
 E_{r-2}(x_3,\ldots,x_k)
 -E_{r-2}(x_1,x_4,\ldots,x_k)
 =(x_3-x_1)E_{r-3}(x_4,\ldots,x_k)
\end{aligned}
\]
and
\[
 E_{r-2}(x_3+t,x_4,\ldots,x_k)
 -E_{r-2}(x_3,\ldots,x_k)
 =tE_{r-3}(x_4,\ldots,x_k).
\]
By the definition of $\mathcal N_r$ and
\eqref{eq:transfer-missing}, we therefore have
\[
\begin{aligned}
 \mathcal N_r(x';e)-\mathcal N_r(x;e)
 &{}=E_r(x')-E_r(x)
   +M E_{r-2}(x_3,\ldots,x_k)
   -M'E_{r-2}(x_3+t,x_4,\ldots,x_k)\\
 &=t(g+t)(x_3-x_1)E_{r-3}(x_4,\ldots,x_k)
   -M'tE_{r-3}(x_4,\ldots,x_k)\\
 &=tE_{r-3}(x_4,\ldots,x_k)
   \bigl[(g+t)(x_3-x_1+t)-M\bigr],
\end{aligned}
\]
which establishes~\eqref{eq:transfer}.
\end{proof}

The following lemma applies Lemma~\ref{lem:transfer}
to extremal graphs admitting a nearly balanced partition.

\begin{lemma}\label{thm:balanced}
Consider a sequence of integers $n,e,k,r$ satisfying
\[
 k\geq r\geq4,\qquad
 t_{k-1}(n)<e\leq t_k(n),\qquad
 \bar a:=n/k\to\infty.
\]
Let $G$ be an extremal $(n,e)$-graph for $K_r$.
Suppose that $G$ admits a partition into $k$ parts
$A_1,\ldots,A_k$ of sizes $x_1\leq\cdots\leq x_k$,
where $x_i=(1+o(1))\bar a$ uniformly in $i\in[k]$.
Suppose further that the number of missing crossing
edges is $o(\bar a^2)$ and the maximum internal degree
is $o(\bar a)$.

For some fixed $\delta>0$, assume that every internal
edge has an endpoint with at least $\delta\bar a$
nonneighbours outside its part, all of which lie
in a single other part.
Then $G\in\mathcal H_1^*\cup\mathcal H_2^*$ for all
sufficiently large members of the sequence.
\end{lemma}

\begin{proof}
If $G$ has no internal edges, then by Lemma~\ref{thm:multipartite}, we are done. In the following, suppose that $G$ contains an internal edge. Orient each internal edge from an endpoint satisfying
the hypothesis. If its tail lies in $A_i$ and all its
outside nonneighbours lie in $A_j$, assign the edge
to the unordered pair $P=\{i,j\}$.
For each $P=\{i,j\}\in\binom{[k]}2$, let $M_P$ denote
the number of missing edges between $A_i$ and $A_j$,
and let $J_P$ denote the number of internal edges
assigned to $P$.

Since each tail of an edge assigned to $P$ is incident
with at least $\delta\bar a$ missing edges between
the corresponding parts, there are at most
$2M_P/(\delta\bar a)$ such tails.
As the maximum internal degree is $o(\bar a)$, we have
\begin{equation}\label{eq:balanced-assigned}
 J_P\leq\frac{2M_P}{\delta\bar a}\cdot o(\bar a)=o(1)M_P,
\end{equation}
uniformly in $P$.

Let $x=(x_1,\ldots,x_k)$ and put
\begin{equation}\label{eq:balanced-missing}
 M=\sum_P M_P,\qquad M_o=M-M_{12},\qquad
 \omega=\sum_P(M_P-J_P)=E_2(x)-e,
\end{equation}
where we abbreviate $\{1,2\}$ to $12$.
By~\eqref{eq:balanced-assigned}, $\omega\sim M=o(\bar a^2)$,
and hence $0<\omega<x_1x_2$ for sufficiently large $\bar a$.
The definition of $\mathcal N_r(x;e)$ ensures that there exists
an $(n,e)$-graph $G'\in\mathcal K$ with $N_r(G')=\mathcal N_r(x;e)$.
By the extremality of $G$ and Theorem~\ref{thm:restricted}, we have
\begin{equation}\label{eq:balanced-baseline}
 N_r(G)\leq h_r^*(n,e)\leq\mathcal N_r(x;e).
\end{equation}

Now we give a lower bound on $N_r(G)$. For $P=\{i,j\}$, put
\[
 C_P=E_{r-2}(x_{\widehat i\widehat j}),
 \qquad K=E_{r-3}(x_4,\ldots,x_k).
\]
Recall that for $i\in[k]$, $x_i=(1+o(1))\bar a$.
For distinct $i,j,\ell\in[k]$, replacing
$x_{\widehat 1\widehat 2\widehat 3}$ by
$x_{\widehat i\widehat j\widehat\ell}$ changes at most three
coordinates up to reordering. Hence
\begin{equation}\label{eq:balanced-symmetric}
 E_{r-3}(x_{\widehat i\widehat j\widehat\ell})=(1+o(1))K.
\end{equation}
Moreover, by $x_h E_{r-4}(x_{\widehat i\widehat j\widehat\ell\widehat h})
\leq E_{r-3}(x_{\widehat i\widehat j\widehat\ell})$
for $h\in[k]\setminus\{i,j,\ell\}$, we have
\begin{equation}\label{eq:balanced-four}
 E_{r-4}(x_{\widehat i\widehat j\widehat\ell\widehat h})=O(K/\bar a).
\end{equation}

\begin{claim}\label{clm:balanced-lower}
There exists a constant $C_1=C_1(\delta)>0$ such that
\[
 N_r(G)\geq\mathcal N_r(x;e)
 +\sum_{P\ne12}(M_P-J_P)(C_{12}-C_P)
 -C_1\frac{KMM_o}{\bar a}.
\]
\end{claim}

\begin{proof}[Proof of Claim~\ref{clm:balanced-lower}]
By the same counting argument as in the proof
of~\eqref{PEQ:Nr(G)-easy-missing-edge}, the number
of transversal $r$-cliques in $G$ is at least
\begin{equation}\label{eq:balanced-transversal}
 E_r(x)-\sum_P M_PC_P.
\end{equation}

We next count copies of $K_r$ containing exactly one internal edge.
Consider an oriented internal edge $uv$ assigned to $P=\{i,j\}$,
where $u,v\in A_i$ and $u$ is the tail.
There are $C_P$ ways to choose $r-2$ vertices from distinct parts
outside $A_i\cup A_j$, all of which are adjacent to $u$.
Such a choice fails to extend $uv$ to a copy of $K_r$ only if
some chosen vertex is nonadjacent to $v$, or two chosen vertices
are nonadjacent. By~\eqref{eq:balanced-symmetric}
and~\eqref{eq:balanced-four}, each nonneighbour of $v$ outside
$A_i\cup A_j$ excludes at most $(1+o(1))K$ choices, while each
missing edge between parts outside $A_i\cup A_j$ excludes at
most $O(K/\bar a)$ choices.

Fix a tail of edges assigned to $P$. The heads of these edges
are distinct, and the total number of their nonneighbours outside
$A_i\cup A_j$, counted with multiplicity, is at most $M-M_P$.
Moreover, there are $O(\bar a)$ such heads and at most $M-M_P$
missing edges between the parts outside $A_i\cup A_j$.
Hence the total number of excluded choices associated with this tail
is at most
\[
 O\bigl(K(M-M_P)\bigr)+O(\bar a)(M-M_P)O(K/\bar a)
 =O\bigl(K(M-M_P)\bigr).
\]
Recall that there are at most $2M_P/(\delta\bar a)$ tails of edges
assigned to $P$. Summing over all pairs $P$, the total number
of excluded choices is at most
\[
 O\left(\frac{K}{\bar a}\sum_P M_P(M-M_P)\right)=O(KMM_o/\bar a),
\]
where the last equality follows from
\[
 \sum_P M_P(M-M_P)
 =M_{12}M_o+\sum_{P\ne\{1,2\}}M_P(M-M_P)
 \leq M_{12}M_o+MM_o\leq 2MM_o.
\]
Since each resulting copy of $K_r$ contains a unique internal edge,
the number of copies of $K_r$ containing exactly one internal edge
is at least $\sum_P J_PC_P-O(KMM_o/\bar a)$.
Combining this with~\eqref{eq:balanced-transversal}, we obtain
\[
 N_r(G)\geq E_r(x)-\sum_P(M_P-J_P)C_P-C_1\frac{KMM_o}{\bar a},
\]
where $C_1>0$ depends only on $\delta$.
This together with~\eqref{eq:balanced-missing} and
$\mathcal N_r(x;e)=E_r(x)-\omega C_{12}$ establishes the claim.
\end{proof}

\begin{claim}\label{clm:balanced-gap}
We have
\[
 g:=x_3-x_2>2(C_1+1)M/\bar a.
\]
\end{claim}

\begin{proof}[Proof of Claim~\ref{clm:balanced-gap}]
Suppose otherwise and put
\[
 t=\left\lceil\frac{2(C_1+1)M}{\bar a}\right\rceil,\qquad
 x'=(x_1,x_2-t,x_3+t,x_4,\ldots,x_k).
\]
Since $\delta\bar a\leq M=o(\bar a^2)$ and $g\leq t$, we have
$g+t=O(t)=O(M/\bar a)=o(\bar a)$.
In particular, $1\leq t<x_2$ and $t(g+t)=o(M)$.
Since $\omega\sim M$, we have
\[
 \omega':=E_2(x')-e=\omega+(x_2-t)(x_3+t)-x_2x_3
 =\omega-t(g+t)\sim M.
\]
Since $\omega'=o(\bar a^2)$ and $x_1(x_2-t)\sim\bar a^2$, we have
$0<\omega'<x_1(x_2-t)$. Thus Lemma~\ref{lem:transfer} applies.

Moreover, since $x_3-x_1=o(\bar a)$, we have
\[
 (g+t)(x_3-x_1+t)=o(M).
\]
Consequently, by~\eqref{eq:transfer} and $\omega\sim M$,
\begin{equation}\label{eq:balanced-transfer}
 \mathcal N_r(x';e)-\mathcal N_r(x;e)
 =tK\bigl[(g+t)(x_3-x_1+t)-\omega\bigr]
 \leq-\frac{tKM}{2}\leq-(C_1+1)\frac{KM^2}{\bar a}.
\end{equation}
On the other hand, by Claim~\ref{clm:balanced-lower}
and~\eqref{eq:balanced-assigned}, we have
\[
 N_r(G)\geq\mathcal N_r(x;e)-C_1\frac{KMM_o}{\bar a}
 \geq\mathcal N_r(x;e)-C_1\frac{KM^2}{\bar a}.
\]
This together with~\eqref{eq:balanced-transfer} gives
\[
 \mathcal N_r(x';e)\leq N_r(G)-\frac{KM^2}{\bar a}
 <N_r(G)\leq h_r^*(n,e),
\]
contrary to Lemma~\ref{lem:transfer}. This proves the claim.
\end{proof}

For any $P=\{i,j\}\ne\{1,2\}$ with $i<j$, we have $j\geq3$.
Using $C_P\leq C_{1j}\leq C_{13}$ gives
\[
 C_{12}-C_P\geq C_{12}-C_{13}=(x_3-x_2)E_{r-3}(x_4,\ldots,x_k)=gK.
\]
We have
\[
 \sum_{P\ne\{1,2\}}(M_P-J_P)(C_{12}-C_P)
 \geq (1-o(1))gK\sum_{P\ne\{1,2\}} M_P=(1-o(1))gKM_o.
\]
Combining Claims~\ref{clm:balanced-lower} and~\ref{clm:balanced-gap},
we obtain
\[
 N_r(G)\geq\mathcal N_r(x;e)+\frac{gKM_o}{2}
 -C_1\frac{KMM_o}{\bar a}
 \geq\mathcal N_r(x;e)+\frac{KMM_o}{\bar a}.
\]
Together with~\eqref{eq:balanced-baseline}, this forces $M_o=0$.

Thus all missing crossing edges lie between $A_1$ and $A_2$,
and all internal edges lie within $A_1$ or $A_2$.
Consequently, $A_3,\ldots,A_k$ are independent sets, completely
joined to one another and to $A_1\cup A_2$, and
$e(G[A_1\cup A_2])=x_1x_2-\omega$.
It follows that the number of copies of $K_r$ in $G$ meeting
$A_1\cup A_2$ in at most two vertices is exactly
$E_r(x)-\omega C_{12}=\mathcal N_r(x;e)$.
By~\eqref{eq:balanced-baseline}, equality must hold and hence no
copy of $K_r$ in $G$ contains three or more vertices of $A_1\cup A_2$.
In particular, $G[A_1\cup A_2]$ is triangle-free.
Therefore $G\in\mathcal K$, and Theorem~\ref{thm:restricted}
implies that $G\in\mathcal H_1^*$. This completes the proof.
\end{proof}

\section{The minimum number of triangles and the extremal graphs}\label{sec:triangles}

\subsection{From triangle minimisation to an arithmetic inequality}

Let $G$ be an $(n,e)$-graph and put $J=\overline G$. Since a triple of vertices
forms a triangle in $G$ if and only if it is independent in $J$, we have
$N_3(G)=i_3(J)$. Thus minimising $N_3(G)$ over all $(n,e)$-graphs is equivalent
to minimising $i_3(J)$ over all graphs $J$ with $n$ vertices
and~$\binom n2-e$~edges.

To reduce the triangle minimisation problem to an arithmetic inequality,
fix an integer $D\geq1$ and recall the definition of $\mathcal E_D(J)$
in~\eqref{eq:intro-cost}. We first show that minimising $i_3(J)$ is equivalent
to minimising $\mathcal E_D(J)$ when $v(J)$ and $e(J)$ are fixed.

For $j\in\{0,1,2,3\}$, let $s_j$ denote the number
of three-element subsets of $V(J)$ that span exactly $j$ edges.
Since a triple is independent if and only if it spans no edges, we have
\[
 i_3(J)=s_0=\binom{v(J)}{3}-(s_1+s_2+s_3).
\]
For each edge of $J$, there are $v(J)-2$ choices for a third vertex.
Conversely, a triple spanning $j$ edges arises in exactly $j$ ways,
since each choice of an edge determines the third vertex. Hence
\[
 (v(J)-2)e(J)=s_1+2s_2+3s_3.
\]
A triple spanning two edges induces a path and is counted twice,
whereas a triangle is counted three times. The excess over
$s_1+s_2+s_3$ is therefore
\[
 Q(J):=s_2+2s_3=P(J)+2N_3(J).
\]
Substituting $s_1+s_2+s_3=(v(J)-2)e(J)-Q(J)$ into the expression
for $i_3(J)$ gives
\[
 i_3(J)=\binom{v(J)}{3}-(v(J)-2)e(J)+Q(J).
\]

For each $i\in V(J)$, put $d_i=d_J(i)$. There are $\binom{d_i}{2}$
unordered pairs of neighbours of $i$. In the sum over all $i$, an induced
path on three vertices contributes only at its middle vertex, while a
triangle contributes at each of its three vertices. Hence
\[
 \sum_{i\in V(J)}\binom{d_i}{2}=P(J)+3N_3(J),
 \qquad
 Q(J)=\sum_{i\in V(J)}\binom{d_i}{2}-N_3(J).
\]
For graphs of fixed order and size, minimising $i_3(J)$ is equivalent
to minimising $Q(J)$. To show that $\mathcal E_D(J)$ has the same
minimisers, we rewrite the summand in~\eqref{eq:intro-cost} to isolate
the term $\binom{d_i}{2}$ that appears in the formula for $Q(J)$.
\[
 (d_i+1-D)(d_i-D)
 =2\binom{d_i}{2}-2(D-1)d_i+D(D-1).
\]
Substituting this expansion into~\eqref{eq:intro-cost} and using
$\sum_i d_i=2e(J)$, we obtain
\begin{align}
 \mathcal E_D(J)
 &=2\sum_i\binom{d_i}{2}+P(J)-4(D-1)e(J)+D(D-1)v(J)\notag\\
 &=3Q(J)-4(D-1)e(J)+D(D-1)v(J).\label{eq:cost-q}
\end{align}
Let $J'$ be any graph with $v(J')=v(J)$ and $e(J')=e(J)$.
In the formula for $i_3$ and in~\eqref{eq:cost-q}, all terms except those
involving $Q$ cancel upon subtraction. Hence
\[
 i_3(J)-i_3(J')=Q(J)-Q(J'), \qquad
 \mathcal E_D(J)-\mathcal E_D(J')=3\bigl(Q(J)-Q(J')\bigr).
\]
Eliminating $Q(J)-Q(J')$ from these two identities, we conclude that
\begin{equation}\label{eq:cost-triples}
 3\bigl(i_3(J)-i_3(J')\bigr)=\mathcal E_D(J)-\mathcal E_D(J').
\end{equation}

Suppose now that $e>t_2(n)$ and let $J^*$ be the complement of a canonical
$(n,e)$-graph. By Theorem~\ref{thm:restricted}, we have $i_3(J^*)=h_3^*(n,e)$.
Since $v(J^*)=v(J)$ and $e(J^*)=e(J)$, we may apply~\eqref{eq:cost-triples}
with $J'=J^*$ to obtain
\[
 3\bigl(N_3(G)-h_3^*(n,e)\bigr)=\mathcal E_D(J)-\mathcal E_D(J^*).
\]
The minimum of $N_3(G)$ over all $(n,e)$-graphs $G$ is $g_3(n,e)$,
while the minimum over $(n,e)$-graphs in $\mathcal K$ is $h_3^*(n,e)$.
Thus $g_3(n,e)\leq h_3^*(n,e)$. To prove the reverse
inequality, it suffices to show that $N_3(G)\geq h_3^*(n,e)$ for every
$(n,e)$-graph $G$. Hence it remains to prove that
\[
 \mathcal E_D(J)\geq\mathcal E_D(J^*).
\]

Let $A^*$ and $B^*$ be the last two parts of $F^*$, of sizes
$D=a_{k-1}^*$ and $b=b^*$, respectively.
To form the canonical graph $\overline{J^*}$, we delete
$m^*$ edges of $F^*$ between $A^*$ and $B^*$ (see \hyperlink{subsection.1.2}{Section~1.2}).
Taking complements, we obtain $J^*$ by adding the same $m^*$ edges to $\overline{F^*}$.
To compute $\mathcal E_D(J^*)$, we first evaluate
$\mathcal E_D(\overline{F^*})$ and then determine the effect of adding
the $m^*$ edges.

The components of $\overline{F^*}$ are $k-1$ cliques
of order $D$ or $D+1$ and a clique of order $b$.
Hence $P(\overline{F^*})=0$. By~\eqref{eq:intro-cost},
$\mathcal E_D(K_D)=\mathcal E_D(K_{D+1})=0$.
Summing over the cliques, we obtain
\begingroup
\setlength{\abovedisplayskip}{5pt}
\setlength{\belowdisplayskip}{5pt}
\setlength{\abovedisplayshortskip}{3pt}
\setlength{\belowdisplayshortskip}{5pt}
\[
 \mathcal E_D(\overline{F^*})
 =\sum_{i=1}^{k-1}\mathcal E_D(K_{a_i^*})+\mathcal E_D(K_b)
 =\mathcal E_D(K_b)=b(D-b)(D-b+1).
\]
\endgroup
Since $v(J^*)=v(\overline{F^*})=n$ and $e(J^*)-e(\overline{F^*})=m^*$,
it follows from~\eqref{eq:cost-q} that
\begin{equation}\label{eq:canonical-cost-difference}
 \mathcal E_D(J^*)-\mathcal E_D(\overline{F^*})
 =3\bigl(Q(J^*)-Q(\overline{F^*})\bigr)-4(D-1)m^*.
\end{equation}
To compute $Q(J^*)-Q(\overline{F^*})$, we insert the $m^*$ edges one at a time.
Adding an edge $ij$ with $i\in A^*$ and $j\in B^*$ affects only triples
$\{i,j,v\}$, where $v\in V(J^*)\setminus\{i,j\}$.
Let $c_{ij}(v)$ denote the increase in the contribution of $\{i,j,v\}$
to $Q=s_2+2s_3$. Since $A^*$ and $B^*$ induce cliques in $\overline{F^*}$,
$iv$ is present for $v\in A^*$ and $jv$ for $v\in B^*$.
If exactly one of $iv,jv$ is present, $ij$ creates an induced $P_3$
and $c_{ij}(v)=1$. When both are present, $ij$ completes a triangle
and $c_{ij}(v)=1$.
If~$v\notin A^*\cup B^*$, then $v$ lies in another component of
$\overline{F^*}$ and no new edge meets $v$.
Hence $ij$ is the only possible edge on $\{i,j,v\}$ and $c_{ij}(v)=0$.
Summing over $v$, we have
\[
 \sum_{v\in V(J^*)\setminus\{i,j\}}c_{ij}(v)=(D-1)+(b-1)=D+b-2.
\]
Thus $Q(J^*)-Q(\overline{F^*})=m^*(D+b-2)$, and it follows
from~\eqref{eq:canonical-cost-difference} that
\begin{align}
 \mathcal E_D(J^*)
 &=\mathcal E_D(\overline{F^*})+m^*\bigl(3(D+b-2)-4(D-1)\bigr)\notag\\
 &=b(D-b)(D-b+1)+\bigl(2D-2-3(D-b)\bigr)m^*.\label{eq:canonical-cost-explicit}
\end{align}

To compare $\mathcal E_D(J)$ with $\mathcal E_D(J^*)$, we express
$\mathcal E_D(J^*)$ in terms of $h_D(J)$. By~\eqref{EQ:bound-m*} and $b\geq1$,
we have $0\leq m^*\leq D-b\leq D-1$. Taking $x=D-b$ and $q=m^*$ in
\hyperlink{def-RD}{the definition of $R_D$} in Section~\ref{sec:strategy}
and comparing with~\eqref{eq:canonical-cost-explicit}, we obtain
\[
 \mathcal E_D(J^*)=R_D(\mathsf T_{D-b}+m^*).
\]
It therefore suffices to show that
\[
 h_D(J)=\mathsf T_{D-b}+m^*.
\]%
Recall that $C_D=\binom{D+1}{2}$ and write $C=C_D$.
By \hyperlink{def-residue}{the definition of $h_D$} in Section~\ref{sec:strategy}, for every graph $L$ there is a unique
integer~$\kappa_D(L)$~such~that
\[
 e(L)-Dv(L)=-\kappa_D(L)C+h_D(L),\qquad 0\leq h_D(L)<C.
\]
Since $J$ and $J^*$ are complements of $(n,e)$-graphs,
$e(J)-Dv(J)=e(J^*)-Dv(J^*)$. Reducing both sides modulo $C$, we obtain
$h_D(J)=h_D(J^*)$. To compute $h_D(J^*)$, we first evaluate
$e(\overline{F^*})-Dn$.
Each of the first $k-1$ cliques of $\overline{F^*}$ has order
$s\in\{D,D+1\}$ and contributes $\binom{s}{2}-Ds=-C$.
Hence $h_D(\overline{F^*})=h_D(K_b)$.
Since $\binom{b}{2}-Db=-C+\mathsf{T}_{D-b}$, we obtain
\[
 e(\overline{F^*})-Dn=-kC+\mathsf{T}_{D-b}.
\]
The graphs $J^*$ and $\overline{F^*}$ have the same $n$ vertices, and
$J^*$ has $m^*$ additional edges between $A^*$ and $B^*$. Hence
\[
 e(J^*)-Dn=e(\overline{F^*})-Dn+m^*=-kC+\mathsf{T}_{D-b}+m^*.
\]
Since $0\leq m^*<D-b+1=\mathsf T_{D-b+1}-\mathsf T_{D-b}$
and $D-b+1\leq D$, it follows from~\eqref{eq:residue-partition} that
\[
 \mathsf{T}_{D-b}\leq\mathsf{T}_{D-b}+m^*
 <\mathsf{T}_{D-b+1}\leq C.
\]
Consequently $\kappa_D(J^*)=k$ and
$h_D(J)=h_D(J^*)=\mathsf T_{D-b}+m^*$. Hence
\begin{equation}\label{eq:canonical-cost}
 \mathcal E_D(J^*)=R_D(h_D(J^*))=R_D(h_D(J)).
\end{equation}
Substituting~\eqref{eq:canonical-cost} into~\eqref{eq:cost-triples}
with $J'=J^*$, we obtain
\[
 3\bigl(N_3(G)-h_3^*(n,e)\bigr)=\mathcal E_D(J)-R_D(h_D(J)).
\]
It therefore remains to prove that $\mathcal E_D(J)\geq R_D(h_D(J))$.

\begin{theorem}\label{thm:residue}
For every integer $D\geq1$ and every finite graph $J$,
\[
 \Psi_D(J):=\mathcal E_D(J)-R_D(h_D(J))\geq0.
\]
Consequently $g_3(n,e)=h^*_3(n,e)$ for $e>t_2(n)$.
\end{theorem}

To prepare for the proof of Theorem~\ref{thm:residue}, we establish
three properties of $\Psi_D$ and its minimisers.

Fix an integer $D\geq1$, put $C=C_D$ and write $\Psi=\Psi_D$.
First, we show that deleting a clique component cannot
increase $\Psi$. The key step is to establish the superadditivity
of $\Psi$ under disjoint unions. More precisely, for any two vertex-disjoint
graphs $F$ and $H$, we have
\begin{equation}\label{eq:psi-superadditivity}
 \Psi(F\cup H)\geq\Psi(F)+\Psi(H).
\end{equation}
Put $u=h_D(F)$ and $v=h_D(H)$.
By~\eqref{eq:intro-cost} and \hyperlink{def-residue}{the definition of $h_D$}, we have
\[
 \mathcal E_D(F\cup H)=\mathcal E_D(F)+\mathcal E_D(H),\qquad
 h_D(F\cup H)=(u+v)\bmod C.
\]
It follows from the definition of $\Psi$ that
\[
 \Psi(F\cup H)-\Psi(F)-\Psi(H)
 =R_D(u)+R_D(v)-R_D\bigl((u+v)\bmod C\bigr).
\]
Thus, to prove~\eqref{eq:psi-superadditivity}, it suffices
to show that $R_D$ is subadditive under addition modulo $C$.

We extend $R_D$ to a continuous function of period $C$.
Set $R_D(C)=R_D(0)=0$ and, for each integer $0\leq j<C$, put
\[
 R_D(j+t)=(1-t)R_D(j)+tR_D(j+1)\qquad(0\leq t\leq1).
\]
For $0\leq t<C$ and $m\in\mathbb Z$, define $R_D(t+mC)=R_D(t)$.
Since $R_D$ has period $C$, we have
$R_D((u+v)\bmod C)=R_D(u+v)$ for all integers $u,v\in[0,C)$. To establish subadditivity modulo $C$, it
therefore suffices to prove that
\begin{equation}\label{eq:residue-subadditivity}
 R_D(u+v)\leq R_D(u)+R_D(v)\qquad(0\leq u,v<C).
\end{equation}

We prove~\eqref{eq:residue-subadditivity} for all real
$u,v\in[0,C)$ by showing that $R_D$ is concave on $[0,C]$.
To determine the slope of $R_D$ on each interval of the
partition~\eqref{eq:residue-partition},
fix an integer $0\leq x<D$. It follows from
\hyperlink{def-RD}{the definition of $R_D$} that
\[
 R_D(\mathsf T_x+q)-R_D(\mathsf T_x)
 =(2D-2-3x)q\qquad(q=0,\ldots,x).
\]
At the right endpoint $\mathsf T_{x+1}$, we have
\[
 R_D(\mathsf T_{x+1})-R_D(\mathsf T_x)
 =(D-x-1)(x+1)(x+2)-(D-x)x(x+1)
 =(2D-2-3x)(x+1).
\]
By interpolation, $R_D$ is linear on each interval
$[\mathsf T_x,\mathsf T_{x+1}]$ with slope $2D-2-3x$.
Since the slope decreases by $3$ from one interval to the next,
$R_D$ is concave on $[0,C]$.

If $u=0$ or $v=0$, equality holds in~\eqref{eq:residue-subadditivity}
since $R_D(0)=0$. Suppose that $u,v>0$.
If $u+v\leq C$, then $u,v\in(0,u+v)$. Since $R_D$ is concave on
$[0,u+v]$ and $R_D(0)=0$, we have
\[
 R_D(u)\geq\frac{u}{u+v}R_D(u+v),\qquad
 R_D(v)\geq\frac{v}{u+v}R_D(u+v).
\]
Adding the two inequalities proves~\eqref{eq:residue-subadditivity} in this case.

Suppose now that $u+v>C$ and put $a=u+v-C$.
Since $u,v<C$, we have $0<a<\min\{u,v\}$.
Applying the concavity of $R_D$ on $[a,C]$ at $u$ and $v$ and
using $R_D(C)=0$, we obtain
\[
 R_D(u)\geq\frac{C-u}{C-a}R_D(a),\qquad
 R_D(v)\geq\frac{C-v}{C-a}R_D(a).
\]
Adding the lower bounds for $R_D(u)$ and $R_D(v)$, we obtain
\[
 R_D(u)+R_D(v)\geq
 \frac{(C-u)+(C-v)}{C-a}R_D(a)=R_D(a),
\]
since $(C-u)+(C-v)=C-a$. As $R_D$ has period $C$ and $u+v=a+C$,
we have $R_D(a)=R_D(u+v)$, which proves~\eqref{eq:residue-subadditivity}.

Applying~\eqref{eq:residue-subadditivity} with $u=h_D(F)$ and $v=h_D(H)$
proves~\eqref{eq:psi-superadditivity}. For $H=K_s$, we obtain
\[
 \Psi(F\cup K_s)\geq\Psi(F)+\Psi(K_s).
\]
It therefore remains to prove that $\Psi(K_s)\geq0$ for every $s\geq1$.

Put $w_s=(s-D)(s-D-1)/2$, so that $\binom{s}{2}-Ds=w_s-C$.
Each vertex of $K_s$ has degree $s-1$ and $P(K_s)=0$.
By \hyperlink{def-residue}{the definition of $h_D$} and~\eqref{eq:intro-cost}, we obtain
\begin{equation}\label{eq:clique-cost}
 h_D(K_s)=w_s\bmod C,\qquad
 \mathcal E_D(K_s)=s(s-D)(s-D-1)=2sw_s.
\end{equation}
Substituting~\eqref{eq:clique-cost} into the definition of $\Psi$,
we obtain $\Psi(K_s)=2sw_s-R_D(w_s\bmod C)$.
Since $R_D$ has period $C$, we have $R_D(w_s\bmod C)=R_D(w_s)$ and hence
\[
 \Psi(K_s)=2sw_s-R_D(w_s).
\]
For $1\leq s\leq D$, we have $w_s=\mathsf{T}_{D-s}$.
Taking $x=D-s$ and $q=0$ in \hyperlink{def-RD}{the definition of $R_D$},
we obtain $R_D(w_s)=2sw_s$. For $s=D+1$, $w_s=R_D(w_s)=0$.
Thus $\Psi(K_s)=0$ for $1\leq s\leq D+1$.
If $s>D+1$, then $w_s>0$. Since $R_D(0)=0$ and each linear
piece of $R_D$ has slope at most $2D-2$, we have
$R_D(w_s)\leq(2D-2)w_s<2sw_s$, so $\Psi(K_s)>0$. This proves that
\[
 \Psi(F\cup K_s)\geq\Psi(F)+\Psi(K_s)\geq\Psi(F)
 \qquad(s\geq1).
\]

\begin{claim}\label{clm:component-equality}
Let $J_1,\ldots,J_\ell$ be the components of a graph $J$. For
$1\leq i\leq\ell$, put $h_i=h_D(J_i)$. Suppose that, for some
$p\in\{0,\ldots,\ell\}$, $h_i>0$ for $1\leq i\leq p$ and $h_i=0$
for $p<i\leq\ell$. Then
\[
 \Psi(J)\geq\sum_{i=1}^{\ell}\Psi(J_i).
\]
Equality holds if and only if either $p\in\{0,1\}$ or both $p\geq2$
and $\sum_{i=1}^p(C-h_i)\leq D$.
\end{claim}

\begin{proof}[Proof of Claim~\ref{clm:component-equality}]
Since $v(J)=\sum_{i=1}^{\ell}v(J_i)$ and $e(J)=\sum_{i=1}^{\ell}e(J_i)$,
it follows from \hyperlink{def-residue}{the definition of $h_D$} that
$h_D(J)\equiv\sum_{i=1}^{\ell}h_i\pmod C$.
As $R_D$ has period $C$, we have
$R_D(h_D(J))=R_D\bigl(\sum_{i=1}^{\ell}h_i\bigr)$.
By~\eqref{eq:intro-cost}, $\mathcal E_D(J)=\sum_{i=1}^{\ell}\mathcal E_D(J_i)$.
Thus the terms involving $\mathcal E_D$ cancel when we subtract
$\sum_{i=1}^{\ell}\Psi(J_i)$ from $\Psi(J)$, and we obtain
\[
 \Psi(J)-\sum_{i=1}^{\ell}\Psi(J_i)
 =\sum_{i=1}^{\ell}R_D(h_i)-R_D\Bigl(\sum_{i=1}^{\ell}h_i\Bigr)\geq0,
\]
where the inequality follows by applying~\eqref{eq:psi-superadditivity}
successively to the components $J_1,\ldots,J_\ell$.
Since $h_i=0$ for $p<i\leq\ell$ and $R_D(0)=0$, we have
$\Psi(J)=\sum_{i=1}^{\ell}\Psi(J_i)$ when $p=0$ or $p=1$.
For $p\geq2$, it suffices to prove that for all
$h_1,\ldots,h_p\in\{1,\ldots,C-1\}$,
\[
 R_D\Bigl(\sum_{i=1}^p h_i\Bigr)=\sum_{i=1}^p R_D(h_i)
 \quad\text{if and only if}\quad \sum_{i=1}^p(C-h_i)\leq D.
\]

We proceed by induction on $p$. For $p=2$, put $u=h_1$ and $v=h_2$.
In the proof of~\eqref{eq:residue-subadditivity}, we used
the concavity of $R_D$ on $[0,u+v]$ and $[u+v-C,C]$ for $u+v\leq C$
and $u+v>C$, respectively. To determine when equality holds, recall
that a concave function agrees with its chord at an interior point
if and only if it is linear on the entire interval.

Suppose first that $u+v\leq C$. Since $u$ and $v$ are positive integers,
$2\leq u+v\leq C$. Thus $D\geq2$ and $C=\binom{D+1}{2}>D$, so
$(C-u)+(C-v)=2C-(u+v)\geq C>D$.
To prove the claim in this case, it therefore suffices to show
that~\eqref{eq:residue-subadditivity} is strict.
The slope of $R_D$ changes at $\mathsf T_1=1\in(0,u+v)$, so $R_D$
is not linear on $[0,u+v]$. By concavity, the graph of $R_D$ lies strictly
above the chord joining $(0,0)$ and $(u+v,R_D(u+v))$ at both $u$ and $v$.
Hence
\[
 R_D(u)+R_D(v)>
 \frac{u}{u+v}R_D(u+v)+\frac{v}{u+v}R_D(u+v)=R_D(u+v).
\]

It remains to consider the case $u+v>C$. Put $a=u+v-C$.
As in the proof of~\eqref{eq:residue-subadditivity}, we use the chord
joining $(a,R_D(a))$ and $(C,0)$ to obtain
\[
 R_D(u)+R_D(v)\geq
 \frac{C-u}{C-a}R_D(a)+\frac{C-v}{C-a}R_D(a)=R_D(a)=R_D(u+v).
\]
Since $u,v<C$, both $u$ and $v$ lie in $(a,C)$. Thus the lower
bounds for $R_D(u)$ and $R_D(v)$ are attained simultaneously if and
only if $R_D$ is linear on $[a,C]$. The last change of slope on $[0,C]$
occurs at $\mathsf T_{D-1}=\mathsf T_D-D=C-D$. Hence equality holds
in~\eqref{eq:residue-subadditivity} precisely when $a\geq C-D$,
or equivalently, when $(C-u)+(C-v)=C-a\leq D$.

For $p\geq3$, put $a=(h_1+h_2)\bmod C$. Since $R_D$ has
period $C$, we have $R_D(a)=R_D(h_1+h_2)$. Applying~\eqref{eq:residue-subadditivity}
successively, we obtain
\[
 R_D\Bigl(\sum_{i=1}^p h_i\Bigr)
 =R_D\Bigl(a+\sum_{i=3}^p h_i\Bigr)
 \leq R_D(a)+\sum_{i=3}^p R_D(h_i)
 \leq \sum_{i=1}^p R_D(h_i).
\]

Suppose first that $R_D(\sum_{i=1}^p h_i)=\sum_{i=1}^p R_D(h_i)$.
Then $R_D(a)=R_D(h_1)+R_D(h_2)$. By the case $p=2$, we have
$(C-h_1)+(C-h_2)\leq D$.
Since $C<2C-D\leq h_1+h_2<2C$, we have $a=h_1+h_2-C>0$ and
$C-a=(C-h_1)+(C-h_2)$. As
$R_D(a+\sum_{i=3}^p h_i)=R_D(a)+\sum_{i=3}^p R_D(h_i)$,
we may apply the induction hypothesis to the $p-1$ positive residues
$a,h_3,\ldots,h_p$ to obtain
$\sum_{i=1}^p(C-h_i)=(C-a)+\sum_{i=3}^p(C-h_i)\leq D$.

Conversely, suppose that $\sum_{i=1}^p(C-h_i)\leq D$. Then
$(C-h_1)+(C-h_2)\leq D$ since each $C-h_i$ is positive. By the case
$p=2$, we have $R_D(a)=R_D(h_1+h_2)=R_D(h_1)+R_D(h_2)$.
Again $a=h_1+h_2-C>0$, so
$(C-a)+\sum_{i=3}^p(C-h_i)=\sum_{i=1}^p(C-h_i)\leq D$.
Applying the induction hypothesis to $a,h_3,\ldots,h_p$, we obtain
\[
 R_D\Bigl(\sum_{i=1}^p h_i\Bigr)
 =R_D\Bigl(a+\sum_{i=3}^p h_i\Bigr)
 =R_D(a)+\sum_{i=3}^p R_D(h_i)
 =\sum_{i=1}^p R_D(h_i).\qedhere
\]
\end{proof}

\setlength{\abovedisplayskip}{4pt plus 2pt minus 1pt}
\setlength{\belowdisplayskip}{4pt plus 2pt minus 1pt}
\setlength{\abovedisplayshortskip}{0pt plus 1pt}
\setlength{\belowdisplayshortskip}{3pt plus 1pt minus 1pt}
\setlength{\parskip}{3pt plus 1pt minus 1pt}
\setlength{\jot}{2pt}
Next, we derive necessary conditions for a graph to minimise $\Psi$ over
all finite graphs. By~\eqref{eq:intro-cost}, $\mathcal E_D$ takes nonnegative
integer values, and $R_D$ takes only finitely many integer values on
$\{0,\ldots,C-1\}$. Hence $\Psi$ is integer-valued and bounded below,
so it attains a minimum. The empty graph has $\Psi=0$, so it remains
to rule out a negative minimum.

\normalsize
\setlength{\parskip}{5pt}
\setlength{\jot}{3pt}
Let $J$ be a minimiser and put $h=h_D(J)$. Since we minimise over all
finite graphs, adding or deleting an edge or deleting a vertex cannot
decrease $\Psi$. We use the edge comparisons to bound the size of the
union of two closed neighbourhoods. The vertex comparison will then
allow us to bound the minimum degree of $J$.

For distinct $i,j\in V(J)$, put $U(i,j)=|N_J[i]\cup N_J[j]|$.
Suppose that $ij\notin E(J)$. Adding $ij$ affects only triples
$\{i,j,v\}$ with $v\in V(J)\setminus\{i,j\}$. If $v$ is adjacent to
exactly one of $i,j$, adding $ij$ creates an induced $P_3$. When $v$
is adjacent to both, the new edge completes a triangle. In either case
the contribution of $\{i,j,v\}$ to $Q=P+2N_3$ increases by one.
If neither $iv$ nor $jv$ is present, the contribution remains zero. Hence
\[
 Q(J+ij)-Q(J)=\bigl|(N_J[i]\cup N_J[j])\setminus\{i,j\}\bigr|=U(i,j)-2.
\]
Since $e(J+ij)=e(J)+1$ and $v(J+ij)=v(J)$, it follows
from~\eqref{eq:cost-q} that
\begin{equation}\label{eq:edge-insertion}
 \mathcal E_D(J+ij)-\mathcal E_D(J)
 =3(U(i,j)-2)-4(D-1)=3U(i,j)-4D-2.
\end{equation}

Identity~\eqref{eq:edge-insertion} holds for every graph.
If $ij\in E(J)$, deleting $ij$ leaves $N_J[i]\cup N_J[j]$ unchanged,
since each endpoint belongs to its own closed neighbourhood.
Applying~\eqref{eq:edge-insertion} to $J-ij$, we obtain
$\mathcal E_D(J)-\mathcal E_D(J-ij)=3U(i,j)-4D-2$.

An edge deletion decreases $e(J)-Dv(J)$ by one and an insertion increases
it by one. As $R_D$ has period $C$, the corresponding values of $R_D$
are $R_D(h-1)$ and $R_D(h+1)$, respectively.
For an edge $ij$ we have $\Psi(J)\leq\Psi(J-ij)$, and for a nonedge $ij$
we have $\Psi(J)\leq\Psi(J+ij)$. Substituting the changes in $\mathcal E_D$
and $R_D$ into these inequalities, we obtain
\begin{equation}\label{eq:toggle-optimal}
 3U(i,j)-4D-2
 \begin{cases}
 \leq R_D(h)-R_D(h-1),&ij\in E(J),\\
 \geq R_D(h+1)-R_D(h),&ij\notin E(J),\ i\ne j.
 \end{cases}
\end{equation}

We next compare $\Psi(J)$ with $\Psi(J-i)$ for $i\in V(J)$.
Put $S_i=N_J[i]$, $d_i=d_J(i)$ and $\widehat d_i=|S_i|=d_i+1$.
To compute $Q(J)-Q(J-i)$, we classify the triples containing $i$
according to the number of neighbours of $i$ in the triple.

Two neighbours of $i$ form a triangle with $i$ if they are adjacent
and an induced path otherwise. Their total contribution is
$2\binom{d_i}2-\overline e_J(S_i)$, since each missing pair in $S_i$
consists of two neighbours of $i$. If $u$ is adjacent to $i$
and $v\notin S_i$, then $\{i,u,v\}$ contributes one precisely when
$uv$ is an edge from $S_i$ to $V(J)\setminus S_i$. Each such edge
determines one triple. Triples containing no neighbour of $i$ contribute
zero. Thus $Q(J)-Q(J-i)=2\binom{d_i}2+z_i$, where
\begin{equation}\label{eq:neighbourhood-difference}
 z_i=e_J(S_i,V(J)\setminus S_i)-\overline e_J(S_i).
\end{equation}
Deleting $i$ removes one vertex and $d_i$ edges. By~\eqref{eq:cost-q},
\[
 \mathcal E_D(J)-\mathcal E_D(J-i)
 =3d_i(d_i-1)+3z_i-4(D-1)d_i+D(D-1).
\]
Put $L_i=D-d_i$. Since $e(J-i)-Dv(J-i)=e(J)-Dv(J)+L_i$,
we have $R_D(h_D(J-i))=R_D(h+L_i)$. Substituting $d_i=D-L_i$
and using $\Psi(J)\leq\Psi(J-i)$, we obtain
\begin{equation}\label{eq:vertex-deletion}
 \mathcal E_D(J)-\mathcal E_D(J-i)
 =3z_i-(2D-2)L_i+3L_i(L_i-1)
 \leq R_D(h)-R_D(h+L_i).
\end{equation}

The bounds in~\eqref{eq:toggle-optimal} and~\eqref{eq:vertex-deletion}
hold for every minimiser. To obtain a strict bound for nonedges,
we now restrict the choice of $J$. Until the end of Lemma~\ref{thm:reduction},
assume that $J$ is nonempty, has no clique component and satisfies
$\Psi(J+ij)>\Psi(J)$ for every nonedge $ij$. These conditions hold
if the minimum is negative and we choose a minimiser with the fewest
vertices and then the most edges. Indeed, removing a clique component
cannot increase $\Psi$, and adding a missing edge preserves the number
of vertices.

If $h=0$, then $R_D(h)=0$ and $0\leq\mathcal E_D(J)=\Psi(J)\leq0$.
By~\eqref{eq:intro-cost}, every component of $J$ would be a clique of
order $D$ or $D+1$, contrary to our assumptions. Thus $h>0$.
By the partition~\eqref{eq:residue-partition}, we may write
$h=\mathsf T_x+q$ with $1\leq x\leq D-1$ and $0\leq q\leq x$. Put
\[
 b=D-x,\qquad K=D+b+1,\qquad \lambda=2D-2-3x.
\]
To evaluate the differences in~\eqref{eq:toggle-optimal}, recall from the
proof of~\eqref{eq:residue-subadditivity} that $R_D$ has slope $\lambda$
on $[\mathsf T_x,\mathsf T_{x+1}]$. Since $0\leq q\leq x$, we have
$\mathsf T_x\leq h<h+1\leq\mathsf T_{x+1}$. For $q>0$ we also
have $h-1\geq\mathsf T_x$. If $q=0$, then $h=\mathsf T_x$ and
$[h-1,h]\subseteq[\mathsf T_{x-1},\mathsf T_x]$, where the slope is
$\lambda+3$. Hence
\[
 R_D(h+1)-R_D(h)=\lambda,\qquad
 R_D(h)-R_D(h-1)=\lambda+3\,\mathbf 1_{q=0}.
\]
For $ij\in E(J)$, substituting $\lambda=3(K-1)-4D-2$
into~\eqref{eq:toggle-optimal} yields $U(i,j)\leq K-1+\mathbf 1_{q=0}$.
If $ij$ is a nonedge, then $\Psi(J+ij)>\Psi(J)$ and hence
$3U(i,j)-4D-2>\lambda$, or equivalently $U(i,j)>K-1$.
By the integrality of $U(i,j)$, we conclude that
\begin{equation}\label{eq:strict-unions}
 U(i,j)\leq K-\mathbf 1_{q>0}\quad(ij\in E(J)),\qquad
 U(i,j)\geq K\quad(ij\notin E(J),\ i\ne j).
\end{equation}

Finally, we bound the minimum closed degree of $J$ in preparation for
Section~\ref{sec:deletion}. Choose a vertex $w$ of minimum degree and
put $S=N_J[w]$, $s=|S|$, $Y=J-S$ and $t=L_w=D+1-s$.
We use~\eqref{eq:vertex-deletion} to prove $b\leq s\leq D$ and
\eqref{eq:strict-unions} to exclude $s=b$.

Let $A$ be the number of missing pairs in $S$ and $B$ the number of
edges between $S$ and $V(Y)$. By~\eqref{eq:neighbourhood-difference},
$z_w=B-A$. Since $d_i\geq d_w=s-1$ for each
$i\in S$, every vertex of $S$ has at least as many neighbours in $Y$
as non-neighbours in $S$ other than itself. Summing over $S$, we obtain
$B\geq2A$. Thus $z_w\geq A$, and $z_w=0$ would imply
$A=B=0$, making $J[S]$ a clique component. It follows that $z_w>0$, and
\eqref{eq:vertex-deletion} with $i=w$ implies
\begin{equation}\label{eq:minimum-deletion}
 A\leq z_w\leq U_0(t):=
 \frac{(2D-2)t-3t(t-1)+R_D(h)-R_D(h+t)}{3}.
\end{equation}

The desired bounds $b\leq s\leq D$ are equivalent to $1\leq t\leq x+1$.
Since $U_0(t)>0$, we determine where $U_0$ can be positive.
For each integer $\ell$, let $\nu(\ell)$ be the unique index in
\eqref{eq:residue-partition} with
$\mathsf T_{\nu(\ell)}\leq\ell\bmod C<\mathsf T_{\nu(\ell)+1}$.
On each interval of~\eqref{eq:residue-partition}, the slope of $R_D$
is constant, as shown in the proof of~\eqref{eq:residue-subadditivity}.
Since $R_D$ has period $C$, we have
\begin{equation}\label{eq:residue-increment}
 R_D(\ell+1)-R_D(\ell)=2D-2-3\nu(\ell)\qquad(\ell\in\mathbb Z).
\end{equation}
Substituting into the definition of $U_0$ in~\eqref{eq:minimum-deletion},
we obtain
\begin{equation}\label{eq:minimum-increments}
 U_0(j+1)-U_0(j)=\nu(h+j)-2j\qquad(j\in\mathbb Z).
\end{equation}
The differences in~\eqref{eq:minimum-increments} decrease strictly since
$\nu(\ell+1)\leq\nu(\ell)+1$, even when the residue returns to zero.
They are nonnegative for $j\leq0$, so $U_0(t)\leq U_0(0)=0$ for $t\leq0$.

For $0\leq j\leq x-q$ we have $\nu(h+j)=x$, as
$h+j<\mathsf{T}_{x+1}$. Moreover, $(h+j)\bmod C\leq h+j<\mathsf{T}_{x+2}$
for $0\leq j\leq x+1$, so $\nu(h+j)\leq x+1$ throughout this range.
Summing~\eqref{eq:minimum-increments} for $0\leq j\leq x$, we obtain
\[
 U_0(x+1)=\sum_{j=0}^x\bigl(\nu(h+j)-2j\bigr)
 \leq (x+1-q)x+q(x+1)-x(x+1)=q.
\]
By~\eqref{eq:minimum-increments}, $U_0(x+2)\leq q-(x+1)<0$,
and all subsequent differences are negative. Thus $1\leq t\leq x+1$,
or equivalently $b\leq s\leq D$.

Suppose now that $s=b$. Then $t=x+1$ and
$z_w\leq U_0(x+1)\leq q$ by~\eqref{eq:minimum-deletion}.
We show that $S$ induces a clique and that removing it would decrease $\Psi$.

If $ij$ is a missing pair in $S$, each of the other $A-1$ missing pairs has an
endpoint in $S\setminus\{i,j\}$. Summing the degree inequalities
$d_v\geq s-1$ over $v\in S\setminus\{i,j\}$, we find that at least
$A-1$ edges join $S\setminus\{i,j\}$ to $V(Y)$. At most $B-(A-1)$
edges from $S$ to $V(Y)$ can therefore meet $i$ or $j$. Since $q\leq D-1$,
we have
\[
 U(i,j)\leq b+B-(A-1)=b+z_w+1\leq b+q+1<K,
\]
contrary to~\eqref{eq:strict-unions}. Thus $J[S]=K_b$ and
$0<B=z_w\leq q$.

For every $y\in V(Y)$, the pair $wy$ is a nonedge, so
$b+|N_Y[y]|=U(w,y)\geq K$ by~\eqref{eq:strict-unions}.
To compare $\Psi(J)$ with $\Psi(Y)$, start with $K_b\cup Y$ and
restore the $B$ edges between $S$ and $V(Y)$ one at a time.
When an edge $iy$ with $i\in S$ and $y\in V(Y)$ is restored, the
union of the two closed neighbourhoods contains $S\cup N_Y[y]$.
By~\eqref{eq:edge-insertion}, each insertion increases $\mathcal E_D$
by at least $3K-4D-2=\lambda+3$. Summing over the $B$ edges, we obtain
\[
 \mathcal E_D(J)-\mathcal E_D(Y)
 \geq\mathcal E_D(K_b)+(\lambda+3)B
 =R_D(\mathsf{T}_x)+(\lambda+3)B.
\]
Since $h_D(K_b)=\mathsf{T}_x$ by~\eqref{eq:clique-cost},
it follows from \hyperlink{def-residue}{the definition of $h_D$} that
$h_D(Y)\equiv h-\mathsf{T}_x-B=q-B\pmod C$.
As $0\leq q-B\leq x\leq\mathsf{T}_x<C$, we have $h_D(Y)=q-B$.
The slope of $R_D$ on each interval of~\eqref{eq:residue-partition}
to the left of $\mathsf T_x$ is at least $\lambda+3$. Since $R_D(0)=0$,
we have $R_D(q-B)\geq\lambda(q-B)$. Using $R_D(h)=R_D(\mathsf{T}_x)+\lambda q$
and the minimality of $\Psi(J)$, we conclude that
\[
 0\geq\Psi(J)-\Psi(Y)
 \geq R_D(q-B)-\lambda(q-B)+3B\geq3B>0.
\]
Thus $s=b$ is impossible, and we have proved
\begin{equation}\label{eq:minimum-range}
 b<\min_{i\in V(J)}\widehat d_i\leq D.
\end{equation}

\subsection{Vertex deletion and duplication}\label{sec:deletion}

Suppose that the minimum of $\Psi$ is negative. Among all minimisers
with the fewest vertices, choose $J$ with the most edges.
To obtain a contradiction, it suffices to find a vertex $v$ for which
$\Psi(J-N_J[v])=\Psi(J)$. We identify such a vertex by comparing
the effects of deleting a vertex and adding a copy of it.

The comparisons below apply to every minimiser $J$ satisfying the
assumptions used to prove~\eqref{eq:minimum-range}.
For $i\in V(J)$, recall $z_i$ from~\eqref{eq:neighbourhood-difference}
and put
\begin{equation}\label{eq:vertex-parameters}
 a_i=\widehat d_i-b,\qquad \delta_i=D-\widehat d_i=x-a_i,\qquad
 \pi_i=z_i-\delta_i a_i.
\end{equation}
By~\eqref{eq:minimum-range}, all $a_i$ are positive and at least one
$\delta_i$ is nonnegative. For each $i$ with $\delta_i\geq0$, we claim that
\begin{equation}\label{eq:twins}
 \min\{q,\delta_i\}\leq\pi_i\leq\max\{q,a_i\}.
\end{equation}

Form $J_i^+$ by adding a \emph{true twin} of $i$, a vertex adjacent
precisely to the vertices of $N_J[i]$.
Deletion of $i$ and addition of its twin change $e(J)-Dv(J)$ by
$\delta_i+1$ and $-\delta_i$, respectively. To compute the changes in
$\mathcal E_D$, substitute $L_i=\delta_i+1$ and $z_i=\delta_i a_i+\pi_i$
into~\eqref{eq:vertex-deletion}. For the twin, apply the same identity in
$J_i^+$ and reverse the deletion. The enlarged closed neighbourhood has
the same missing pairs and the same edges to its complement as $N_J[i]$,
so the twin has parameter $z_i$ and degree $\widehat d_i$. Thus
\begin{equation}\label{eq:vertex-changes}
 \begin{aligned}
 \mathcal E_D(J-i)-\mathcal E_D(J)&=\lambda(\delta_i+1)+3(a_i-\pi_i),\\
 \mathcal E_D(J_i^+)-\mathcal E_D(J)&=-\lambda\delta_i+3(\pi_i-\delta_i).
 \end{aligned}
\end{equation}

Fix $i$ with $\delta_i\geq0$ and write $u_+=\max\{u,0\}$ for real $u$.
We first derive the lower bound on $\pi_i$ by adding a twin.
Since $\delta_i=x-a_i<x$ and $h=\mathsf T_x+q$, the interval
$[h-\delta_i,h]$ extends to the left of $\mathsf T_x$ by
$(\delta_i-q)_+$. The slope of $R_D$ is $\lambda+3$ on this portion
and $\lambda$ on the rest. Hence
\[
 R_D(h-\delta_i)-R_D(h)=-\lambda\delta_i-3(\delta_i-q)_+.
\]
By~\eqref{eq:vertex-changes} and $\Psi(J_i^+)\geq\Psi(J)$, we have
$\pi_i\geq\delta_i-(\delta_i-q)_+=\min\{q,\delta_i\}$.

For the upper bound, delete $i$. Since
$h+\delta_i+1=\mathsf T_{x+1}+q-a_i$, the interval $[h,h+\delta_i+1]$
extends beyond $\mathsf T_{x+1}$ by $(q-a_i)_+$.
If $\mathsf T_{x+1}<C$, this portion lies in the next interval,
where the slope is $\lambda-3$. If $\mathsf T_{x+1}=C$, every slope
in the next period is at least $\lambda$. In either case
\[
 R_D(h+\delta_i+1)-R_D(h)\geq\lambda(\delta_i+1)-3(q-a_i)_+.
\]
It follows from~\eqref{eq:vertex-changes} and $\Psi(J-i)\geq\Psi(J)$
that $\pi_i\leq a_i+(q-a_i)_+=\max\{q,a_i\}$.
This completes the proof of~\eqref{eq:twins}. The upper bound is strict
whenever $\Psi(J-i)>\Psi(J)$.

The upper bound on $\pi_i$ suggests choosing a vertex for which
$\pi_i-q$ is as small as possible relative to $a_i$. Put
\begin{equation}\label{eq:theta-choice}
 \theta=\min_{i\in V(J)}\frac{\pi_i-q}{a_i}.
\end{equation}
Applying~\eqref{eq:twins} at a vertex with $\delta_i\geq0$, we find that
$\theta\leq1$, with equality possible only if $q=0$ and $J-i$ is also
a minimiser. For a vertex $v$ attaining $\theta<1$, we first bound the
number of induced paths on three vertices containing $v$. We then use
this bound to show that deleting $N_J[v]$ preserves the minimum of $\Psi$.

\begin{proposition}\label{thm:local}
Suppose $\theta<1$ and let $v$ attain the minimum defining $\theta$.
Omit the subscript $v$ on $\widehat d,a,\delta,\pi,z$. Put $S=N_J[v]$,
$Y=J-S$ and $c=K-\widehat d=D+1-a$. Let $A$ count the missing pairs in
$S$ and $B$ the edges between $S$ and $V(Y)$. Then $\theta\ne0$ and
\[
 A\leq W,\qquad P_v:=A+B\leq3W,\qquad W=\pi-\frac{\min\{q,\pi\}}{1-\theta}.
\]
If $\theta>0$, then $\delta\in\{-1,0,1\}$, $q<(1-\theta)a$ and
$W=\theta(a-q/(1-\theta))$. If $\theta<0$, then $\delta=0$,
$-1<\theta\leq-1/2$ and $0<\pi<q$.
\end{proposition}

\begin{proof}
An induced path on three vertices containing $v$ is determined by
a missing pair in $S$ if $v$ is its middle vertex, and by an edge from
$S$ to $V(Y)$ if $v$ is an endpoint. Thus $P_v=A+B$, whereas
$z=B-A=\delta a+\pi$. We will bound $A$ and $P_v$ by comparing the
effect of removing $S$ with that of replacing $v$ by a twin of a neighbour.

For $i\in S$, let $A_i=S\setminus N_J[i]$ and $B_i=N_J(i)\cap V(Y)$.
Put $\alpha_i=|A_i|$ and $\beta_i=|B_i|$. Since $N_J[i]$ contains
$\widehat d-\alpha_i$ vertices of $S$ and $\beta_i$ vertices of $Y$,
the difference in closed degrees is
\[
 l_i:=\widehat d_i-\widehat d=\beta_i-\alpha_i.
\]
For $y\in V(Y)$, put $P_y=N_J(y)\cap S$, $p_y=|P_y|$ and
$e_y=|N_Y[y]|-c$. Since $vy$ is a nonedge,~\eqref{eq:strict-unions}
yields $\widehat d+|N_Y[y]|\geq K$, so $e_y\geq0$.
For a missing pair $ij$ in $S$, the same bound on $U(i,j)$ yields
\[
 H_{ij}:=|B_i\cup B_j|-c\geq |A_i\cap A_j|,
\]
since $N_J[i]\cup N_J[j]$ contains precisely $\widehat d-|A_i\cap A_j|$
vertices of $S$. All sums over $ij$ below count each missing pair in $S$ once.

We first compute $h_D(Y)$. Removing $S$ deletes $\widehat d$ vertices
and $\binom{\widehat d}2+z$ edges. Since $\widehat d=D-\delta$,
\[
 \binom{\widehat d}{2}-D\widehat d=-C+\frac{\delta(\delta+1)}2.
\]
Using $h=\mathsf T_x+q$, $x=a+\delta$ and $z=\delta a+\pi$, we obtain
\begin{equation}\label{eq:neighbourhood-residue}
 h_D(Y)\equiv h-\frac{\delta(\delta+1)}2-z
       =\mathsf T_a+q-\pi\pmod C.
\end{equation}

To compute $\mathcal E_D(J)-\mathcal E_D(Y)$, we compare $J$ with
$K_{\widehat d}\cup Y$. We first delete the $A$ edges of the clique on
$S$ that are absent from $J$ and then add the $B$ edges from $S$ to $V(Y)$.
Put $\tau=i_3(J[S])$. Deleting the $A$ edges changes $Q$ by
$-(\widehat d-2)A+\tau$. Indeed, each removed edge reduces the contribution
of each triple containing it by one, except that a triple losing all
three edges loses only two units. There are $\tau$ such triples.

We next add the $B$ edges between $S$ and $V(Y)$. In
$Q=\sum_i\binom{d_i}{2}-N_3$, the pairs consisting of one new edge and
one old edge contribute
\[
 (\widehat d-1)B-\sum_{i\in S}\alpha_i\beta_i+
 \sum_{y\in V(Y)}p_y(|N_Y[y]|-1).
\]
Two incident new edges contribute one unless their other endpoints are
adjacent, in which case the resulting triangle cancels their contribution.
At $i\in S$, the number of remaining pairs is
$m_i:=\overline e_J(B_i)$. At vertices of $Y$, the corresponding total
is $\sum_{ij}|B_i\cap B_j|$, since the two other endpoints must form
a missing pair in $S$.

To combine the counts, put
\[
 C_i=\sum_{y\in B_i}e_y+m_i\quad(i\in S),\qquad C_0=\sum_{i\in S}C_i.
\]
Since $|N_Y[y]|=c+e_y$ and $\widehat d+c=K$, the degree terms contribute
$(K-2)B+\sum_{i\in S}\sum_{y\in B_i}e_y$ before subtracting
$\sum_{i\in S}\alpha_i\beta_i$. Writing the latter sum as
$\sum_{ij}(|B_i|+|B_j|)$, we obtain
\[
 Q(J)-Q(K_{\widehat d}\cup Y)
 =-(\widehat d-2)A+\tau+(K-2)B-\sum_{ij}|B_i\cup B_j|+C_0.
\]
Each of the $A$ missing pairs satisfies $|B_i\cup B_j|=c+H_{ij}$.
Thus the change in $Q$ is $(K-2)z-L$, where
$L=\sum_{ij}H_{ij}-C_0-\tau$.
The number of edges increases by $z$. As $3(K-2)-4(D-1)=\lambda+3$
and $\mathcal E_D(K_{\widehat d})=\widehat d\,\delta(\delta+1)$
by~\eqref{eq:clique-cost}, it follows from~\eqref{eq:cost-q} that
\begin{equation}\label{eq:neighbourhood-removal}
 \mathcal E_D(J)-\mathcal E_D(Y)=\widehat d\,\delta(\delta+1)+(\lambda+3)z-3L.
\end{equation}

We now obtain an upper bound on $L$ from the choice of $v$.
Let $\tau_i$ count the independent triples of $J[S]$ containing $i$ and put
$G_i=\sum_{j\in A_i}H_{ij}-C_i-\tau_i$ for $i\in S$.
Replace $v$ by a true twin of $i\in S\setminus\{v\}$, keeping the new vertex
in $S$. The calculation of $\mathcal E_D(J)-\mathcal E_D(Y)$
in~\eqref{eq:neighbourhood-removal} uses only the partition and the fixed
values of $\widehat d=|S|$ and $c=K-|S|$. It therefore applies to the
modified graph as well. The twin adds $\alpha_i$ missing pairs in $S$
and $\beta_i$ edges to $Y$, so $B-A$ increases by $l_i$.
The new missing pairs repeat those at $i$, while $C_0$ and $\tau$
increase by $C_i$ and $\tau_i$. Thus $L$ increases by $G_i$ and the
change in $\mathcal E_D$ is $(\lambda+3)l_i-3G_i$.

Alternatively, deleting $v$ removes $\alpha_i$ edges from the cut of
$N_J[i]$ and $\beta_i$ missing pairs inside it. Adding the twin leaves
both counts unchanged. In the modified graph the twin therefore has
closed degree $\widehat d_i$ and parameter $z_i+l_i$.
Using the deletion identity in~\eqref{eq:vertex-changes} for $v$ and
then in reverse for the twin, we obtain the change
\[
 \lambda(\delta+1)+3(a-\pi)
 -\lambda(\delta_i+1)-3(a_i-\pi_i-l_i)
 =\lambda l_i+3(\pi_i-\pi).
\]
Equating the changes in $\mathcal E_D$ gives $G_i=l_i+\pi-\pi_i$.
By~\eqref{eq:theta-choice}, $\pi_i-q\geq\theta a_i$ and $\pi-q=\theta a$.
Since $a_i-a=l_i$, we conclude that
\begin{equation}\label{eq:twin-gain}
 G_i=l_i+\pi-\pi_i\leq(1-\theta)l_i\qquad(i\in S).
\end{equation}
For $i=v$, both sides vanish. Summing~\eqref{eq:twin-gain} over $S$,
we obtain
\[
 \sum_{i\in S}G_i\leq(1-\theta)\sum_{i\in S}l_i
 =(1-\theta)(z-A),
\]
since $\sum_{i\in S}l_i=B-2A=z-A$.

We now relate $\sum_{i\in S}G_i$ to $L$. Each missing pair is counted
at both endpoints and each independent triple at all three vertices,
so $\sum_{i\in S}G_i=2\sum_{ij}H_{ij}-C_0-3\tau$.
Furthermore, $\sum_{ij}|A_i\cap A_j|=3\tau$, as each independent
triple contributes once for each of its three pairs. In particular,
$\sum_{ij}H_{ij}\geq3\tau$, whence $\sum_{i\in S}G_i\geq L$.
Putting $F=\sum_{ij}(H_{ij}-|A_i\cap A_j|)\geq0$, we also have
\begin{equation}\label{eq:gain-identity}
 3L=2\sum_{i\in S}G_i-C_0-F.
\end{equation}
Since $2(z-A)=3z-P_v$, the two bounds on $L$ are
\begin{equation}\label{eq:gain-bounds}
 L\leq(1-\theta)(z-A),\qquad 3L\leq(1-\theta)(3z-P_v)-C_0.
\end{equation}

To deduce the claimed bounds on $A$ and $P_v$ from~\eqref{eq:gain-bounds},
it suffices to prove $L\geq M$, where
\[
 M=(1-\theta)(z-\pi)+\min\{q,\pi\}.
\]
Indeed, $(1-\theta)z-M=(1-\theta)W$ and $C_0\geq0$.
By~\eqref{eq:neighbourhood-residue}, $h_D(Y)\equiv\mathsf T_a+w\pmod C$,
where $w=q-\pi=-\theta a>-a$. To compare $R_D(h_D(Y))$ with the
linear pieces on either side of $\mathsf T_a$, put
\[
 R^*=(D-a)a(a+1)+(2D-2-3a)w+3\min\{w,0\}.
\]
Since $M=\delta(a+w)+\min\{q,\pi\}$, substituting $x=a+\delta$ and
$z=\delta a+\pi$ into~\eqref{eq:neighbourhood-removal} yields
\begin{equation}\label{eq:loss-decomposition}
 L=M+\frac{R_D(h_D(Y))-R^*}{3}+\frac{\Psi(Y)-\Psi(J)}3.
\end{equation}
By minimality, $\Psi(Y)\geq\Psi(J)$. We first show that
$R_D(h_D(Y))\geq R^*$ when $w\leq a+1$.

For $a<D$, we have $\mathsf T_{a-1}<\mathsf T_a+w\leq\mathsf T_{a+1}\leq C$.
The slopes on the two intervals meeting at $\mathsf T_a$ therefore yield
$R_D(h_D(Y))=R^*$. This also holds for $a=D$ and $w\leq0$.
If $a\geq D$ and $w\geq0$, both terms in $R^*$ involving $D$ are nonpositive.
For $a>D$ and $-a<w<0$, the slope $2D+1-3a$ is negative, so substituting
$-a$ for $w$ gives $R^*\leq a(a-1)(D-a+1)\leq0$.
In either case $R^*\leq0\leq R_D(h_D(Y))$ by concavity on $[0,C]$.

It remains to exclude $w>a+1$. If $\delta\geq0$, then
\eqref{eq:twins} implies $w=q-\pi\leq\max\{0,q-\delta\}\leq a$.
Thus $\delta<0$, so $q\leq x<a$ and $\pi=q-w<0$. For $a<D$, continue the linear pieces on
$[\mathsf T_j,\mathsf T_{j+1}]$ with slopes $2D-2-3j$ for $j\geq D$.
Beyond $C$ this continuation is nonpositive, so it bounds the periodic
function from below. Each breakpoint after $\mathsf{T}_a$ lowers
the slope by three. The number crossed is at most $w/(a+1)$ since
their successive distances are at least $a+1$. The contribution of
any one slope drop to the difference from the original affine
extension is at most $3(w-a-1)$. Consequently
\[
 \frac{R^*-R_D(h_D(Y))}{3}\leq\frac{w(w-a-1)}{a+1}
 <-\frac{w\pi}{a}=\theta\pi.
\]
Here $q<a$ ensures the strict inequality. For $a\geq D$ we have
$R^*\leq0$ and $\theta\pi>0$, so the same strict bound holds.
Now~\eqref{eq:loss-decomposition} would imply
$L>M-\theta\pi=(1-\theta)z$, contradicting
$L\leq(1-\theta)(z-A)$ in~\eqref{eq:gain-bounds}.
We have therefore proved $L\geq M$ and hence $A\leq W$ and $P_v\leq3W$.

To restrict $\theta$ and $\delta$, observe that $P_v>0$ since $S$ is
not a clique component. Thus $W>0$, excluding $\theta=0$ since
$\pi=q$ would give $W=0$. If $\theta>0$, then $W=\theta(a-q/(1-\theta))>0$,
so $\pi=q+\theta a<a$. For $\delta\leq-2$ this would give
$A\geq-z\ge2a-\pi>a>W$, and for $\delta\ge2$ it would give
$P_v\geq z\geq(2+\theta)a>3W$.

Suppose instead that $\theta<0$ and put $t_0=-\theta$. Now $W=t_0\pi/(1+t_0)>0$, so
$0<\pi=q-t_0a$. For $\delta\leq-1$ we have $\pi\leq(1-t_0)a$, whence
$A\geq a-\pi\geq t_0a>W$. If $\delta\geq1$, then $\pi\geq\delta$
by~\eqref{eq:twins}, since $\pi<q$. Thus $t_0\leq1$. Since
$\pi<q\leq a+\delta\le2\delta a$, we get $P_v\geq\delta a+\pi>3\pi/2\ge3W$.
Thus $\delta=0$, $t_0<1$ and $\pi\leq P_v\le3W$, giving $t_0\geq1/2$.
\end{proof}

To exclude $\theta<0$, we count the endpoints of edges between $S$ and $V(Y)$.
In the notation of Proposition~\ref{thm:local}, call $i\in S$ \emph{active}
if $\beta_i>0$ and $y\in V(Y)$ \emph{touched} if $p_y>0$.

\begin{lemma}\label{thm:active}
Suppose $\theta<1$. Then $\theta>0$. If $\delta\geq0$ and $L>0$,
there are at least $(x+1)/2-(\delta+1)+\mathbf1_{q>0}$ active vertices.
\end{lemma}

\begin{proof}
Every inactive $i$ has $\alpha_i=0$. Indeed $C_i=0$ and
$\sum_{j\in A_i}H_{ij}\geq\sum_{j\in A_i}|A_i\cap A_j|=2\tau_i$.
By~\eqref{eq:twin-gain},
$0\leq G_i\leq(1-\theta)l_i=-(1-\theta)\alpha_i$. Let $k_0$ count the active vertices.
For $y\in B_i$, the union $N_J[i]\cup N_J[y]$ misses $|A_i\setminus P_y|$
vertices of $S$ and contains $c+e_y+|B_i\setminus N_Y[y]|$ vertices of $Y$.
Since every vertex of $A_i\cup P_y$ is active, the edge bound
in~\eqref{eq:strict-unions} yields
\[
 e_y+\mathbf1_{q>0}\leq |A_i\setminus P_y|-|B_i\setminus N_Y[y]|
 \leq k_0-p_y.
\]
Substituting $a_y=c+e_y+p_y-b$ and $c-b=\delta+1$, we obtain
\[
 a_y\leq\delta+1+k_0-\mathbf1_{q>0}\qquad(p_y>0).
\]

Suppose $\delta\geq0$ and $L>0$. Then $B\geq A$ by
Proposition~\ref{thm:local}, and some missing pair has $H_{ij}>0$.
The number $m$ of touched vertices therefore exceeds $c$.
If they formed a clique, each would satisfy $e_y\geq m-c$, so
$C_0\geq\sum_y p_y e_y\geq B(m-c)$. Since $H_{ij}\leq m-c$ for every
missing pair in $S$, we would have $L\leq(m-c)(A-B)\leq0$.
Thus there are two nonadjacent touched vertices $y,y'$.
Applying~\eqref{eq:strict-unions} to this pair and using the upper
bound on $a_y$ at both vertices, we obtain
\[
 x+1=K-2b\leq U(y,y')-2b\leq a_y+a_{y'}
 \leq2\bigl(\delta+1+k_0-\mathbf1_{q>0}\bigr).
\]
Rearranging proves the lower bound on $k_0$.

If $\theta<0$, then $\delta=0$, $q>0$ and $0<\pi=q+\theta x\leq x/2$.
The proof of Proposition~\ref{thm:local} gives $L\geq M=\pi>0$. Each active $i$ has $\alpha_i\geq1$
since $|A_i\setminus P_y|\geq1$ for $y\in B_i$ when $q>0$. Hence
\[
 k_0\le2A=P_v-\pi\le3W-\pi<\pi/2\leq x/4,
\]
contrary to $k_0\geq(x+1)/2$ for $\delta=0$ and $q>0$.
As Proposition~\ref{thm:local} excludes $\theta=0$, we conclude that $\theta>0$.
\end{proof}

We now show that at most $c$ vertices are touched and use this bound
to prove $\Psi(Y)=\Psi(J)$.

\begin{lemma}\label{thm:reduction}
If $\theta<1$, then $\delta=q=L=M=C_0=0$ and $\Psi(Y)=\Psi(J)$.
Moreover $h_D(Y)=\mathsf{T}_{x-1}+f$ with $1\leq f=x-\pi<x$, and at most
$c$ vertices are touched.
\end{lemma}

\begin{proof}
By Proposition~\ref{thm:local} and Lemma~\ref{thm:active}, $0<\theta<1$.
Put $\sigma=1-\theta$, $f=\sigma a$ and $R=L-M$.
By Proposition~\ref{thm:local} and its proof, $R\geq0$ and
$f=a+q-\pi$ is an integer with $q<f<a$. As $\delta\geq-1$ and
$x\leq D-1$, we have $2\leq a=x-\delta\leq D$.
Thus $\mathsf T_a+q-\pi=\mathsf T_{a-1}+f<\mathsf T_a\leq C$.
It follows from~\eqref{eq:neighbourhood-residue} that
$h_D(Y)=\mathsf T_{a-1}+f$, so $R^*=R_D(h_D(Y))$.
Consequently~\eqref{eq:loss-decomposition} reduces to
\begin{equation}\label{eq:psi-remainder}
 \Psi(Y)-\Psi(J)=3R.
\end{equation}

To bound the number of touched vertices, we compare their contributions
to $\mathcal E_D(Y)$ with the value determined by~\eqref{eq:psi-remainder}.
Since $c=D+1-a$, substituting $x=a-1$ and $q=f$ in
\hyperlink{def-RD}{the definition of $R_D$} yields
\begin{equation}\label{eq:remaining-cost}
 \mathcal E_D(Y)=ca(a-1)+(2c-a-1)f+3R+\Psi(J).
\end{equation}
We also need an upper bound on $C_0+F+3R$.
By~\eqref{eq:gain-identity} and~\eqref{eq:twin-gain},
$C_0+F+3R=2\sum_{i\in S}G_i-3M\leq2\sigma(z-A)-3M$.
Substituting $z=(\delta+\theta)a+q$ and $M=\delta f+q$, we obtain
\begin{equation}\label{eq:cut-error}
 C_0+F+3R\leq T,\qquad
 T:=\sigma\bigl((2\theta-\delta)a-2A\bigr)-(1+2\theta)q.
\end{equation}

Suppose that at least $c+1$ vertices are touched. For each such $y$,
$|N_Y[y]|=c+e_y$, so its degree term in~\eqref{eq:intro-cost} is
\[
 (a-e_y)(a-1-e_y)=a(a-1)-2(a-1)e_y+e_y(e_y-1).
\]
Since $e_y$ is a nonnegative integer, the last term is nonnegative.
Also $\sum_{p_y>0}e_y\leq\sum_{y\in V(Y)}p_y e_y\leq C_0$.
Thus $\mathcal E_D(Y)\geq(c+1)a(a-1)-2(a-1)C_0$.
Comparing with~\eqref{eq:remaining-cost} and using $\Psi(J)\leq0$, we obtain
\[
 a(a-1)\leq V:=(2c-a-1)f+2(a-1)C_0+3R.
\]
We prove $V<a(a-1)$ in each of the three possible cases.
Throughout, we use $B=A+(\delta+\theta)a+q$ and~\eqref{eq:cut-error}
to eliminate $B$ and bound the terms involving $C_0$ and $R$.

Suppose first that $\delta\geq0$ and $\tau=0$. Then
$F=\sum_{ij}H_{ij}=L+C_0$, so $2C_0+4R\leq T-M$.
Since each touched vertex meets at least one of the $B$ edges,
$c+1\leq B$. Thus $V\leq(2B-a-3)f+a(T-M)$.
Substituting for $B$, $T$ and $M$, we obtain
\[
 V\leq \sigma(4\theta-1)a^2-3f-4\theta aq\leq \frac9{16}a^2-3f.
\]

Suppose next that $\delta\geq0$ and $\tau>0$. Any two vertices of an independent triple
in $S$ have a common nonneighbour there. For each pair $ij$ of the triple,
$|B_i\cup B_j|=c+H_{ij}\geq c+1$. Each edge from the triple to $Y$
is counted at most twice in the sum of the three union sizes,
so $3(c+1)\leq2B$. Consequently $V\leq(4B/3-a-3)f+2aT$.
Expanding $B$ and $T$ and discarding the nonpositive terms
$-8\sigma aA/3$ and $-(2+4\theta-4\sigma/3)aq$, we obtain
\[
 V\leq\sigma\left(\frac{16\theta-2\delta}{3}-1\right)a^2-3f
 \leq\frac{169}{192}a^2-3f.
\]

Finally, suppose that $\delta=-1$ and put $g=f-q=a-\pi>0$. Then $z=M=-g$, $A=B+g$,
and $A\leq W=\theta g/\sigma$ gives $\theta\geq1/2$ and
$B\leq(1/\sigma-2)g$. Since $c+1\leq B$, we have
$V\leq(2B-a-3)f+2aT$. Substituting $T=(4\theta-1)g-2\sigma B$
and using $g\leq f$ and $f=\sigma a$, we obtain
\[
 V\leq\sigma(8\theta-3)a^2-3f\leq\frac{25}{32}a^2-3f.
\]
For each numerical bound we used
$(1-\theta)(u\theta-v)\leq(u-v)^2/(4u)$ for $u>0$, by completing the square,
with $(u,v)=(4,1),(16/3,1),(8,3)$, respectively.
Thus $V\leq169a^2/192-3f<a(a-1)$ since $f\geq1$ and
$23a^2/192-a+3>0$, contradicting $V\geq a(a-1)$.

At most $c$ vertices are therefore touched. For every missing pair $ij$
in $S$, this implies $c\leq |B_i\cup B_j|\leq c$, so $H_{ij}=0$.
If $\delta\geq0$, then
$0\geq-C_0-\tau=L\geq M=\delta f+q\geq0$.
As $f>0$, we obtain $\delta=q=C_0=L=M=0$. Thus $R=0$ and
$\Psi(Y)=\Psi(J)$ by~\eqref{eq:psi-remainder}.
Now $a=x$, so $h_D(Y)=\mathsf T_{x-1}+f$ with $f=x-\pi\in[1,x-1]$,
as required.

It remains to rule out $\delta=-1$. We will show that removing $S$
together with all touched vertices would strictly decrease $\Psi$.
As before, put $g=f-q>0$. Then $a=x+1$, $c=b$,
$D=a+b-1$ and $K=a+2b$.
Let $T'$ be the set of touched vertices.
Since $A=B+g>0$, $S$ contains a missing pair. For every such pair $ij$,
$|B_i\cup B_j|=c\geq|T'|$ and $|A_i\cap A_j|\leq H_{ij}=0$.
Hence $B_i\cup B_j=T'$ and $A_i\cap A_j=\emptyset$.
Consequently, $\tau=0$, $G_i=-C_i$, $L=-C_0$
and $C_0\leq g$.
Also $B\leq(1/\sigma-2)g\leq a-2g$.
For distinct $y,y'\in T'$, we have $p_y+p_{y'}\leq B$ and
$e_y+e_{y'}\leq C_0$. Hence $U(y,y')\leq B+2c+C_0\leq K-g<K$.
By~\eqref{eq:strict-unions}, $T'$ induces a clique.

For every $y\in T'$ the set $I=P_y$ meets all missing pairs in $S$.
In fact $|I|\ge3$. Otherwise $1\leq|I|\le2$ and $\alpha_i\le2$ for
$i\in S\setminus I$. As shown in Lemma~\ref{thm:active}, $\beta_i\geq1$ whenever
$\alpha_i>0$, so $\alpha_i-\beta_i\leq1$. If equality holds, then
$-C_i=G_i\leq\sigma l_i=-\sigma<0$ by~\eqref{eq:twin-gain}, so $C_i\geq1$.
At most $\binom{|I|}2$ missing pairs lie inside $I$, and the $|I|$ edges
from $I$ to $y$ do not meet $S\setminus I$. Since $A-B=g$ and
$|I|-\binom{|I|}{2}=1$ for $|I|\in\{1,2\}$, we obtain the contradiction
\[
 g\geq C_0\geq\sum_{i\in S\setminus I}(\alpha_i-\beta_i)
 \geq A-\binom{|I|}{2}-B+|I|=g+1.
\]

Let $Z=Y-T'$ and let $j$ be the number of edges from $T'$ to $V(Z)$.
We show that $\Psi(J)>\Psi(Z)$ by first evaluating $\mathcal E_D$
on $J[S\cup T']$ and then estimating the contribution of these $j$ edges.

Since $T'$ induces a clique of size $c$, each $y\in T'$ has exactly
$e_y$ neighbours in $Z$. Using $p_y\geq3$ for every $y\in T'$, we obtain
\[
 3j=3\sum_{y\in T'}e_y\leq\sum_{y\in T'}p_y e_y\leq C_0\leq g.
\]
Put $\ell=f-j$. Since $3j\leq g=f-q\leq f$, we have $2j\leq\ell$
and $\ell>0$. Also $0<c\leq B\leq(1/\sigma-2)g$ implies $\sigma<1/2$.
Thus $\ell\leq f=\sigma a<a/2$.

Put $U=J[S\cup T']$ and $H=K_{D+1}\cup K_b$. Both graphs have
$K$ vertices. Since $|S|=D+1$, $|T'|=b$ and $A-B=g$, we have
$e(U)=e(H)-g$. Neither graph contains an independent triple.
Indeed, $T'$ is a clique, $\tau=0$ excludes independent triples in $S$,
and the neighbours in $S$ of each $y\in T'$ meet every missing pair in $S$.
The triple count at the start of Section~\ref{sec:triangles} therefore
gives $Q(U)-Q(H)=(K-2)(e(U)-e(H))$. Applying~\eqref{eq:cost-q}
to $U$ and $H$ and subtracting, we obtain
\[
 \mathcal E_D(U)-\mathcal E_D(H)
 =-\bigl(3(K-2)-4(D-1)\bigr)g=-(\lambda+3)g.
\]
By~\eqref{eq:clique-cost}, $\mathcal E_D(H)=R_D(\mathsf T_x)$ and
$h_D(H)=\mathsf T_x$. Hence $h_D(U)\equiv\mathsf T_x-g\pmod C$.
As the $j$ edges from $T'$ to $V(Z)$ are the only edges between $U$
and $Z$, we have
\[
 h_D(Z)\equiv h-h_D(U)-j\equiv q+g-j=\ell\pmod C.
\]
Since $0<\ell<a/2\leq D/2<C$, it follows that $h_D(Z)=\ell$.

Starting from $U\cup Z$, restore the $j$ edges one at a time.
For each such edge, the endpoint in $T'$ has at least $b+3$ vertices
in its closed neighbourhood in $U$. The endpoint in $Z$ has closed
degree at least $b+1-j$ in $Z$ by~\eqref{eq:minimum-range}.
These two neighbourhoods are disjoint and remain in the union of the
closed neighbourhoods at the time of insertion. Their combined size is at
least $2b+4-j=K-(a+j-4)$. By~\eqref{eq:edge-insertion}, we obtain
\[
 \mathcal E_D(J)-\mathcal E_D(Z)
 \geq R_D(\mathsf T_x)-(\lambda+3)g
       +j\bigl(\lambda+3-3(a+j-4)\bigr).
\]
Using $R_D(h)=R_D(\mathsf T_x)+\lambda q$ and $\ell=q+g-j$, we conclude that
\[
 \frac{\Psi(J)-\Psi(Z)}{3}
 \geq\frac{R_D(\ell)-(\lambda+3)\ell}{3}+q-j(a+j-4).
\]

It remains to show that $R_D(\ell)-(\lambda+3)\ell>3j(a+j-4)$.
For $0\leq i<\ell$, we have $\nu(i)\leq\mathsf T_{\nu(i)}\leq i$.
Since $x=a-1$, summing~\eqref{eq:residue-increment} over $i$ gives
\[
 \frac{R_D(\ell)-(\lambda+3)\ell}{3}
 =\sum_{i=0}^{\ell-1}\bigl(a-2-\nu(i)\bigr)
 \geq\frac{\ell}{2}(2a-\ell-3).
\]
Here we used $\sum_{i=0}^{\ell-1}i=\ell(\ell-1)/2$.
On the other hand, $2j\leq\ell$ and $a+\ell-3>0$ imply
$j(a+j-4)\leq \ell(a+\ell-3)/2$.
Combining the two estimates and using $q\geq0$, we obtain
\[
 \frac{\Psi(J)-\Psi(Z)}{3}\geq\frac{\ell}{2}(a-2\ell)>0,
\]
since $0<2\ell<a$. This contradicts the minimality of $\Psi(J)$.
\end{proof}

\begin{proof}[Proof of Theorem~\ref{thm:residue}]
Suppose that the minimum of $\Psi$ over all finite graphs is negative.
Among the minimisers of least order, choose $J$ with the most edges.
Since $\Psi$ vanishes on the empty graph, $J$ is nonempty.
By~\eqref{eq:psi-superadditivity} and the bound $\Psi(K_s)\geq0$
proved using~\eqref{eq:clique-cost}, removing a clique component cannot
increase $\Psi$. Thus $J$ has no clique
component, since otherwise we would obtain a minimiser of smaller order.
Moreover, $\Psi(J+ij)>\Psi(J)$ for every nonedge $ij$, since equality
would make $J+ij$ a minimiser of the same order with one more edge.

Choose $i$ with $\widehat d_i\leq D$ by~\eqref{eq:minimum-range}.
Since $J$ has the fewest vertices, $\Psi(J-i)>\Psi(J)$. The strict upper
bound in~\eqref{eq:twins} yields $\pi_i<\max\{q,a_i\}\leq q+a_i$,
so $\theta\leq(\pi_i-q)/a_i<1$.
Let $v$ attain the minimum defining $\theta$. By Lemma~\ref{thm:reduction},
$\Psi(J-N_J[v])=\Psi(J)$. Thus $J-N_J[v]$ is a minimiser of smaller
order than $J$, a contradiction. It follows that $\Psi_D(J)\geq0$
for every finite graph $J$.

Finally, let $G$ be an $(n,e)$-graph with $e>t_2(n)$ and take
$D=a^*_{k-1}$. Let $J^*$ be the complement of a canonical $(n,e)$-graph.
Applying $\Psi_D(\overline G)\geq0$ and
using~\eqref{eq:canonical-cost}, we obtain
$\mathcal E_D(\overline G)\geq R_D(h_D(\overline G))=\mathcal E_D(J^*)$.
It follows from~\eqref{eq:cost-triples} that
$N_3(G)\geq i_3(J^*)=h^*_3(n,e)$. Since $\overline{J^*}$ attains
equality, we conclude that $g_3(n,e)=h^*_3(n,e)$.
\end{proof}

\subsection{A weighted form of the arithmetic inequality}\label{sec:weighted}

For $e>t_2(n)$ and $D=a_{k-1}^*$, an $(n,e)$-graph $G$ minimises
$N_3(G)$ if and only if $\Psi_D(\overline G)=0$, by
Theorem~\ref{thm:residue}, \eqref{eq:cost-triples} and~\eqref{eq:canonical-cost}. We call a graph $J$ \emph{tight} at $D$
if $\Psi_D(J)=0$. Under the assumptions of Section~\ref{sec:deletion},
Lemma~\ref{thm:reduction} reduces the case $\theta<1$ to a smaller
tight graph. To treat $\theta=1$, we need a version of
Theorem~\ref{thm:residue} in which we can vary the weight of each
vertex independently. We derive it by replacing each vertex by a clique.

Assign a nonnegative mass $\mu_i$ to each vertex $i$ of a finite graph $J$.
For $i,j\in V(J)$, put $A_{ij}=\mathbf 1_{\{j\in N_J[i]\}}$.
All integrals are finite sums with respect to $\mu$, so
$\int f=\sum_i\mu_i f(i)$ and $\iint f=\sum_{i,j}\mu_i\mu_j f(i,j)$.
Write
\[
 N=\int 1,\qquad d^{\mu}_i=\int A_{ij}\,d\mu_j,\qquad B=\int d^\mu,\qquad
 P=\frac12\iiint A_{ij}A_{jl}(1-A_{il}).
\]
Thus $d_i^\mu$ is the mass of $N_J[i]$, and $P$ counts induced three-vertex
paths weighted by the product of their vertex masses.
Let $\mathcal E=\int(d^\mu-1)^2+P$ and extend $\rho(y)=y-y^{3/2}$
from $[0,1]$ to a continuous function of period one.
For any integer $\kappa$, put $y=B-2N+\kappa$. We claim that
\begin{equation}\label{eq:weighted-bound}
 \mathcal E\geq\rho(y).
\end{equation}
For a positive integer $L$, form $J_L$ by replacing each vertex $i$ of $J$
by a clique of size $n_i=\lfloor L\mu_i\rfloor$ and joining two such cliques
completely whenever the corresponding vertices are adjacent.
Write $v=v(J_L)$ and $w=e(J_L)$. We apply Theorem~\ref{thm:residue}
to $J_L$ with $D=L$ and evaluate both sides after division by $L^3$.

Every vertex in the clique replacing $i$ has closed degree
$D_i=\sum_j A_{ij}n_j$. An induced path on three vertices meets each
replacement clique at most once, since the vertices replacing a given
$i$ have identical closed neighbourhoods in $J_L$. By~\eqref{eq:intro-cost},
\[
 \frac{\mathcal E_L(J_L)}{L^3}
 =\sum_i\frac{n_i}{L}\Bigl(\frac{D_i}{L}-1\Bigr)
     \Bigl(\frac{D_i}{L}-1-\frac1L\Bigr)
  +\frac{1}{2L^3}\sum_{i,j,l}A_{ij}A_{jl}(1-A_{il})n_i n_j n_l.
\]
As $L\to\infty$, we have $n_i/L\to\mu_i$ and $D_i/L\to d_i^\mu$,
so $\mathcal E_L(J_L)/L^3\to\mathcal E$.
Moreover, $2w+v=\sum_i n_iD_i$ and $v=\sum_i n_i$, whence
$(w-Lv)/\mathsf T_L\to B-2N$. For $h=\mathsf T_x+q$ with $0\le q\le x<L$,
we have $h/\mathsf T_L=(x/L)^2+O(1/L)$ uniformly in $h$. Hence
\[
 \frac{R_L(h)}{L^3}
 =\Bigl(1-\frac{x}{L}\Bigr)\Bigl(\frac{x}{L}\Bigr)^2+O(1/L)
 =\rho(h/\mathsf T_L)+o(1).
\]
For $h=h_L(J_L)$, the numbers $h/\mathsf T_L$ and $(w-Lv)/\mathsf T_L$
differ by an integer. The continuity and period of $\rho$ therefore give
$R_L(h_L(J_L))/L^3\to\rho(y)$, proving~\eqref{eq:weighted-bound}.

We next determine how $\mathcal E-\rho(y)$ varies with the vertex masses.
It is useful to express $\mathcal E$ in terms of $N$, $B$ and the weighted
number of independent triples
\[
 \mathcal T=\frac16\iiint(1-A_{ij})(1-A_{jl})(1-A_{il}).
\]
In the expansion of $6\mathcal T$, the terms containing one factor
$A_{ij}$ or two such factors sum to $-3NB$ and $3\int(d^\mu)^2$,
respectively. Since $\iiint A_{ij}A_{jl}A_{il}=\int(d^\mu)^2-2P$, we obtain
\begin{equation}\label{eq:weighted-triples}
 \mathcal E=3\mathcal T-\frac{N^3}{2}+\frac{3NB}{2}-2B+N.
\end{equation}
In particular, two weighted graphs with the same $N$, $B$ and $\mathcal T$
have the same value of $\mathcal E$.

Suppose $0<y<1$ and put $\Psi_{\mathrm w}=\mathcal E-\rho(y)$,
$X=\sqrt y$, $\beta=1-X$ and $K=1+\beta$.
For each $i\in V(J)$, write $\partial_i$ for differentiation with respect
to $\mu_i$ and put $g_i=\tfrac13\partial_i\Psi_{\mathrm w}$.
Since $\partial_iN=1$ and $\partial_iB=2d_i^\mu$, we have
$\partial_i y=2(d_i^\mu-1)$. The independent triples containing $i$
contribute
\[
 2\partial_i\mathcal T
 =\iint (1-A_{ij})(1-A_{il})(1-A_{jl})\,d\mu_j\,d\mu_l.
\]
We differentiate~\eqref{eq:weighted-triples} and subtract
$\rho'(y)\partial_i y$ to compute $\partial_i\Psi_{\mathrm w}$.
Expanding the two factors involving $i$ in $2\partial_i\mathcal T$
and using $\rho'(y)=1-3X/2$, we obtain
\begin{equation}\label{eq:derivatives}
 g_i=\frac12\iint A_{ij}A_{il}(1-A_{jl})\,d\mu_j\,d\mu_l
       +\int A_{ij}(d_j^\mu-K)\,d\mu_j+\beta.
\end{equation}

For $i,j\in V(J)$, let $U_{ij}$ be the mass of $N_J[i]\cup N_J[j]$.
To compute $\partial_j g_i$, we differentiate the two integrals
in~\eqref{eq:derivatives} separately. By symmetry, differentiating the double integral
with respect to the mass in either variable gives the same contribution,
cancelling the factor $1/2$.
Their combined contribution is
\[
 A_{ij}\int A_{il}(1-A_{jl})\,d\mu_l=A_{ij}(U_{ij}-d_j^\mu).
\]
For the single integral, we use
$\partial_j d_l^\mu=A_{lj}$ and
$\partial_jK=\partial_j\beta=-(d_j^\mu-1)/X$.
As $N_J[i]\cap N_J[j]$ has mass $d_i^\mu+d_j^\mu-U_{ij}$, we obtain
\[
 \partial_jg_i
 =A_{ij}(U_{ij}-K)+d_i^\mu+d_j^\mu-U_{ij}
       +\frac{(d_i^\mu-1)(d_j^\mu-1)}X.
\]
Putting $a_i=d_i^\mu-\beta$ for $i\in V(J)$ and using $K=2-X$, we conclude that
\begin{equation}\label{eq:weighted-hessian}
 \frac13\partial_i\partial_j\Psi_{\mathrm w}
 =\frac{a_i a_j}{X}-(1-A_{ij})(U_{ij}-K).
\end{equation}

To evaluate the sum of the first derivatives weighted by the vertex masses,
integrate~\eqref{eq:derivatives} over $i$. The double integral contributes
$P$, since $i$ is the middle vertex of the induced path. In the single
integral, summing over $i$ first replaces $A_{ij}$ by $d_j^\mu$. Thus
\[
 \int g=P+\int(d^\mu)^2-KB+\beta N.
\]
Subtracting $\mathcal E=P+\int(d^\mu)^2-2B+N$ leaves $X(B-N)$.
Since $\rho(y)=\beta X^2$, it follows that
\begin{equation}\label{eq:weighted-g-sum}
 \int g=\mathcal E+X(B-N)=\Psi_{\mathrm w}+X(B-N+\beta X).
\end{equation}

For the second derivatives, we need the sum of $U_{ij}-K$ over ordered
nonadjacent pairs, weighted by $\mu_i\mu_j$. Such pairs have total
weight $N^2-B$. For each pair $i,j$, the vertices outside
$N_J[i]\cup N_J[j]$ have total mass $N-U_{ij}$ and are precisely the
vertices that complete the pair to an independent triple.
Each independent triple occurs in six orders, so
$\iint(1-A_{ij})(N-U_{ij})=6\mathcal T$.
Writing $U_{ij}-K=(N-K)-(N-U_{ij})$, we obtain
\begin{equation}\label{eq:integrals}
 \iint(1-A_{ij})(U_{ij}-K)=(N-K)(N^2-B)-6\mathcal T.
\end{equation}

We will use~\eqref{eq:integrals} when $\kappa\geq1$,
$N=\kappa-1+\beta$, $B=\kappa-1+\beta^2$ and $\mathcal E=\beta X^2$.
By~\eqref{eq:weighted-triples}, these values determine $\mathcal T$.
They are realised by an edgeless graph with $\kappa-1$ vertices of mass
one and one vertex of mass $\beta$. In this graph, a pair containing the
vertex of mass $\beta$ has $U_{ij}=1+\beta=K$. Each ordered pair of
distinct vertices of mass one contributes $2-K=X$. Hence
\begin{equation}\label{eq:weighted-pairs-tight}
 \iint(1-A_{ij})(U_{ij}-K)=(\kappa-1)(\kappa-2)X.
\end{equation}

\subsection{Characterisation of the triangle minimisers}

By Theorem~\ref{thm:residue} and Claim~\ref{clm:component-equality},
it suffices to classify the connected graphs that are tight at $D$.
We first consider the case of positive residue in which the minimum
closed degree is $b$. As in Section~\ref{sec:deletion}, we write
$h=h_D(J)=\mathsf T_x+q$, $b=D-x$, $\lambda=2D-2-3x$ and
$\widehat d_i=|N_J[i]|$.

\begin{lemma}\label{thm:minimum-degree}
Suppose $J$ is tight at $D$, $h_D(J)>0$ and $\min_i \widehat d_i=b$.
Then $J$ consists of a clique of order $b$ and cliques of orders
$D,D+1$, together with $q$ edges from the first clique to cliques of
order $D$. Each vertex of the first clique has neighbours in at most
one other clique.
\end{lemma}

\begin{proof}
Choose a vertex $w$ of minimum degree and put $S=N_J[w]$, $Y=J-S$.
Let $A$ count the missing pairs in $S$ and $B$ the edges from $S$ to $Y$.
By Theorem~\ref{thm:residue}, $J$ minimises $\Psi_D$.
Since $|S|=b$, we have $L_w=x+1$. The degree count
in~\eqref{eq:minimum-deletion} therefore gives
$A\leq z_w=B-A\leq U_0(x+1)\leq q$.
For every nonedge $ij$,~\eqref{eq:toggle-optimal} and
$R_D(h+1)-R_D(h)=\lambda$ imply $U(i,j)\geq D+b$.
If $ij$ were a missing pair in $S$, then $b\geq2$ and, as in the proof
of~\eqref{eq:minimum-range}, at most $B-(A-1)$ edges from $S$ to $Y$
would meet $i$ or $j$. This would give
$U(i,j)\leq b+z_w+1\leq D+1<D+b$.
Thus $J[S]=K_b$ and $B=z_w\leq q$.

We next show that $B=q$ and $\Psi_D(Y)=0$.
For every $y\in V(Y)$, the pair $wy$ is a nonedge, so
$b+|N_Y[y]|=U(w,y)\geq D+b$. Starting from $K_b\cup Y$, restore
the $B$ edges between $S$ and $Y$ one at a time.
For an edge with endpoint $y\in V(Y)$ the union of the closed
neighbourhoods contains $S\cup N_Y[y]$. By~\eqref{eq:edge-insertion},
each insertion increases $\mathcal E_D$ by at least $3(D+b)-4D-2=\lambda$.
Since $h_D(K_b)=\mathsf T_x$ and $0\leq q-B<C$, we have $h_D(Y)=q-B$.
Using $\mathcal E_D(K_b)=R_D(\mathsf T_x)$ and
$R_D(h)=R_D(\mathsf T_x)+\lambda q$, we obtain
\[
 0=\Psi_D(J)\geq\Psi_D(Y)+R_D(q-B)-\lambda(q-B).
\]
By Theorem~\ref{thm:residue}, $\Psi_D(Y)\geq0$.
As $0\leq q-B\leq x\leq\mathsf T_x$ and every slope of $R_D$ on
$[0,\mathsf T_x]$ exceeds $\lambda$, we would have
$R_D(q-B)>\lambda(q-B)$ if $B<q$. Hence $B=q$ and
$\Psi_D(Y)=h_D(Y)=0$. By~\eqref{eq:intro-cost}, $Y$ consists of
cliques of orders $D$ and $D+1$.

At each insertion the union of the two closed neighbourhoods must have
size $D+b$. It contains $S$ and the entire clique of $Y$ meeting the new edge.
That clique must therefore have order $D$, and the endpoint in $S$
cannot already have a neighbour in another clique.
\end{proof}

\begin{theorem}\label{thm:connected}
A connected graph $J$ of residue zero is tight at $D$ exactly when
it is $K_D$ or $K_{D+1}$. Suppose $h_D(J)=\mathsf{T}_x+q>0$, and put
$b=D-x$ and $t=\kappa_D(J)$. Then a connected graph $J$ is tight at $D$
if and only if one of the following holds.
\begin{enumerate}
 \item $q=0$, $t=1$ and $J=K_b$.
 \item $t=2$, $i_3(J)=0$, and either $v(J)=D+b$ or both $q=0$ and $v(J)=D+b+1$.
 \item $J$ consists of $t-1\ge2$ cliques of order $D$ and one clique
 of order $l<D$, with $M$ edges joining the latter to the others.
 Each vertex of the small clique has neighbours in at most one large
 clique. The parameters $l$ and $M$ satisfy
 \[
 (l,M)=(b,q)\qquad\text{or}\qquad q=0,\quad(l,M)=(b+1,x).
 \]
\end{enumerate}
In particular, if $x=D-1$ and $q>0$, a connected tight graph has order
$D+1$ and no independent triple.
\end{theorem}

\begin{proof}
For $h_D(J)=0$ the assertion follows from~\eqref{eq:intro-cost}.
Now let $J$ be connected and tight with $h_D(J)>0$.
We first add edges that preserve tightness until no further such
insertion is possible. After classifying the resulting graphs we
reverse the insertions to recover all possibilities for $J$.

At residue $h=\mathsf T_x+q>0$, inserting a missing edge $ij$ increases
$\mathcal E_D$ by $3U(i,j)-4D-2$ by~\eqref{eq:edge-insertion}.
Since $R_D(h+1)-R_D(h)=2D-2-3x$, even when $h+1=C$, the graph
remains tight precisely when $U(i,j)=D+b$. At each step we update
$h,x,q,b$ and $t$. The process ends because the number of edges increases.
If the residue becomes zero, the graph is a clique by connectivity.

Let $J$ now denote the terminal graph. By~\eqref{eq:clique-cost}
and the bounds on $\Psi(K_s)$, a tight clique of positive residue
is $K_b$ with $q=0$ and $t=1$. Suppose $J$ is noncomplete.
Then $\Psi_D(J+ij)>\Psi_D(J)$ for every nonedge. Hence~\eqref{eq:minimum-range}
and~\eqref{eq:twins} apply, so $\theta\leq1$.

Suppose first that $\theta=1$. By~\eqref{eq:theta-choice},
$\pi_i\geq q+a_i$ for every $i\in V(J)$. By~\eqref{eq:minimum-range}, some vertex $i$ satisfies
$\delta_i\geq0$. For this vertex,~\eqref{eq:twins} gives
$q+a_i\leq\max\{q,a_i\}$. Since $a_i>0$, we must have $q=0$.

We first show that $v(J)=n_0$, where $n_0=(t-1)(D+1)+b$.
For the lower bound, we sum $\pi_i\geq a_i$ over $V(J)$.
Recall that $z_i$ counts the edges leaving $N_J[i]$ minus the missing
pairs in $N_J[i]$. Each induced path on three vertices contributes one
to $z_i$ at each endpoint and $-1$ at its middle vertex.
Hence $\sum_i z_i=P(J)$. Substituting $a_i=x-\delta_i$
in~\eqref{eq:vertex-parameters}, we obtain
\[
 \pi_i-a_i=z_i+\delta_i(\delta_i+1)-x(\delta_i+1).
\]
The degree term at $i$ in~\eqref{eq:intro-cost} is
$\delta_i(\delta_i+1)$. Summing over the vertices and using
$\sum_i(\delta_i+1)=Dv(J)-2e(J)$, we obtain
\[
 \sum_i(\pi_i-a_i)=\mathcal E_D(J)-x\bigl(Dv(J)-2e(J)\bigr).
\]
As $J$ is tight and $h_D(J)=\mathsf T_x$, we have
$\mathcal E_D(J)=b x(x+1)$ and $e(J)-Dv(J)=-tC+\mathsf T_x$.
Substituting for $\mathcal E_D(J)$ and $e(J)$, we conclude that
\[
 0\leq\sum_i(\pi_i-a_i)=Dx\bigl(v(J)-n_0\bigr).
\]
Thus $v(J)\geq n_0$ since $x>0$.

For the reverse inequality, suppose that $v(J)>n_0$. We construct a
graph tight at $D$ that violates Theorem~\ref{thm:residue} at $D+1$.
Let $F$ be the disjoint union of $J$ and $s=v(J)-n_0-1$ copies of $K_D$.
Each copy contributes zero to $\mathcal E_D$ and $-C$ to
$e(F)-Dv(F)$ by~\eqref{eq:clique-cost}. Hence $F$ is tight at $D$
with $h_D(F)=\mathsf T_x$ and $\kappa_D(F)=t+s$.
The choice of $s$ ensures that $v(F)=(t+s)(D+1)-x$. As
$C_{D+1}-C_D=D+1$, we have
\[
 e(F)-(D+1)v(F)+(t+s)C_{D+1}
 =\mathsf T_x-v(F)+(t+s)(D+1)=\mathsf T_x+x.
\]
Since $\mathsf T_x+x=\mathsf T_{x+1}-1<C_{D+1}$, the new residue is
$h_{D+1}(F)=\mathsf T_x+x$. By~\eqref{eq:intro-cost},
\[
 \mathcal E_{D+1}(F)-\mathcal E_D(F)=2Dv(F)-4e(F)=2x(b-1).
\]
On the other hand, by \hyperlink{def-RD}{the definition of $R_D$},
\[
 R_{D+1}(\mathsf T_x+x)-R_D(\mathsf T_x)
 =x(x+1)+(2D-3x)x=x(2b+1).
\]
It follows that $\Psi_{D+1}(F)=\Psi_D(F)-3x=-3x<0$, contrary to
Theorem~\ref{thm:residue}. This proves $v(J)=(t-1)(D+1)+b$.

It remains to show that $t=2$ and $i_3(J)=0$.
Since $J$ is noncomplete,~\eqref{eq:strict-unions} applied to a nonedge
gives $v(J)\geq D+b+1$, so $t\geq2$. Let $H$ be the disjoint union
of $t-1$ copies of $K_{D+1}$ and one copy of $K_b$.
By~\eqref{eq:clique-cost}, $H$ is tight at $D$ and
$e(H)-Dv(H)=-tC+\mathsf T_x=e(J)-Dv(J)$.
As $v(H)=v(J)$, the two graphs also have the same number of edges.
Their values of $\mathcal E_D$ agree, so $i_3(H)=i_3(J)$
by~\eqref{eq:cost-triples}.

To determine $t$, assign mass $1/(D+1)$ to every vertex of both graphs
and take $\kappa=t$ in Section~\ref{sec:weighted}.
Put $\beta=b/(D+1)$. The cliques of $H$ have masses $1,\ldots,1,\beta$,
so on $H$ we have
\[
 N=t-1+\beta,\qquad B=t-1+\beta^2,\qquad
 \mathcal E=\beta(1-\beta)^2.
\]
For $J$, the corresponding values of $N$, $B$ and $\mathcal T$ are
$v(J)/(D+1)$, $(v(J)+2e(J))/(D+1)^2$ and $i_3(J)/(D+1)^3$, respectively.
They agree with the values for $H$, so $\mathcal E$ is the same for
both graphs by~\eqref{eq:weighted-triples}.
In particular, $y=B-2N+t=(1-\beta)^2$ and $\Psi_{\mathrm w}=0$ on $J$.

Since $0<y<1$ and all masses are positive,~\eqref{eq:weighted-bound}
shows that $\Psi_{\mathrm w}$ has a local minimum at these masses.
Its Hessian is therefore positive semidefinite. In~\eqref{eq:weighted-hessian}, the weighted
parameters are $X=1-\beta$ and $K=1+\beta$.
Write $Z_{ij}=(1-A_{ij})(U_{ij}-1-\beta)$ and let $\mathbf w$ be the vector
with entries
\[
 w_i=d_i^\mu-\beta=\frac{\widehat d_i-b}{D+1}>0\qquad(i\in V(J)),
\]
where positivity follows from~\eqref{eq:minimum-range}.
By~\eqref{eq:weighted-hessian}, one third of the Hessian is
$\mathbf w\mathbf w^{\mathsf T}/X-Z$.
We prove that $Z=0$ by comparing its columns along each edge.

For $ij\in E(J)$, put $\mathbf u=\mathbf e_i/w_i-\mathbf e_j/w_j$,
where $\mathbf e_i$ denotes the $i$th coordinate vector.
Since $\mathbf w^{\mathsf T}\mathbf u=0$ and $Z_{ii}=Z_{ij}=Z_{jj}=0$,
\[
 \mathbf u^{\mathsf T}
 \left(\frac{\mathbf w\mathbf w^{\mathsf T}}X-Z\right)\mathbf u=0.
\]
A positive semidefinite matrix annihilates every vector on which
its quadratic form vanishes. Hence $Z\mathbf u=0$, or
$Z_{\cdot i}/w_i=Z_{\cdot j}/w_j$. Connectivity extends the equality
to all columns. As $Z_{ii}=0$ for every $i$, the common column is zero.
By~\eqref{eq:weighted-pairs-tight},
\[
 0=\iint Z_{ij}=(t-1)(t-2)(1-\beta).
\]
Since $t\geq2$ and $\beta<1$, we have $t=2$. The graph $H$ now consists
of two cliques, so $i_3(J)=i_3(H)=0$, as in case~(2).

Suppose next that $\theta<1$. Choose a vertex attaining $\theta$
in~\eqref{eq:theta-choice} and return to the notation of
Proposition~\ref{thm:local}, with $K=D+b+1$.
By Lemma~\ref{thm:reduction}, $q=\delta=0$, $\widehat d=D$, $a=x\ge2$, $c=b+1<D$
and $Y$ is tight with residue $\mathsf{T}_{x-1}+f$, where $1\leq f<x$.
By~\eqref{eq:strict-unions}, every closed degree in $Y$ is at least
$c$. A vertex of $Y$ adjacent to $S$ has closed degree exactly $c$ in $Y$
since $C_0=0$, and such a vertex exists because $B-A=\pi>0$.
Lemma~\ref{thm:minimum-degree} applied to $Y$ yields a clique $C'$ of
order $c$ with $f$ edges to cliques of order $D$ in $Y-C'$.
As $c<D$, only vertices of $C'$ incident with none of the $f$ edges
can have closed degree $c$ in $Y$. Thus fewer than $c$ vertices of $Y$
meet $S$. A missing pair in $S$ would have $U(i,j)<D+c=K$,
contrary to~\eqref{eq:strict-unions}. Hence $J[S]=K_D$ and
$B=\pi=x-f$. By connectivity every clique of $Y-C'$ has order $D$
and meets $C'$ by an edge. Including $S$, at least two large cliques
are joined to $C'$ by $x$ edges in total. Each vertex of $C'$ has
neighbours in at most one large clique. If there are $m$ large cliques,
then $e(J)-Dv(J)=-(m+1)C+\mathsf T_{x-1}+x$, so $t=m+1$ as in case~(3).

We now reverse the insertions. Every terminal graph of positive residue
has $q=0$. At residue $h$, deletion of an edge $ij$ preserves tightness
only if $3U(i,j)-4D-2=R_D(h)-R_D(h-1)$ by~\eqref{eq:edge-insertion}.
Thus the first deletion requires $U(i,j)=D+b+1$ if $h=\mathsf T_x>0$
and $U(i,j)=D+1$ if $h=0$. As the residue decreases through the
intervals in~\eqref{eq:residue-partition}, the required size can only
increase. No intermediate graph has residue zero, since every connected
tight graph of residue zero is complete.

A terminal $K_b$ of positive residue and a terminal $K_D$ therefore admit
no deletion. For a terminal $K_{D+1}$ or a terminal graph in case~(2),
the first deletion requires $U(i,j)=v(J)$. Every subsequent deletion
must then satisfy the same equality. No independent triple is created,
since every other vertex is adjacent to at least one of $i,j$.
The index $t$ increases from one to two on passing from residue zero
to $C-1$ and is otherwise unchanged. Thus, if any edge is deleted,
the original graph has $t=2$ and $v(J)=D+b$ for its original value of $b$.

In case~(3), put $l=b+1$ for the terminal graph. The first deletion
requires $U(i,j)=D+l$. For an edge inside the small clique we have
$U(i,j)\leq l+x<D+l$. Inside a large clique the union
misses any vertex of the small clique joined to another large clique.
Hence only edges between cliques can be deleted. These restrictions
persist since all intermediate graphs are connected. At least one of
the $x$ edges between cliques must remain. After $d\geq1$ deletions
the residue is $\mathsf T_{x-1}+x-d$, so the index $t$ is unchanged
and the original graph satisfies the first alternative in case~(3).

Conversely, in case~(1), tightness follows from~\eqref{eq:clique-cost}.
In case~(2), compare $J$ with $K_D$ and $K_b$ joined by $q$ edges,
or with $K_{D+1}\cup K_b$ if $v(J)=D+b+1$. The comparison graph has
the same numbers of vertices and edges as $J$, contains no independent
triple and is tight by the calculation in~\eqref{eq:canonical-cost-explicit}.
Hence $J$ is tight by~\eqref{eq:cost-triples}. In case~(3), start with
the disjoint cliques at residue $\mathsf T_{D-l}$. For each inserted
edge the union of the closed neighbourhoods has size $D+l$.
By~\eqref{eq:edge-insertion}, each increment of $\mathcal E_D$ equals
the slope of $R_D$ on $[\mathsf T_{D-l},\mathsf T_{D-l+1}]$, which
contains all the successive residues. Finally, if $b=1$ and $q>0$,
case~(3) is impossible since a single vertex cannot be joined to two
large cliques under the stated restriction.
\end{proof}

We now apply the classification to the components of $\overline G$ to
identify all graphs attaining the triangle minimum.

\begin{corollary}\label{thm:components}
Let $t_{k-1}(n)<e\leq t_k(n)$, $k\geq3$ and $D=a_{k-1}^*$. For an $(n,e)$-graph $G$,
let $J_1,\ldots,J_\ell$ be the components of $\overline G$, with $h_i$ and $p$
as in Claim~\ref{clm:component-equality}. Then $G$ minimises triangles if and
only if every $J_i$ is tight at $D$ and, when $p\geq2$,
$\sum_{i=1}^p(C-h_i)\leq D$. These graphs form $\mathcal H_0^*\cup\mathcal H_2^*$.
For $4\leq r\leq k$, every such graph satisfies $N_r(G)\geq h_r^*(n,e)$,
with equality precisely for the members of $\mathcal H_1^*\cup\mathcal H_2^*$.
\end{corollary}

\begin{proof}
By~\eqref{eq:cost-triples}, \eqref{eq:canonical-cost} and
Theorem~\ref{thm:residue}, $G$ minimises triangles if and only if
$\Psi_D(\overline G)=0$. Since each $\Psi_D(J_i)\geq0$, Claim~\ref{clm:component-equality}
now proves the criterion in terms of the $h_i$.

We identify the corresponding extremal families. As in the proof
of~\eqref{eq:canonical-cost}, we have $\kappa_D(\overline G)=k$ and
$h_D(\overline G)=\mathsf T_{D-b^*}+m^*$. If $p\leq1$, the component
residues sum to $h_D(\overline G)$ without reduction modulo $C$.
Thus $\sum_i\kappa_D(J_i)=k$, and for $p=1$ the parameters of $J_1$
are $b=b^*$ and $q=m^*$. If all components are cliques, their sizes
are the canonical part sizes. Otherwise only $J_1$ is noncomplete by
Theorem~\ref{thm:connected}.

In case~(2) of Theorem~\ref{thm:connected}, $\overline{J_1}$ is
triangle-free on $D+b^*$ vertices or, if $m^*=0$, possibly $D+1+b^*$
vertices. The other $k-2$ components are cliques of order $D$ or $D+1$,
so $G\in\mathcal H_1^*$. In case~(3) with $l=b^*$, taking complements
deletes precisely the $m^*$ edges allowed in $\mathcal H_2^*$.
If $l=b^*+1$, then $m^*=0$. The $k-1$ large cliques have orders $D,D+1$
summing to $n-b^*-1$, so $a_1^*=D+1$. Their sizes arise by reducing a
largest canonical part by one. The $x=a_1^*-b^*-1$ edges from the small clique
then correspond to the deletions prescribed by $\mathcal H_2^*$.

Suppose now that $p\geq2$. Since $\sum_{i=1}^p(C-h_i)\leq D$
and each $C-h_i$ is positive, we have $C-h_i<D$ for $1\leq i\leq p$.
Thus each $J_i$ with $1\leq i\leq p$ has $x=D-1$ and $q>0$.
By Theorem~\ref{thm:connected} it has order $D+1$, no independent triple
and $\kappa_D(J_i)=2$. Thus $e(\overline{J_i})=C-h_i$.
Put $d=\sum_{i=1}^p(C-h_i)$. Since $0<d\leq D<C$, we have
$\sum_i h_i=(p-1)C+(C-d)$ and $h_D(\overline G)=C-d$.
Consequently $\sum_i\kappa_D(J_i)=k+p-1$. Each of the remaining
$\ell-p$ components is a clique with index one, so $\ell=k-1$.
Thus $G$ is obtained from a complete $(k-1)$-partite graph with part
sizes $D,D+1$ by inserting triangle-free graphs into $p$ parts of size $D+1$.
Since $h_D(\overline G)=C-d=\mathsf T_{D-1}+D-d$, we have
$b^*=1$ and $m^*=D-d$, as required
for $\mathcal H_0^*$. Conversely, all graphs in $\mathcal H_0^*\cup\mathcal H_2^*$
attain $h_3^*(n,e)$ by~\cite[Proposition~1.5]{LPS}.

Finally, let $4\leq r\leq k$. For $p\leq1$, we have
$G\in\mathcal H_1^*\cup\mathcal H_2^*$, so $N_r(G)=h_r^*(n,e)$
by Theorem~\ref{thm:restricted}. If $p\geq2$, replace the $d$ inserted
edges by a star in one part of size $D+1$, which is possible since $d\leq D$.
The number of $r$-cliques using at most one inserted edge is unchanged,
since all modified parts have the same size. Before the replacement,
two inserted edges in distinct parts extend to a clique by choosing
one vertex in each of $r-4$ further parts. Afterwards no $r$-clique
uses two inserted edges. The resulting graph belongs to $\mathcal K$,
so $N_r(G)>h_r^*(n,e)$.
\end{proof}

Together with Theorem~\ref{thm:residue}, this proves Theorem~\ref{thm:main}\ref{thm:main:i}.

\section{From triangle cost to higher-clique counts}\label{sec:uniform}

\subsection{Logarithmic coefficients of independence polynomials}

Let $4\leq r\leq k$ and let $G$ minimise $N_r$ among all $(n,e)$-graphs.
Comparison with a canonical graph gives $N_r(G)\leq h_r^*(n,e)$.
If $G$ also minimises $N_3$, Corollary~\ref{thm:components} gives the
reverse inequality, with equality precisely for
$G\in\mathcal H_1^*\cup\mathcal H_2^*$. We therefore seek an upper bound
on the excess $N_3(G)-h_3^*(n,e)$ for a minimiser of $N_r$. Since
$N_r(G)=i_r(\overline G)$, we compare the independence polynomials of
the complements of $G$ and a canonical graph.

Recall from Section~\ref{sec:strategy} that $F_U(z)$ is the independence
polynomial of a graph $U$ and $L_j(U)=[z^j]\log F_U(z)$. Writing
$I_j=i_j(U)$, we have
\[
 L_1(U)=I_1,\qquad L_2(U)=I_2-I_1^2/2,\qquad
 L_3(U)=I_3-I_1I_2+I_1^3/3.
\]
If $U$ and $V$ each have $n$ vertices and $m$ edges, then $I_1=n$ and
$I_2=\binom n2-m$ for both graphs. Thus $L_1(U)=L_1(V)$ and
$L_2(U)=L_2(V)$. By~\eqref{eq:cost-triples},
\[
 L_3(U)-L_3(V)=i_3(U)-i_3(V)
 =\tfrac13\bigl(\mathcal E_D(U)-\mathcal E_D(V)\bigr).
\]
To bound the higher coefficients in terms of $\mathcal E_D$, we use
the connected expansion of $\log F_U$ (cf.~\cite{SS,PatelRegts}).
For an integer $j\geq1$ and a tuple
$\mathbf v\in V(U)^j$, let $B_{\mathbf v}$ be the graph on $[j]$ joining
positions whose entries coincide or are adjacent. Given a graph $B$ on $[j]$,
let $c(B)$ be the sum of $(-1)^{|A|}$ over all $A\subseteq E(B)$ for which
$([j],A)$ is connected. Then
\begin{equation}\label{eq:connected-expansion}
 L_j(U)=\frac1{j!}\sum_{\mathbf v\in V(U)^j} c(B_{\mathbf v}).
\end{equation}
Indeed, the alternating sum over all subsets of $E(B_{\mathbf v})$
is one if $B_{\mathbf v}$ is edgeless and zero otherwise. Summing over
tuples therefore yields $j!i_j(U)$. Grouping the edge sets by the
partition of $[j]$ into their connected components, the sum factors
over the blocks, since entries in different blocks may be chosen
independently. Thus $F_U$ is the exponential of the series with
coefficients on the right of~\eqref{eq:connected-expansion}.
For $U=K_1$, comparison with $\log(1+z)$ gives
$c(K_j)=(-1)^{j-1}(j-1)!$.

We now compare $i_r(H)$ and $i_r(H_0)$ for graphs $H$ and $H_0$
with the same numbers of vertices and edges by interpolating between
$\log F_{H_0}$ and $\log F_H$. For real $s$ write
$F_U(z)^s=\exp(s\log F_U(z))$. The coefficient of $z^r$ in
$F_H(z)^sF_{H_0}(z)^{1-s}$ equals $i_r(H_0)$ at $s=0$ and $i_r(H)$ at
$s=1$. The next lemma estimates the derivative of this coefficient
with respect to $s$ in terms of $L_3(H)-L_3(H_0)$.

\begin{lemma}\label{thm:coefficient}
Let $D\geq1$ be an integer and let $H_0$ have $n$ vertices, $m\leq Dn$ edges
and maximum degree at most $24D-1$. Suppose $4\leq r\leq n/(10^6D)$
and $H$ minimises $i_r$ among all $(n,m)$-graphs. Then
\[
 \Delta(H)<24D,\qquad \mathcal E_D(H)\leq\tfrac65\,\mathcal E_D(H_0).
\]
Put $\xi=r/n$ and $f_j(s)=[z^j]F_H(z)^sF_{H_0}(z)^{1-s}$ for $j\geq0$.
For every $s\in[0,1]$, we have $f_j(s)>0$ for $0\leq j\leq r$ and
\[
 \left|\frac{f_r'(s)}{f_{r-3}(s)}
 -\frac{\mathcal E_D(H)-\mathcal E_D(H_0)}3\right|
 \leq\frac{20\,000D\xi}{1-20\,000D\xi}
 \bigl(\mathcal E_D(H)+\mathcal E_D(H_0)\bigr).
\]
\end{lemma}

\begin{proof}
We first bound the maximum degree of $H$ by comparing the effects
of inserting two different edges. For any $n$-vertex graph $L$ with
at most $Dn$ edges, put $I_j=i_j(L)$. Fix $2\leq j\leq r$.
Each independent $(j-1)$-set admits $n-j+1$ choices of a further vertex.
Each independent $j$-set arises in $j$ ways. If the new vertex has a
neighbour in the set, we can specify the choice by an edge directed
from the new vertex to this neighbour and the remaining $j-2$ vertices.
There are at most $2Dn$ directed edges, so
\[
 jI_j\geq(n-j+1)I_{j-1}-2DnI_{j-2}.
\]
Starting with $I_0=1$ and $I_1=n$, induction yields $I_j>0$ and
$I_{j-1}/I_j\leq2j/n$ for $1\leq j\leq r$, since
$n-j+1-4D(j-1)\geq n/2$.

Put $\ell=r-2$ and $\sigma=\ell/n$. For $xy\in E(H)$ take $L=H-xy$.
Choose a nonedge $uv$ of $L$ disjoint from $xy$ with both degrees at most
$4D$. This is possible since at least $n/2$ vertices have such degrees and
$n/2-2>4D+1$. Inserting $xy$ into $L$ destroys one independent $r$-set for
each independent $\ell$-set avoiding $N_L[x]\cup N_L[y]$. By minimality,
inserting $uv$ destroys at most as many. Thus at most as many independent
$\ell$-sets of $L$ meet $N_L[x]\cup N_L[y]$ as meet $N_L[u]\cup N_L[v]$,
and the latter number is at most $10D i_{\ell-1}(L)$ since
$|N_L[u]\cup N_L[v]|\leq 8D+2\leq10D$.

Let $S$ be a uniformly chosen independent $\ell$-set of $H$.
Every such set is independent in $L$, and $N_H[x]\subseteq N_L[x]\cup N_L[y]$.
Moreover, each independent $(\ell-1)$-set of $L$ lost on inserting
$xy$ contains both $x$ and $y$. Removing these two vertices leaves
an independent $(\ell-3)$-set of $H$. Thus
$i_{\ell-1}(L)\leq i_{\ell-1}(H)+i_{\ell-3}(H)$. Applying the bounds
on consecutive ratios to $H$, we obtain for every nonisolated $x$
\[
 \Pr(S\cap N_H[x]\ne\varnothing)
 \leq10D\bigl(2\sigma+(2\sigma)^3\bigr)<21D\sigma.
\]
Replacing any vertex of a set avoiding $N_H[x]$ by $x$ preserves
independence. Each resulting set has at most $n$ preimages, counting
the replaced vertex, so $\Pr(x\in S)\geq\sigma(1-21D\sigma)$.
For distinct $x,y$, we have $\Pr(x,y\in S)\leq i_{\ell-2}(H)/i_\ell(H)
\leq4\sigma^2$. If some vertex had at least $24D$ neighbours, then by
inclusion--exclusion the probability of meeting a fixed set of $24D$
of its neighbours would be at least
\[
 24D\sigma(1-21D\sigma)-4\binom{24D}{2}\sigma^2>21D\sigma,
\]
contradicting the upper bound for the probability of meeting its
closed neighbourhood.

We next estimate $L_j(U)$ for $U\in\{H,H_0\}$. Put $A=24D$, so that
$|N_U[v]|\leq A$ for all $v$. In~\eqref{eq:connected-expansion},
$|c(B)|$ is at most
the number of spanning trees of $B$. Indeed, order the edges and group the
connected spanning subgraphs by their tree from Kruskal's algorithm. Those
with tree $T$ consist of $T$ together with any subset of the edges later than
every edge on their respective paths in $T$. Their alternating sum has
absolute value at most one. Rooting a fixed labelled tree on $[j]$,
we have $n$ choices for the root entry and at most $A$ for each child
once its parent is assigned. By~\eqref{eq:connected-expansion} and
Cayley's formula, for $j\geq2$ we obtain
\[
 |jL_j(U)|\leq n\frac{j^{j-1}}{j!}A^{j-1}\leq n(4A)^{j-1},
\]
since $j^{j-1}/j!$ starts at one and consecutive ratios are at most
$\mathrm e$.

To use the term $P(U)$ in~\eqref{eq:intro-cost}, we separate the
tuples for which $B_{\mathbf v}$ is complete. For each fixed spanning
tree on $j\geq3$ positions, at most $6j^3P(U)A^{j-3}$ tuples admitting
that tree have $B_{\mathbf v}$ noncomplete. Indeed, a connected noncomplete graph contains
an induced three-vertex path. Choose its positions and assign the three
entries first. They are distinct, since equal entries have identical closed
neighbourhoods in $B_{\mathbf v}$. Assign the remaining entries in increasing
tree distance from these positions, with at most $A$ choices each. To count
tuples giving $K_j$, start with the $\sum_v(d_U(v)+1)^{j-1}$ tuples admitting
the star centred at position one and subtract the noncomplete ones. Applying
the same bound to this star and using the value of $c(K_j)$ gives
\[
 \left|L_j(U)-\frac{(-1)^{j-1}}{j}\sum_{v\in V(U)}(d_U(v)+1)^{j-1}\right|
 \leq 6j^3\left(\frac{j^{j-2}}{j!}+\frac1j\right)P(U)A^{j-3}.
\]

To compare the degree sums for $H$ and $H_0$, subtract the affine
interpolant of $x^{j-1}/j$ at $D,D+1$. Its sums agree since both graphs
have $n$ vertices and $\sum_v(d_U(v)+1)=2m+n$. By the interpolation
remainder formula, the absolute error at each integer $x\in[1,A]$ is at most
\[
 \frac{(j-1)(j-2)}{2j}\,A^{j-3}(x-D)(x-D-1).
\]
For $x=d_U(v)+1$, the product $(x-D)(x-D-1)$ is the summand
in~\eqref{eq:intro-cost}. Thus, writing $\Delta L_j=L_j(H)-L_j(H_0)$,
we have for $j\geq4$
\begin{equation}\label{eq:log-coeff-diff}
 |\Delta L_j|\leq(10\,000D)^{j-3}
 \bigl(\mathcal E_D(H)+\mathcal E_D(H_0)\bigr).
\end{equation}
Indeed $6j^3(j^{j-2}/j!+1/j)$ dominates $(j-1)(j-2)/(2j)$, equals $352$
at $j=4$ and has consecutive ratios at most $(5/4)^3\mathrm e<6$.
In particular $352\cdot6^{j-4}(24D)^{j-3}\leq(10\,000D)^{j-3}$.

It remains to bound the contribution of the terms with $j\geq4$ to
$f_r'(s)$. For $s\in[0,1]$, put $b_j=sL_j(H)+(1-s)L_j(H_0)$ for $j\geq1$.
Differentiating the identity
\[
 \sum_{\ell\geq0}f_\ell(s)z^\ell=\exp\left(\sum_{j\geq1}b_jz^j\right)
\]
with respect to $s$ and using $\Delta L_1=\Delta L_2=0$, we obtain
\[
 f_r'(s)=\tfrac13\bigl(\mathcal E_D(H)-\mathcal E_D(H_0)\bigr)f_{r-3}(s)
           +\sum_{j=4}^r\Delta L_j f_{r-j}(s).
\]
To apply~\eqref{eq:log-coeff-diff}, we need to compare $f_{r-j}(s)$
with $f_{r-3}(s)$. Write $f_\ell=f_\ell(s)$. Differentiating the
generating function with respect to $z$ and using $b_1=n$, we have
\[
 \ell f_\ell=nf_{\ell-1}+\sum_{j=2}^\ell jb_jf_{\ell-j}.
\]
We claim that $f_\ell>0$ and $f_{\ell-1}/f_\ell\leq2\ell/n$ for
$1\leq\ell\leq r$. Starting with $f_0=1$, suppose the claim holds up to
$\ell-1$. Then $f_{\ell-j}\leq(2\ell/n)^{j-1}f_{\ell-1}$ for
$2\leq j\leq\ell$, so
\[
 \sum_{j=2}^\ell |jb_j|f_{\ell-j}
 \leq nf_{\ell-1}\frac{8A\xi}{1-8A\xi}<\frac12nf_{\ell-1}.
\]
Here we used $|jb_j|\leq n(4A)^{j-1}$ and $8A\xi<1/3$.
Consequently $\ell f_\ell\geq nf_{\ell-1}/2$, proving both assertions.

For $4\leq j\leq r$, multiplication of the consecutive ratios yields
$f_{r-j}/f_{r-3}\leq(2\xi)^{j-3}$. By~\eqref{eq:log-coeff-diff},
\[
 \left|\sum_{j=4}^r\Delta L_j\frac{f_{r-j}}{f_{r-3}}\right|
 \leq\bigl(\mathcal E_D(H)+\mathcal E_D(H_0)\bigr)
 \sum_{j=4}^r(20\,000D\xi)^{j-3}.
\]
Summing the geometric series proves the asserted bound on
$f_r'(s)/f_{r-3}(s)$. Since $20\,000D\xi\leq1/50$, the error is at most
$(\mathcal E_D(H)+\mathcal E_D(H_0))/49$.
If $\mathcal E_D(H)>\tfrac65\mathcal E_D(H_0)$, then
$f_r'(s)>0$ throughout $[0,1]$, contradicting
$f_r(1)=i_r(H)\leq i_r(H_0)=f_r(0)$.
\end{proof}

To interpret the bound in terms of triangles, let $G$ minimise $N_r$
and let $J^*$ be the complement of a canonical $(n,e)$-graph.
Whenever Lemma~\ref{thm:coefficient} applies with $H=\overline G$ and
$H_0=J^*$, it follows from~\eqref{eq:cost-triples} that
\[
 N_3(G)-h_3^*(n,e)
 =\frac{\mathcal E_D(\overline G)-\mathcal E_D(J^*)}{3}
 \leq\frac{\mathcal E_D(J^*)}{15}.
\]
For bounded $n/k$, the derivative estimate and integrality force
the excess to vanish when $r=o(k)$.

\begin{proposition}\label{thm:bounded}
Suppose $k\to\infty$, $4\leq r=o(k)$ and $n/k$ stays bounded. The formula
and classification in Theorem~\ref{thm:main}\ref{thm:main:ii} hold for all sufficiently
large $k$ and every $t_{k-1}(n)<e\leq t_k(n)$.
\end{proposition}

\begin{proof}
Put $D=a_{k-1}^*=O(1)$ and let $J^*$ be the complement of a canonical
$(n,e)$-graph. Then $\Delta(J^*)\leq2D$, so $e(J^*)\leq Dn$.
By~\eqref{eq:canonical-cost}, the bound $2D-2$ on the slopes of $R_D$
implies $\mathcal E_D(J^*)\leq(2D-2)C_D\leq D^3$.
Let $H$ minimise $i_r$ among graphs with $n$ vertices and $e(J^*)$ edges.
Since $Dr/n=o(1)$, Lemma~\ref{thm:coefficient} with $H_0=J^*$ yields
$\mathcal E_D(H)=O(1)$. By
Theorem~\ref{thm:residue}, the integer $d=\mathcal E_D(H)-\mathcal E_D(J^*)$
is nonnegative. The derivative estimate in Lemma~\ref{thm:coefficient}
now takes the form
\[
 \frac{f_r'(s)}{f_{r-3}(s)}=\frac d3+o(1)\qquad(0\leq s\leq1).
\]
If $d\geq1$, then $f_r'(s)>0$ throughout $[0,1]$, contrary to
$i_r(H)\leq i_r(J^*)$. Thus $d=0$, so~\eqref{eq:cost-triples} implies that
$\overline H$ minimises triangles. Corollary~\ref{thm:components} now
yields the minimum and the classification.
\end{proof}

For unbounded $n/k$, we also need to estimate the change in $i_r$
when a single edge is inserted or deleted. The comparison must now
allow graphs with different numbers of edges.

\begin{lemma}\label{thm:toggle}
Let $U,V$ be $n$-vertex graphs of maximum degree $O(D)$, where $D\geq1$
is an integer, $r\geq4$ and $rD=o(n)$. Suppose
$\mathcal E_D(U)+\mathcal E_D(V)=O(D^3)$ and $|e(U)-e(V)|=O(D^2)$.
Put $p=r-3$, $K=i_p(V)$ and $B=i_{p+1}(V)$. Then
\[
             i_p(U)=(1+o(1))K,\qquad i_{p+1}(U)=B+o(DK).
\]
For distinct $v,w\in V(U)$, adding or deleting $vw$ changes $i_r(U)$
in absolute value by $B-uK+o(DK)$, where $u=|N_U[v]\cup N_U[w]|$.
These estimates hold uniformly over $O(D^2)$ successive edge changes
provided the maximum degree remains $O(D)$.
\end{lemma}

\begin{proof}
Define $f_j$ and $\Delta L_\ell$ as in the proof of
Lemma~\ref{thm:coefficient}, with $H=U$ and $H_0=V$. Then $\Delta L_1=0$,
$|\Delta L_2|=O(D^2)$ and $|\Delta L_\ell|\leq(C_0D)^\ell$ for $\ell\geq3$
and some constant $C_0$.
Indeed, in the proof of~\eqref{eq:log-coeff-diff} the affine terms now
contribute at most $2|e(U)-e(V)|(D+1)^{\ell-2}$, by the mean value
theorem. The remaining terms are bounded as before with $A=O(D)$.
Since $rD=o(n)$, the recurrence for $f_j$ in the proof of
Lemma~\ref{thm:coefficient} again yields $f_j>0$ and
$f_{j-1}/f_j\leq2j/n$ for $1\leq j\leq r$. Taking the coefficient
of $z^j$ after differentiation in $s$, we obtain for $j\in\{p,p+1\}$
\begin{equation}\label{eq:interpolation-ratio}
 \left|\frac{f_j'(s)}{f_j(s)}\right|
 \leq\sum_{\ell=2}^j|\Delta L_\ell|(2r/n)^\ell
 =O\bigl((Dr/n)^2\bigr)\qquad(0\leq s\leq1).
\end{equation}
Integrating~\eqref{eq:interpolation-ratio} from $0$ to $1$ and
exponentiating, we obtain $i_j(U)/i_j(V)=1+O((Dr/n)^2)$
for both indices. In particular, $i_p(U)=(1+o(1))K$ and
\[
 |i_{p+1}(U)-B|=O\bigl(B(Dr/n)^2\bigr)=O\bigl(DK(Dr/n)\bigr)=o(DK),
\]
where $B\leq nK/(p+1)$ and $r/(p+1)\leq2$.

An independent $r$-set is gained or lost exactly when it consists
of $v,w$ and an independent $(p+1)$-set avoiding
$S=N_U[v]\cup N_U[w]$. For each $x\in S$, the number of independent
$(p+1)$-sets containing $x$ is $i_p(U)-O(Di_{p-1}(U))$, since the
remaining vertices must avoid $N_U[x]$. Each pair in $S$ belongs
to at most $i_{p-1}(U)$ such sets. Thus the number avoiding $S$ is
\[
 i_{p+1}(U)-u i_p(U)+O(D^2i_{p-1}(U))=B-uK+o(DK),
\]
since $i_{p-1}(U)/i_p(U)\leq2p/n$. By~\eqref{eq:edge-insertion},
each edge change alters $\mathcal E_D$ by $O(D)$, so the hypotheses
persist for $O(D^2)$ changes.
\end{proof}

\subsection{Local estimates near a Tur\'an number}

When $e$ is close to $t_j(n)$, we compare the minima at $e$ and
$e\pm1$ edges. By Lemma~\ref{thm:toggle}, these comparisons constrain
the closed neighbourhoods in the complement of a minimiser. We use
the resulting bounds to recover the $j$ parts of a Tur\'an graph up
to a small set of exceptional vertices.

\begin{theorem}\label{thm:near}
There is an absolute constant $c>0$ with the following property.
Let $j\geq3$ and $D=\lfloor n/j\rfloor\geq1$.
If $1\leq |e-t_j(n)|\leq cD^2$ and $4\leq r\leq cj$, then $g_r(n,e)=h_r^*(n,e)$ and the
extremal graphs are precisely the members of $\mathcal H_1^*\cup\mathcal H_2^*$.
\end{theorem}

\begin{proof}
Suppose no such $c$ exists. Taking $c\to0$, we obtain counterexamples
with $D\to\infty$, $r/j\to0$ and $s=|e-t_j(n)|=o(D^2)$. Splitting a
largest part of $T_{j-1}(n)$ or $T_j(n)$ into two nearly equal parts
shows that both adjacent gaps between Tur\'an numbers are $\Omega(D^2)$.
Hence $k=j$ below $t_j(n)$ and $k=j+1$ above it.

We first derive estimates valid on either side for every $s=o(D^2)$,
including $s=0$.
Let $G$ minimise $N_r$ among $(n,e)$-graphs and put $H=\overline G$,
$T=\overline{T_j(n)}$, $C=\binom{D+1}{2}$ and $m=e(H)$.
Each component of $T$ is a clique on $D$ or $D+1$ vertices. Hence
$\mathcal E_D(T)=0$ and $m_T:=e(T)=Dn-jC$. In applying
Lemma~\ref{thm:toggle} with $V=T$, we write
\[
 p=r-3,\qquad K=i_p(T),\qquad B=i_{p+1}(T).
\]

To apply Lemma~\ref{thm:coefficient} we need an upper bound on
$\mathcal E_D(J^*)$, where $J^*$ is the complement of a canonical
$(n,e)$-graph. We construct a comparison graph on each side of $t_j(n)$.
If $e=t_j(n)-s$, insert $s$ edges between two cliques of $T$. At
each step the union of the closed neighbourhoods has size at most
$2D+2$, so~\eqref{eq:edge-insertion} bounds the increase in $\mathcal E_D$
by $2D+4$. If $e=t_j(n)+s$, delete the edges of a bipartite graph
with $s$ edges inside a largest clique of $T$, which is possible
since $s=o(D^2)$. At each deletion the two closed neighbourhoods
cover that clique, since the deleted edges form no triangle. Thus
$\mathcal E_D$ increases by at most $4D+2-3D=D+2$.

In either case, let $L$ denote the resulting graph. Then
$e(L)=m=e(J^*)$ and $\overline L\in\mathcal K$. By
Theorem~\ref{thm:restricted} with $r=3$, we have $i_3(J^*)\leq i_3(L)$.
As $L$ and $J^*$ have the same numbers of vertices and edges,
\eqref{eq:cost-triples} gives
$\mathcal E_D(J^*)\leq\mathcal E_D(L)=O(sD)$. Moreover, $m\leq m_T+s\leq Dn$ and
$\Delta(J^*)\leq2a_{k-1}^*\leq2n/(j-1)<24D$. Since $rD=o(n)$,
Lemma~\ref{thm:coefficient} yields $\Delta(H)<24D$ and
$\mathcal E_D(H)=O(sD)$. In particular, when $s=0$ every component
of $H$ is a clique of order $D$ or $D+1$. The edge count $m_T$
then forces exactly $j$ components, so $G=T_j(n)$.

Fix one side of $t_j(n)$ and put $\Gamma(s)=h_r^*(n,e)-g_r(n,e)$.
The canonical graph has $h_r^*(n,e)$ copies of $K_r$, so
$\Gamma(s)\geq0$. We have $\Gamma(0)=0$ and claim that
\[
 \Gamma(s)=o(sDK)\qquad(1\leq s=o(D^2)).
\]
Since $\overline{J^*}$ minimises triangles by Theorem~\ref{thm:residue},
we have $\mathcal E_D(H)\geq\mathcal E_D(J^*)$ by~\eqref{eq:cost-triples}.
Both quantities are $O(sD)$. Taking $H_0=J^*$ in
Lemma~\ref{thm:coefficient} and using $rD=o(n)$, we obtain
$f_r'(t)\geq-o(sD)f_p(t)$ for $0\leq t\leq1$.
Integrating~\eqref{eq:interpolation-ratio} from $0$ to $t$ with
$U=H$ and $V=J^*$ shows that $f_p(t)=(1+o(1))i_p(J^*)$ uniformly in $t$.
Lemma~\ref{thm:toggle} with $U=J^*$ and $V=T$ yields $i_p(J^*)=(1+o(1))K$.
It follows that
\[
 0\leq\Gamma(s)=f_r(0)-f_r(1)=-\int_0^1 f_r'(t)\,dt\leq o(sDK).
\]

For the comparison of consecutive edge counts we need an upper bound
on $\Gamma(s\pm1)-\Gamma(s)$ of order $o(DK)$. We now choose a
counterexample for which both bounds hold. Pass to a sequence of
counterexamples on one side of $t_j(n)$ at distance $s_0=o(D^2)$.
By Theorem~\ref{thm:restricted}, every graph in $\mathcal H_1^*\cup
\mathcal H_2^*$ attains $h_r^*(n,e)$, so at distance $s_0$ some
minimiser lies outside these families. Since $\Gamma(2s_0)=o(s_0DK)$,
choose $\eta>0$ tending to zero with $\Gamma(2s_0)<\eta s_0DK$.
Among the distances $1\leq s\leq2s_0$ admitting such a minimiser,
choose one maximising
\[
 \Gamma(s)-\eta DK\max\{s-s_0,0\}.
\]
The expression is nonnegative at $s_0$ and negative at $2s_0$, so
$s<2s_0$. If a neighbouring distance admits such a minimiser,
maximality yields $\Gamma(s\pm1)\leq\Gamma(s)+\eta DK$, since the
subtracted term changes by at most $\eta DK$. Otherwise
$\Gamma(s\pm1)=0$ and the same bound holds.
Fix a minimiser $G\notin\mathcal H_1^*\cup\mathcal H_2^*$ at the corresponding
edge count $e$ and put $H=\overline G$.

Put $h(e)=h_r^*(n,e)$ and let $\alpha=2$ below $t_j(n)$ and $\alpha=1$
above it. We first estimate $h(e)-h(e-1)$ and $h(e+1)-h(e)$.
For fixed $0<\varepsilon<1/2$, the formula for
$F_k(\ell)-F_k(\ell-1)$ in Section~\ref{sec:preliminaries} shows that
$F_{j+1}$ increases by $\Omega_\varepsilon(D^2)$ over its first
$\lfloor\varepsilon D\rfloor$ steps. The same holds for $F_j$ between
$\lfloor(1-\varepsilon)D\rfloor$ and $\lfloor(1-\varepsilon/2)D\rfloor$.
Since $s=o(D^2)$, it follows that $b^*=o(D)$ above $t_j(n)$ and
$b^*\sim D$ below it, while $a_{k-1}^*\sim D$ in both cases.
For $e'\in\{e,e+1\}$, Lemma~\ref{lem:first-difference} expresses
$h(e')-h(e'-1)$ as the number of independent $r$-sets lost on adding
an edge to the canonical complement at $e'$. By~\eqref{eq:canonical-union},
the closed neighbourhoods of its endpoints cover
$a_{k-1}^*+b^*=(\alpha+o(1))D$ vertices. Applying Lemma~\ref{thm:toggle}
with $V=T$, we obtain
\[
 h(e')-h(e'-1)=B-(\alpha+o(1))DK\qquad(e'\in\{e,e+1\}).
\]

For distinct $v,w\in V(H)$, put $U(v,w)=|N_H[v]\cup N_H[w]|$.
Inserting a nonedge $vw$ of $H$ leaves at least $g_r(n,e-1)$
independent $r$-sets. The number lost is therefore at most
\[
 g_r(n,e)-g_r(n,e-1)\leq h(e)-h(e-1)+\eta DK.
\]
Similarly, deleting an edge $vw$ of $H$ leaves at least $g_r(n,e+1)$
independent $r$-sets, so the number gained is at least
\[
 g_r(n,e+1)-g_r(n,e)\geq h(e+1)-h(e)-\eta DK.
\]
Here both inequalities follow from $\Gamma(s\pm1)\leq\Gamma(s)+\eta DK$.
In either operation the absolute change is $B-U(v,w)K+o(DK)$ by
Lemma~\ref{thm:toggle}. Substituting the estimates for the differences
of $h$ and using $\eta=o(1)$, we conclude that every minimiser at
$e$ satisfies
\begin{equation}\label{eq:near-unions}
 \begin{aligned}
 U(v,w)&\leq(\alpha+o(1))D &&(vw\in E(H)),\\
 U(v,w)&\geq(\alpha-o(1))D &&(vw\notin E(H),\ v\ne w).
 \end{aligned}
\end{equation}

To recover the parts of $G$, we first partition the vertices of $H$
whose closed degrees are close to $D$ and which lie on few induced paths.
Put $\tau=(s/D^2)^{1/4}$. Call $v$ \emph{regular} if
$|\widehat d_H(v)-D|\leq\tau D$ and $v$ lies on at most $\tau^2D^2$
induced paths of order three. By~\eqref{eq:intro-cost} and
$\mathcal E_D(H)=O(sD)$, there are $O(s/(\tau^2D))=o(D)$ remaining
vertices, which we call exceptional.

We partition the regular vertices by declaring $v$ and $w$ to be
related if $|N_H[v]\cap N_H[w]|\geq D/2$. To verify transitivity,
we show that related vertices have almost identical closed neighbourhoods.
For a regular vertex $v$, the sum of $|N_H[v]\triangle N_H[w]|$
over $w\in N_H(v)$ counts each induced three-vertex path through $v$
at most twice. Thus all but $2\tau D$ neighbours of $v$ have closed
neighbourhoods differing from $N_H[v]$ in at most $\tau D$ vertices.
For related vertices we can choose a common neighbour satisfying both
bounds, so their closed neighbourhoods differ in at most $2\tau D$
vertices. Two successive comparisons give a difference of at most
$4\tau D$, hence an intersection of size at least $D/2$. This proves
transitivity and therefore defines equivalence classes.
Each regular vertex has at most $2\tau D$ neighbours in other classes
and at most $2\tau^2D$ nonneighbours in its own class, since each
such nonneighbour gives at least $D/2$ induced paths through the vertex.
As the number of exceptional vertices is $O(\tau^2D)$, each class has
size $D+O(\tau D)$.

We bound the number of pairs on which the graph induced by the regular
vertices differs from the union of cliques on these classes. Each missing
pair within a class is the unique endpoint pair of at least $D/2$ induced
three-vertex paths. For each edge between classes, the symmetric difference
of the closed neighbourhoods has size at least $D/2$, so the edge lies
on at least $D/2$ such paths. Each path contains just two edges.
Since $P(H)=O(sD)$, there are $O(s)$ discrepancies in total.

It remains to show that there are exactly $j$ classes. Denote them by
$V_1,\ldots,V_{j'}$ and write $u_i=|V_i|$ for $1\leq i\leq j'$.
Each discrepancy contributes at most two to the total error in
replacing the closed degree of each regular vertex by the size of its
class. The $o(D)$ exceptional vertices are incident with $o(D^2)$ edges
since $\Delta(H)=O(D)$. Hence
\[
 \sum_{i=1}^{j'}\sum_{v\in V_i}|\widehat d_H(v)-u_i|=o(D^2).
\]
Write $\binom z2=z(z-1)/2$ for integers $z$. The summand in
\eqref{eq:intro-cost} at $v$ is $2\binom{\widehat d_H(v)-D}{2}$.
Replacing $\widehat d_H(v)$ by $u_i$ changes the summand by at most
$O(D)|\widehat d_H(v)-u_i|$. Since $\mathcal E_D(H)=O(sD)=o(D^3)$,
we obtain $\sum_i u_i\binom{u_i-D}{2}=o(D^3)$. Each binomial
coefficient is nonnegative and $u_i\geq D/2$, so
$\sum_i\binom{u_i-D}{2}=o(D^2)$.

By deleting the edges incident with exceptional vertices and correcting
the discrepancies among regular vertices, we obtain disjoint cliques
on $V_1,\ldots,V_{j'}$ and isolated vertices. In total $o(D^2)$ pairs
change. As $|m-m_T|=s$ and $\sum_i u_i=n-o(D)$, we have
\[
 m_T=\sum_{i=1}^{j'}\binom{u_i}{2}+o(D^2)
     =Dn-j'C+\sum_{i=1}^{j'}\binom{u_i-D}{2}+o(D^2).
\]
Comparing with $m_T=Dn-jC$, we obtain $(j'-j)C=o(D^2)$.
Since $C\sim D^2/2$ and $j'-j$ is an integer, $j'=j$.

\subsection{A nearly balanced partition below a Tur\'an number}

Suppose $e<t_j(n)$, so $\alpha=2$ in~\eqref{eq:near-unions}.
To apply Lemma~\ref{thm:balanced}, we first assign each exceptional
vertex to a class in which it has only $o(D)$ nonneighbours
in $H$. Each vertex $v$ has a regular nonneighbour since
$\Delta(H)=O(D)$ and $D=o(n)$. By~\eqref{eq:near-unions}, comparison
with such a nonneighbour gives $\widehat d_H(v)\geq(1-o(1))D$.
Applying the edge bound at any neighbour gives
$\widehat d_H(v)\leq(2+o(1))D$.

Fix an exceptional vertex $v$. We show that $v$ is adjacent in $H$
to all but $o(D)$ vertices of some regular class by varying its regular
neighbours while keeping their number fixed. For a possible neighbourhood
$W\subseteq V(H)\setminus\{v\}$, put
\[
 A(W)=\overline e_H(W)+\sum_{w\in W}d_{H-v}(w).
\]
If $W$ is the current neighbourhood of $v$ and $w\notin W\cup\{v\}$, then
\[
 A(W\cup\{w\})-A(W)=d_{H-v}(w)+|W\setminus N_H(w)|=U(v,w)-2,
\]
where $U(v,w)$ is computed just before inserting $vw$. By
Lemma~\ref{thm:toggle}, the change in $i_r$ on insertion is therefore
$K(A(W\cup\{w\})-A(W))-(B-2K)+o(DK)$. Deletion reverses the sign.
To replace $W=N_H(v)$ by $W'$ with the same size and the same
exceptional neighbours, we insert and delete equal numbers of edges,
at most $O(D)$ of each. Thus the terms $B-2K$ cancel. By minimality,
\[
 0\leq K\bigl(A(W')-A(W)\bigr)+o(D^2K).
\]

The degree sum in $A(W)$ changes by $o(D^2)$, since all regular
vertices have degrees $(1+o(1))D$. For $1\leq i\leq j$, put
$l_i=|W\cap V_i|$. There are $o(D^2)$ discrepancies among the regular
vertices and only $o(D)$ exceptional vertices. Hence
\[
 \overline e_H(W)=\sum_{i<h}l_i l_h+o(D^2)
  =\frac12\left(\left(\sum_i l_i\right)^2-\sum_i l_i^2\right)+o(D^2).
\]
The same estimate holds for $W'$. Since $\sum_i l_i$ is fixed,
the inequality for $A(W')-A(W)$ shows that $\sum_i l_i^2$ is within
$o(D^2)$ of its maximum.
Consequently $\max_i l_i=(1+o(1))D$. Otherwise, since
$\sum_i l_i\geq(1-o(1))D$, we could move $\lfloor\varepsilon D\rfloor$
neighbours into a class with largest $l_i$ for some fixed $\varepsilon>0$.
The increase in the sum of squares would be at least
$\lfloor\varepsilon D\rfloor^2$, a contradiction.

Assign each exceptional vertex to a class maximising $l_i$. We obtain
classes $C_1,\ldots,C_j$ of sizes $x_1\leq\cdots\leq x_j$ with
$x_i=(1+o(1))D$. The pairs incident with exceptional vertices add
only $o(D^2)$ discrepancies, since $\Delta(H)=O(D)$.
Moreover, the maximum internal degree of $G$ is $o(D)$.

If $G$ has no internal edge, Lemma~\ref{thm:multipartite} contradicts
the choice of $G$. Otherwise let $vw$ be an internal edge of $G$ in $C_i$.
Since $vw\notin E(H)$, we have $U(v,w)\geq(2-o(1))D$
by~\eqref{eq:near-unions}. As $|C_i|=(1+o(1))D$, we may assume that
$v$ has at least $D/3$ neighbours in $H$ outside $C_i$.
Choose one such neighbour $z\in C_b$. The union $N_H[v]\cup N_H[z]$
contains all but $o(D)$ vertices of $C_i\cup C_b$ and has size at
most $(2+o(1))D$. Thus $v$ has at least $D/3-o(D)$ neighbours in $C_b$.
If $v$ had a neighbour in a third class $C_c$, the corresponding
union would contain all but $o(D)$ vertices of $C_i\cup C_c$ as well
as these neighbours in $C_b$, contrary to~\eqref{eq:near-unions}.
Hence every neighbour of $v$ outside $C_i$ lies in $C_b$.
Since $n/j\sim D$, the partition satisfies Lemma~\ref{thm:balanced}
with $\delta=1/4$, contradicting the choice of $G$.

\subsection{Recovering the extra part above a Tur\'an number}

Suppose now that $e>t_j(n)$, so $k=j+1$ and $\alpha=1$ in~\eqref{eq:near-unions}.
To apply Lemma~\ref{thm:multipartite}, we seek a partition of $G$ into
$j+1$ independent sets. We first enlarge the $j$ regular classes and
identify an independent set $X$ among the exceptional vertices.
The edges of $H$ between the enlarged classes then determine how
the remaining vertices can be assigned.

By~\eqref{eq:near-unions}, every closed degree is at most $(1+o(1))D$.
No edge of $H$ joins distinct regular classes, since the union of the closed
neighbourhoods would cover all but $o(D)$ vertices of both classes.
Similarly, if an exceptional vertex has a regular neighbour, it has only
$o(D)$ neighbours outside that neighbour's class. Fix $\gamma=49/100$.
Let $X$ consist of the exceptional vertices of closed degree at most
$\gamma D$. Since there are $o(D)$ exceptional vertices, each remaining
exceptional vertex has a regular neighbour
and hence at least $(\gamma-o(1))D$ neighbours in a single regular
class. Assign it to that class.

Since $2\gamma<1$, the nonedge bound in~\eqref{eq:near-unions}
forces $H[X]$ to be complete. Denote the enlarged groups by $C_i$
for $1\leq i\leq j$ and put
\[
 A_i=|C_i|,\qquad J_i=e(G[C_i]),\qquad
 m_i(x)=|N_H(x)\cap C_i|\quad(x\in X).
\]
The regular classes have $O(s)$ discrepancies in total, and adding the exceptional vertices
changes $o(D^2)$ pairs within groups. Hence
\[
 A_i=(1+o(1))D,\qquad \sum_i J_i=o(D^2),\qquad
 \Delta(G[C_i])\leq(1-\gamma+o(1))D .
\]
Call edges of $H$ between distinct groups crossing edges, and let $p_i$
count their distinct endpoints in $C_i$. Since every vertex of $C_i$
has $o(D)$ neighbours outside $C_i$ in $H$, the closed neighbourhoods
of two crossing endpoints in different groups overlap in $o(D)$ vertices.
Each endpoint of a crossing edge has closed degree at least
$(\gamma-o(1))D$, so~\eqref{eq:near-unions} bounds the other closed
degree by $(1-\gamma+o(1))D$. Thus all crossing endpoints are exceptional,
$\sum_i p_i=o(D)$, and their degrees in $G[C_i]$ lie between
$(\gamma-o(1))D$ and $(1-\gamma+o(1))D$.

Consider a group $C_i$ with $p_i=0$. Since $G$ is complete between
$C_i$ and the other groups, only the vertices of $X$ can prevent
a clique outside $C_i$ from extending to a given vertex of $C_i$.
We use this observation to replace $G[C_i]$ by a bipartite graph
without increasing $N_r(G)$. Write $A=A_i$, $J=J_i$ and choose $l$
with $7D/10-O(1)\leq l<A$ and
$l(A-l)\geq J$. Such a choice exists since $J=o(D^2)$.
Replace $G[C_i]$ by a bipartite graph with $l$ leaves and $A-l$ centres,
placing the $J$ edges at successive centres, filling each to capacity
before using the next. Preserve $m_i(x)$ for each $x\in X$ by joining
$x$ in $H$ to the first $m_i(x)$ centres, continuing with leaves
if necessary.

Fix a clique of $G$ outside $C_i$. It contains at most one vertex
$x\in X$. The number of extensions by one vertex of $C_i$ is unchanged,
since $m_i(x)$ is fixed. For extensions by two vertices, all $J$ edges
are available if the clique avoids $X$. If it contains $x$, the original
number of forbidden edges is at most $\Delta(G[C_i])m_i(x)$.
After the replacement, $x$ excludes the first $m_i(x)$ centres or
all centres if $m_i(x)>A-l$. The number of available edges is therefore
\[
 \max\{0,J-lm_i(x)\}\leq\max\{0,J-\Delta(G[C_i])m_i(x)\},
\]
where $\Delta(G[C_i])\leq(1-\gamma+o(1))D<l$ refers to the original
graph. No extension can use three vertices of the new bipartite graph.
Thus no extension count increases.

If $m_i(x)>0$, every original edge of $G[C_i]$ must therefore meet
$N_H(x)$. Otherwise the number of available edges decreases strictly.
For a strict decrease in $N_r(G)$, extend $x$ by $r-3$ vertices outside
$C_i\cup X$. Such extensions exist greedily, since at each step
$\Delta(H)=O(D)$ excludes at most $O(rD)=o(n)$ vertices in total.

We next show that all crossing edges incident with a given group
have a common endpoint in that group. Suppose $p_i>0$, write $A=A_i$, $J=J_i$
and let $t$ be the least positive integer with $t(A-t)\geq J$.
Since $J=o(D^2)$, we have $t=o(D)$. We claim that $t=p_i=1$.

Suppose otherwise. Let $R$ be the number of crossing edges incident
with $C_i$. Removing these edges from $H$ reduces the comparison
to the case $p_i=0$. After the bipartite replacement with
$l=A-t$, we insert $R$ crossing edges at centres of small closed degree.
We will show that the insertions destroy more independent $r$-sets
than the removals create.

If $t\geq2$, take $h=t-1$ full centres, which exist since
$J>(t-1)(A-t+1)$. If $t=1$, then $p_i\geq2$ and counting the
internal edges at two crossing endpoints gives
$J\geq(2\gamma-o(1))D$. Take the sole centre and put $h=1$.
In both cases each chosen centre has closed degree at most $(1-2\gamma+o(1))D$
in $H$. Counting the internal edges at crossing endpoints gives
$(\gamma-o(1))Dp_i\leq2J\leq2tA$. Since $t\leq2h$ and $A\sim D$, we have $p_i\leq10h$.

For each $b\ne i$ and each $z\in C_b$ with a neighbour in $C_i$ in
the original $H$, let $d_z$ be the original number of such neighbours.
Join $z$ in $H$ to
$\min\{h,d_z\}$ distinct chosen centres. Since $d_z\leq p_i\leq10h$,
we restore at least $R/10$ edges this way. For each $b\ne i$ choose
$10p_b$ further vertices of $C_b$ with no original neighbour in $C_i$.
This is possible since $A_b\sim D$ and $\sum_b p_b=o(D)$. There are
$10hp_b\geq p_ip_b$ pairs between these vertices and the chosen centres,
enough to restore the original edge count between $C_i$ and $C_b$.
Each chosen centre acquires at most $11\sum_b p_b=o(D)$ crossing
neighbours, and a vertex in any other group acquires at most $h=o(D)$.

Let $\overline U_-$ and $\overline U_+$ be the averages of $U(v,w)$
over the $R$ deleted and $R$ inserted edges $vw$, respectively, computed
immediately before each change. At deletion each endpoint has at least
$(\gamma-o(1))D$ closed neighbours in its own group. At insertion
the chosen centre has closed degree at most $(1-2\gamma+o(1))D$.
The other endpoint has closed degree at most $(1+o(1))D$, and at most
$(1-\gamma+o(1))D$ if it was originally adjacent to a vertex of $C_i$.
The latter bound applies to at least a tenth of the insertions. Hence
\[
 \overline U_-\geq(2\gamma-o(1))D,\qquad
 \overline U_+\leq(2-21\gamma/10+o(1))D.
\]
Thus $\overline U_--\overline U_+\geq(41\gamma/10-2-o(1))D$, with
$41\gamma/10-2=9/1000>0$.
For each fixed outside clique, the bipartite replacement does not
increase the number of extensions, by the comparison for $p_i=0$.
It changes $o(D^2)$ pairs since $J=o(D^2)$ and $|X|=o(D)$.
Also $R\leq p_i\sum_{b\ne i}p_b=o(D^2)$, and the maximum degree
in $H$ remains $O(D)$. Hence Lemma~\ref{thm:toggle} applies throughout
the removals and insertions. The $R$ removals increase the number of
independent $r$-sets by $R(B-\overline U_-K)+o(RDK)$, and the $R$
insertions decrease it by $R(B-\overline U_+K)+o(RDK)$. The total
change in $N_r(G)$ is at most
\[
 RK(\overline U_+-\overline U_-)+o(RDK)<0.
\]
Since the final graph has $n$ vertices and $e$ edges, this contradicts
minimality and proves $t=p_i=1$.

Suppose $p_i=1$ and denote the unique crossing endpoint by $y_i$.
We show that all $J_i$ edges of $G[C_i]$ meet $y_i$. Since $t=1$,
we can replace these edges by a star centred at $y_i$, retaining all
crossing edges. Keep $m_i(x)$ fixed and join $x$ to $y_i$ in $H$
whenever $m_i(x)>0$.

For an outside clique avoiding all crossing neighbours of $y_i$, the
comparison for $p_i=0$ applies with $l=A_i-1$. If the clique contains
a crossing neighbour $y_b$, it cannot use $y_i$, so no edge of the new
star extends the clique. For extensions by one vertex, $y_b$ excludes
$y_i$ and a vertex $x\in X$ in the clique excludes $m_i(x)$ vertices.
Since $m_i(x)$ is fixed, the number of extensions can increase only
if $x$ now excludes $y_i$ but did not do so originally.

In the original graph, $xy_b\notin E(H)$ and $\widehat d_H(x)\leq\gamma D$.
Hence $\widehat d_H(y_b)\geq(1-\gamma-o(1))D$ by~\eqref{eq:near-unions}.
The closed neighbourhoods of $y_i$ and $y_b$ overlap in $o(D)$
vertices. Applying the edge bound to $y_i y_b$ therefore yields
$\widehat d_H(y_i)\leq(\gamma+o(1))D$. As $2\gamma<1$, the nonedge
bound forces $xy_i\in E(H)$ already. Thus no extension count increases.

An original edge avoiding $y_i$ forms a triangle in $G$ with $y_b$.
Extending this triangle by $r-3$ vertices outside $C_i$ gives a strict
decrease in the number of extensions by two vertices, a contradiction.
Hence the original edges form a star, whose spokes we retain.
For each $x$ with $m_i(x)>0$, every original spoke meets $N_H(x)$.
Otherwise extending $x$ and that spoke by $r-3$ vertices outside
$C_i\cup X$ avoiding the crossing neighbours of $y_i$ yields a strict decrease.
These conclusions hold in the original graph for every $i$ with $p_i=1$.
Adjusting the adjacencies to $X$ in these groups successively preserves
minimality and changes each centre's degree by only $o(D)$.

We next show that there is at most one crossing edge. Fix such an edge
$y_i y_b$ and keep all adjacencies to $X$ as adjusted above. Let
$T_0=J_i+J_b$. Vary the two star sizes while keeping their sum $T_0$
fixed. Since $0\leq J_i\leq A_i-1$ and $0\leq J_b\leq A_b-1$, the
range of $J_i$ is
\[
 \max\{0,T_0-A_b+1\}\leq J_i\leq\min\{A_i-1,T_0\}.
\]
Both stars have between $(\gamma-o(1))D$ and $(1-\gamma+o(1))D$
spokes, so the current value of $J_i$ is interior.
Fix a clique outside $C_i\cup C_b$. Extensions using at most one vertex
in each group are independent of the star sizes. For an extension using
a spoke, the choice of its leaf is immaterial, since each $x\in X$
adjacent in $G$ to the centre is adjacent to the entire group.
No clique can use both stars, since $y_i y_b\notin E(G)$.
Thus $N_r(G)$ is affine in $J_i$ and $J_b$, hence also in $J_i$ alone.
An interior integer minimum forces the slope to vanish, so both
endpoints attain the minimum.

We compare the two minimisers at the endpoints of this interval.
The closed degree of the centre $y_i$ is $A_i-J_i+o(D)$, and
$(2\gamma-o(1))D\leq T_0\leq(2-2\gamma+o(1))D$.
At the lower endpoint for $J_i$, we have
\[
 \widehat d_H(y_i)\geq\min\{A_i,A_i+A_b-1-T_0\}\geq(2\gamma-o(1))D.
\]
At the upper endpoint, we have
\[
 \widehat d_H(y_i)\leq\max\{1,A_i-T_0\}+o(D)\leq(1-2\gamma+o(1))D.
\]
Any third crossing endpoint $y_c$ has unchanged closed degree between
$(\gamma-o(1))D$ and $(1-\gamma+o(1))D$, with only $o(D)$ closed
neighbours in common with $y_i$. At the lower endpoint,
$U(y_i,y_c)\geq(3\gamma-o(1))D$, whereas at the upper endpoint,
$U(y_i,y_c)\leq(2-3\gamma+o(1))D$. Since $3\gamma>1$,
\eqref{eq:near-unions} forces $y_i y_c$ to be a nonedge of $H$ in
the first graph and an edge in the second. This contradicts the
fact that all crossing edges are fixed.

At the upper endpoint, $U(x,y_i)\leq(1-\gamma+o(1))D$ for every
$x\in X$, so $xy_i\in E(H)$ by~\eqref{eq:near-unions}.
Interchanging $i,b$ gives $xy_b\in E(H)$ as well. Thus the original
values satisfy $m_i(x),m_b(x)>0$ for every $x\in X$.

In fact both centres were adjacent in $H$ to all of $X$ originally.
If $xy_i\notin E(H)$, then $x$ must be adjacent in $H$ to all
$J_i\geq(\gamma-o(1))D$ leaves, since every spoke meets $N_H(x)$.
Move $x$ from $X$ to $C_i$ in the original partition, leaving the
graph unchanged. Since $\widehat d_H(x)\leq\gamma D$, the vertex
$x$ has $o(D)$ neighbours outside $C_i$ in $H$ and at most
$(1-\gamma+o(1))D$ neighbours inside $C_i$ in $G$. Other internal
degrees change by at most one and there are still $o(D)$ crossing
endpoints. Hence the proof of $p_i\leq1$ applies to the new partition.
But $m_b(x)>0$ makes $x$ a second crossing endpoint in $C_i$.

We now show that at most one group with $p_i=0$ has $J_i>0$,
and that no such group exists if there is a crossing edge. Suppose
$p_i=0$ and $J_i>0$. Use the bipartite replacement with
$l=\lfloor7D/10\rfloor$ leaves and $J_i+z$ edges for $z=-1,0,1$,
preserving each $m_i(x)$. When $m_i(x)>0$, every original internal
edge meets $N_H(x)$, so $J_i\leq(1-\gamma+o(1))Dm_i(x)$.
Thus $J_i+1\leq lm_i(x)$ and no new internal edge extends $x$.

If there is a second such group $C_b$, change its internal edge count by
$-z$ in the same way. If there is a crossing edge, take $C_b$ to be
one of the two groups containing its endpoints and change the star size
in $C_b$ by $-z$. In either case the resulting graph has $e$ edges
and still minimises $N_r$ at $z=0$.

Fix a clique outside $C_i\cup C_b$. Since $G$ is complete between
$C_i$ and $C_b$, its extensions into the two groups can be chosen
independently. In each group the number of choices of a single vertex
is fixed, and either all internal edges or none are available.
In particular, a crossing centre in the outside clique forbids every
spoke of the other star. Thus the only contribution quadratic in $z$
arises when the extension uses an internal edge of each group. In this
case the number of choices is either zero or $(J_i+z)(J_b-z)$.
A clique of size $r-4$ avoiding $X$, the two groups and any crossing
centre admits all $(J_i+z)(J_b-z)$ choices. Such a clique exists by
greedy extension, including the empty clique when $r=4$. Hence the
coefficient of $z^2$ in $N_r$ is strictly negative, contradicting
minimality at $z=0$.

If a crossing edge exists, its centres together with $X$ form a clique in
the original $H$. Removing the centres from their groups leaves $j$ cliques,
since all internal edges of $G$ belong to the two stars. In the absence
of a crossing edge, $X,C_1,\ldots,C_j$ are already cliques of $H$ if
all $J_i=0$. In either case $G$ is $(j+1)$-partite, contradicting
Lemma~\ref{thm:multipartite}.

It remains to consider the case with no crossing edge and a unique
group $A$ containing edges of $G$. Let $C_*$ be a smallest group
other than $A$. For each $x\in X$, move all its $H$-neighbours in
the groups other than $A$ into $C_*$, preserving their number. This
is possible since $d_H(x)\leq\gamma D<|C_*|$.

To compare $r$-cliques containing $x$, fix their vertices in $A$.
Suppose $q\geq1$ further vertices are needed from the other groups,
whose sizes form a vector $u$. A forbidden vertex in group $i$
excludes $E_{q-1}(u_{\widehat i})$ choices. This number is largest
for a smallest group, by the coordinate comparison in the proof of
Lemma~\ref{thm:multipartite}. If all forbidden vertices lie in $C_*$,
the excluded choices are disjoint. Hence moving the neighbours into
$C_*$ cannot increase the count. Since an $r$-clique uses at most
one vertex of $X$, the resulting graph $G'$ also minimises $N_r$.

The graph $F=G'[A\cup C_*\cup X]$ has $N=(2+o(1))D$ vertices and
$e(F)=N^2/4+o(N^2)$. It is completely joined to the other $j-2$
independent groups. If $e(F)\leq t_2(N)$, a bipartite replacement
would give a $j$-partite graph with $e>t_j(n)$ edges. Thus
$t_2(N)<e(F)<t_3(N)$ for large $D$.

Replace $F$ by a canonical tripartite graph with the same numbers
of vertices and edges. It minimises triangles by
Theorem~\ref{thm:main}\ref{thm:main:i} and contains no $K_4$.
The number of $r$-cliques using at most two vertices of $F$ is unchanged.
As each triangle and each $K_4$ extends through the remaining groups,
minimality forces $F$ to minimise triangles and contain no $K_4$.
By Corollary~\ref{thm:components}, $F$ is tripartite or arises from a
complete bipartite graph by inserting triangle-free graphs in its parts.
In the latter case only one part can contain edges, since otherwise
there is a $K_4$. Thus $G'$ is $(j+1)$-partite or belongs to $\mathcal K$.
By Lemma~\ref{thm:multipartite} and Theorem~\ref{thm:restricted},
$G'\in\mathcal H_1^*\cup\mathcal H_2^*$.

If no edge moved, this contradicts the choice of $G$. Otherwise
some vertex of $X$ has a neighbour in $C_*$ in $H'=\overline{G'}$.
Suppose $G'\in\mathcal H_1^*$. All vertices of $X$ lie in the
modified triangle-free block, since outside it the components of $H'$
are cliques of size $(1+o(1))D$ and $\widehat d_{H'}(x)\leq\gamma D$
for $x\in X$. The entire clique $C_*$ of $H'$ therefore lies in the
block. Every two vertices of the block outside $C_*$ have a common
$G'$-neighbour in $C_*$, since only vertices of $X$ miss neighbours
there and $2\gamma D<|C_*|$. Thus the rest of the block is independent
in $G'$. Splitting the block into these two independent sets gives
a partition into $j+1$ independent sets preserved on reversing the moves.

Suppose instead that $G'\in\mathcal H_2^*\setminus\mathcal H_1^*$.
As $\widehat d_{H'}(x)\leq\gamma D$ for $x\in X$, all of $X$ lies in
the small part. Each group other than $A$
is an $H'$-clique of order $(1+o(1))D$. It meets exactly one large
part, since the small part has size $o(D)$ and distinct large parts
are completely joined in $G'$. The group contains that entire large
part since its only outside neighbours in $H'$ belong to $X$. Place
each such group wholly in its corresponding large part, leaving $X$
in the small part. Reversing the moves preserves this partition as
well. In both cases $G$ is $(j+1)$-partite. By Lemma~\ref{thm:multipartite},
$G\in\mathcal H_1^*\cup\mathcal H_2^*$, contrary to the choice of $G$.
\end{proof}

\section{From near-extremal structure to exact extremisers}\label{sec:comparison}

Lemma~\ref{thm:balanced} treats nearly balanced partitions. We now consider
partitions with one smaller class $S$ and all missing crossing edges incident
with $S$. Our aim is to rule out internal edges in a minimiser outside
$\mathcal H_1^*\cup\mathcal H_2^*$. Sections~\ref{sec:growth} and~\ref{sec:fixed}
use the following comparison.

\begin{lemma}\label{thm:compare}
Let $G$ be an extremal $(n,e)$-graph for $K_r$ along a sequence with
$t_{k-1}(n)<e\leq t_k(n)$ and $4\leq r\leq k$. Put $p=k-1$, $a=a_p^*$
and $b=b^*$. Suppose $a\to\infty$, $b/a\to\beta\in(0,1)$ and $G$ admits
a partition $A_1,\ldots,A_p,S$ with
\[
 x_i=|A_i|=a+o(a),\qquad s=|S|=b+o(a),\qquad x_1\leq\cdots\leq x_p.
\]
The $A_i$ are pairwise completely joined and the maximum internal degree
is $o(a)$. For $v\in S$ and $i\in[p]$, put
\[
 m_i(v)=|A_i\setminus N_G(v)|,\qquad M_i=\sum_{v\in S}m_i(v),\qquad
 M=\sum_i M_i=o(a^2).
\]
Assume the following for some fixed $\delta>0$.
\begin{enumerate}[label=\textup{(\roman*)}]
\item Every internal edge has an endpoint missing at least $\delta a$ neighbours outside its class.
\item If $m_i(v)>0$, then $\sum_{j\ne i}m_j(v)=o(a)$ uniformly.
\item Along any subsequence with $M=O(a)$, there is a fixed $\rho>0$ such that
$m_i(v)\leq(1-\rho)a$ for all $v,i$. On this subsequence both endpoints of every edge of $G[S]$
miss at least $\delta a$ neighbours outside $S$.
\end{enumerate}
Then $G\in\mathcal H_1^*\cup\mathcal H_2^*$ for all sufficiently large members of the sequence.
\end{lemma}

\begin{proof}
Suppose that $G\notin\mathcal H_1^*\cup\mathcal H_2^*$ along a subsequence.
If $G$ had no internal edge, then $G$ would be $k$-partite, contrary
to Lemma~\ref{thm:multipartite} and the extremality of $G$. We show
that the presence of an internal edge also leads to a contradiction.

\subsection{Counting cliques in nearly multipartite graphs}

We compare the number of transversal cliques lost through missing
edges with the number of cliques containing one internal edge.
Write $x=(x_1,\ldots,x_p)$ and $\eta=a-b$. Let the host be the complete
$k$-partite graph with parts $A_1,\ldots,A_p,S$. A missing edge between
$S$ and $A_i$ lies in $C_i:=E_{r-2}(x_{\widehat i})$ transversal
$r$-cliques of the host. An internal edge of $A_i$ belongs to exactly
$C_i$ cliques formed by choosing the other $r-2$ vertices in distinct
large classes other than $A_i$. To make the same comparison for an
edge of $G[S]$, we specify which large class to omit.

Assign the edges of $G[A_i]$ to $i$. If $v\in S$ has $\Omega(a)$
nonneighbours outside $S$, they all lie in one class $A_{i(v)}$.
Indeed, if two of the $m_j(v)$ were positive, applying (ii) to each would
give $\sum_j m_j(v)=o(a)$. Orient each edge $vw$ of $G[S]$ from an
endpoint $v$ as in (i) and assign it to $i(v)$.

Let $J_i$ be the number of internal edges assigned to $i$. By (i),
each such edge has an endpoint incident with at least $\delta a$
missing edges between $A_i$ and $S$. Counting the two endpoints of
each missing edge, we find at most $2M_i/(\delta a)$ such vertices.
As the maximum internal degree is $o(a)$, there is an $\varepsilon=o(1)$
such that $J_i\leq\varepsilon M_i$ for every $i\in[p]$. Put
$M_i'=M_i-J_i$ and $M'=\sum_iM_i'$. Since $G$ has an internal edge,
(i) implies $M\geq\delta a$. Comparing the edge counts of $G$ and the host, we have
\[
 M'=E_2(x,s)-e=M-\sum_i J_i\sim M.
\]

For an edge $vw$ of $G[S]$ oriented from $v$ to $w$, let $W(vw)$ count
the extensions of $vw$ to an $r$-clique using $r-2$ distinct large classes.
The number of transversal $r$-cliques in $G$ is at least
$E_r(x,s)-\sum_i M_iC_i$, since a clique of the host may contain several missing edges.
Adding $\sum_i J_iC_i$ counts the extensions of the internal edges in the
large classes and assigns $C_{i(v)}$ extensions to each edge $vw$ in $S$.
Put $W_0=E_r(x,s)-\sum_i M_i'C_i$. Replacing $C_{i(v)}$ by $W(vw)$
for each edge in $S$, we obtain
\begin{equation}\label{eq:base-count}
 N_r(G)\geq W_0-\sum_{vw\in E(G[S])}\bigl(C_{i(v)}-W(vw)\bigr).
\end{equation}
No clique counted by an internal edge contains a second internal edge.

To bound $W_0$ from below, note that $M_i'\geq0$ and $C_i\leq C_1$
for all $i$, since $x_i\geq x_1$. As $M'=o(a^2)$ and $sx_1\sim\beta a^2$,
we can delete $M'$ edges between $S$ and $A_1$ in the host.
Each transversal clique contains at most one of these edges.
The resulting graph belongs to $\mathcal K$ and has $e$ edges.
Thus Theorem~\ref{thm:restricted} implies
\begin{equation}\label{eq:host-lower}
 W_0\geq E_r(x,s)-M'C_1\geq h_r^*(n,e).
\end{equation}

To compare $W_0$ with $h_r^*(n,e)$ more precisely, put
$d_i=x_i-a$, $h=s-b$ and $V=\sum_i d_i(d_i-1)/2$.
Balancing the large classes cannot decrease the number of host edges,
so $F_k(s)\geq e$ and $h\geq0$ by the minimality of $b$.
Let $c$ count the canonical parts of size $a+1$. Counting vertices
in the two partitions, we obtain $\sum_i d_i=c-h$ and hence
$\sum_i d_i^2=2V+c-h$. The difference between the sums of the squares
of the large part sizes in the host and in $F^*$ is therefore
\[
 \sum_i(x_i^2-a^2)-c(2a+1)
 =2a(c-h)+2V+c-h-c(2a+1)=2V-(2a+1)h.
\]
The small part contributes $s^2-b^2=2bh+h^2$. Thus the difference
over all parts is $2V-2\eta h+h^2-h$.
Since $2E_2(x,s)=n^2-\sum_i x_i^2-s^2$, we obtain
\begin{equation}\label{eq:host-difference}
 M'=m^*+\eta h-\binom h2-V.
\end{equation}
Each $d_i$ is an integer, so $V\geq0$. By~\eqref{EQ:bound-m*},
$M',V\leq a(h+1)$, and $\max_i|d_i|\leq1+\sqrt{2V}$.
Set $R=V+h^2+1$. Since $h=o(a)$, we have $R=o(a^2)$,
$\max_i|d_i|=O(\sqrt R)$ and $M'+m^*=O(a\sqrt R)$.

We next estimate $W_0-h_r^*(n,e)$ to compare it with the sum in
\eqref{eq:base-count}. The number $W_0$ is the coefficient of $z^r$ in
\[
 (1+sz)\prod_i(1+x_iz)-z^2\sum_i M_i'\prod_{j\ne i}(1+x_jz).
\]
Since $M'=E_2(x,s)-e$, this polynomial and the clique generating
function of a canonical graph both begin with $1+nz+ez^2$. To isolate
the cubic term in their difference, set $w=z/(1+az)$. Then
$1+x_i z=(1+az)(1+d_iw)$ and $1+sz=(1+az)(1-(\eta-h)w)$. Put
\[
 \mathcal A(z)=(1+az)^k(1+w)^c,\qquad
 B_j=[z^r]\mathcal A(z)w^j,\qquad K=B_3.
\]
For $3\leq j\leq r$ we have
\[
 B_j=\sum_{\ell=0}^{r-j}\binom c\ell\binom{k-j-\ell}{r-j-\ell}a^{r-j-\ell},
 \qquad 0<B_{j+1}\leq B_j/a\quad(j<r).
\]
Indeed, the ratio of corresponding nonzero summands in $B_{j+1}$ and
$B_j$ is $(r-j-\ell)/((k-j-\ell)a)$. We prove that
\begin{equation}\label{eq:expansion}
 \frac{W_0-h_r^*(n,e)}K
 =\eta\left(V+\binom h2\right)+m^*h+\sum_iM_i' d_i
       +o\bigl(a(V+h^2+1)\bigr),
\end{equation}
and that, uniformly for distinct $i,j\in[p]$,
\begin{equation}\label{eq:class-extensions}
 E_{r-3}(x_{\widehat i\widehat j})=(1+o(1))K.
\end{equation}

In the canonical graph all $m^*$ deletions join the last part to one
of size $a$. Its clique generating function is therefore
$\mathcal A(z)(1-\eta w-m^*w^2)$. Put
$Q(w)=\prod_i(1+d_iw)/(1+w)^c$. Factoring out $\mathcal A(z)$ from
the difference, we obtain $W_0-h_r^*(n,e)=[z^r]\mathcal A(z)F(w)$, where
\[
 F(w)=Q(w)\left(1-(\eta-h)w-w^2\sum_i\frac{M_i'}{1+d_iw}\right)
            -(1-\eta w-m^*w^2).
\]

We bound the coefficients of $F$ of degree at least four by Cauchy's
estimate. Choose a small absolute $\gamma>0$ so that $|d_iw|\leq1/2$
for all $i$ on $|w|\leq\sigma:=\gamma/\sqrt R$. On this disc,
\[
 \log Q(w)=-h\log(1+w)+O(V|w|^2).
\]
Indeed $\log(1+d_iw)-d_i\log(1+w)$ vanishes for $d_i=0,1$ and is
$O(d_i(d_i-1)|w|^2)$ otherwise, with logarithms vanishing at the origin.
Since $h\sigma+V\sigma^2=O(1)$, we have $Q(w)=O(1)$. Hence
$F(w)=O(1+a\sigma+(M'+m^*)\sigma^2)=O(a/\sqrt R)$.

Write $Q_j=[w^j]Q$ and $F_j=[w^j]F$. Expanding $\log Q$ to degree two
gives $Q_0=1$, $Q_1=-h$ and $Q_2=\binom{h+1}{2}-V$.
Using~\eqref{eq:host-difference}, we obtain $F_0=F_1=F_2=0$ and
\[
 \begin{aligned}
 F_3&=Q_3-(\eta-h)Q_2+hM'+\sum_iM_i' d_i\\
    &=\eta\left(V+\binom h2\right)+m^*h+\sum_iM_i' d_i+Q_3+h^2-2hV.
 \end{aligned}
\]
Since $W_0-h_r^*(n,e)=\sum_{j=3}^r B_jF_j$, it remains to estimate
$Q_3$ and the terms with $j\geq4$. By Cauchy's estimate,
$Q_3=O(R^{3/2})$ and $|F_j|=O((a/\sqrt R)\sigma^{-j})$. Since
$a\sigma\to\infty$ and $B_j\leq K/a^{j-3}$,
\[
 \frac1K\left|\sum_{j=4}^r B_j F_j\right|
 \leq O\left(\frac{a^4}{\sqrt R}\right)
          \sum_{j\geq4}(a\sigma)^{-j}
 =O(R^{3/2})=o(aR).
\]
The remaining terms $Q_3+h^2-2hV$ in $F_3$ are also $O(R^{3/2})=o(aR)$.
This proves~\eqref{eq:expansion}.

To prove~\eqref{eq:class-extensions}, observe that
\[
 E_{r-3}(x_{\widehat i\widehat j})=[z^r]\mathcal A(z)w^3
                 \frac{Q(w)}{(1+d_iw)(1+d_jw)}.
\]
The quotient has constant term one, which contributes $B_3=K$.
On $|w|\leq\sigma$ the quotient is bounded uniformly in $i,j$. By
Cauchy's estimate the coefficient of $w^t$ is $O(\sigma^{-t})$.
Since $B_{3+t}\leq K/a^t$ for $1\leq t\leq r-3$, the total contribution
of positive degrees is $O(K/(a\sigma))=o(K)$.
Excluding $o(a)$ vertices still leaves $(1+o(1))K$ choices, since the
proportion using any prescribed vertex of $A_u$ is at most $1/x_u$.

We now estimate the correction in~\eqref{eq:base-count} for an edge
$vw$ of $G[S]$ oriented from $v$ to $w$. Put $i=i(v)$ and
$Y=\sum_{j\ne i}m_j(w)$. We claim that
\[
 C_i-W(vw)\leq(1+o(1))K\frac{m_i(v)}a\,Y.
\]
If $Y=0$, every extension avoiding $A_i$ is present. Suppose $0<Y=o(a)$.
By~\eqref{eq:class-extensions}, at most
$(1+o(1))KY$ such extensions are lost. As $m_j(w)>0$ for some $j\ne i$,
condition (ii) implies $m_i(w)=o(a)$. If $m_i(v)\leq(1-\varepsilon_0)a$
for a fixed $\varepsilon_0>0$, then $v,w$ have at least $\varepsilon_0a/2$
common neighbours in $A_i$. Fix $j\ne i$. Each common neighbour extends
$vw$ to an $r$-clique in $(1+o(1))K$ ways by choosing one vertex from
each of $r-3$ other large classes, avoiding $A_j$ and the nonneighbours of $w$.
These distinct extensions meeting $A_i$ outnumber those lost. Thus
$C_i>W(vw)$ requires $m_i(v)/a\to1$, proving the claim in this case.

If $Y=\Omega(a)$, then $w$ has index $j\ne i$. Among extensions using at
most one of $A_i,A_j$, those avoiding both classes occur in both counts.
For the remaining extensions, the difference in the number of choices from
$A_i\cup A_j$ is $x_j-(x_i-m_i(v))-(x_j-m_j(w))$. Thus
\[
 C_i-W(vw)\leq(m_i(v)+m_j(w)-x_i)E_{r-3}(x_{\widehat i\widehat j}).
\]
Since $Y=m_j(w)$ and $x_i=a+o(a)$, we have
$m_i(v)+m_j(w)-x_i\leq m_i(v)m_j(w)/a+o(a)$ by
$(x_i-m_i(v))(x_j-m_j(w))\geq0$. Both factors in $m_i(v)m_j(w)$ are
$\Omega(a)$, so~\eqref{eq:class-extensions} proves the claim.
The bound is uniform, since a sequence violating it would have a
subsequence with $Y=o(a)$ or $Y=\Omega(a)$.

For each oriented edge $vw$ the product $m_{i(v)}(v)Y$ counts pairs
of missing crossing edges with distinct indices, one incident with $v$
and the other with $w$. Each pair determines $v,w$ up to order and is
therefore counted at most once. Summing over $E(G[S])$ in~\eqref{eq:base-count},
we obtain
\begin{equation}\label{eq:loss-total}
 N_r(G)\geq W_0-(1+o(1))\frac Ka\sum_{i<j}M_iM_j .
\end{equation}

\subsection{Rounding and equality}\label{sec:rounding}

By~\eqref{eq:base-count} and the extremality of $G$, we have
$W_0-h_r^*(n,e)\leq\sum_{vw\in E(G[S])}(C_{i(v)}-W(vw))$.
We show that every summand is nonpositive. When $h\to\infty$,
we combine~\eqref{eq:expansion} and~\eqref{eq:loss-total} to show that
all missing crossing edges meet the same large class. For bounded $h$, we use the integrality
of the part sizes to compare the two sides edge by edge.

Both arguments require $V=O((h+1)^2)$. Since $M\sim M'\leq a(h+1)$,
it follows from~\eqref{eq:host-lower} and~\eqref{eq:loss-total} that
\[
 0\leq\frac{W_0-h_r^*(n,e)}{K}=O(M^2/a)=O\bigl(a(h+1)^2\bigr).
\]
In~\eqref{eq:expansion} the only main term that can be negative is
$\sum_iM_i'd_i$, whose absolute value is at most $a(h+1)(1+\sqrt{2V})$.
Since $\eta=\Theta(a)$, we can absorb the $o(aV)$ error into $\eta V$
and obtain $V\leq C_0((h+1)^2+(h+1)\sqrt V)$ for some constant $C_0$.
The bound on $V$ follows from
$C_0(h+1)\sqrt V\leq V/2+C_0^2(h+1)^2/2$.
For $i\in[p]$ put $u_i=M_i'/\eta$ and let $U=\sum_i u_i$.

Suppose first that $h\to\infty$ along a subsequence. By~\eqref{eq:host-difference},
$M'=\eta h+O(a+h^2)$, so $U\sim h$ since $h=o(a)$. Put $z_i=\max\{-d_i,0\}$.
Using $V\geq\frac12\sum_i z_i^2$, $\binom h2=U^2/2+o(h^2)$ and
$d_i\geq-z_i$ in~\eqref{eq:expansion} and completing the squares, we obtain
\[
 \frac{W_0-h_r^*(n,e)}{K\eta}
 \geq\frac12\sum_i(z_i-u_i)^2+\sum_{i<j}u_i u_j-o(h^2).
\]
Since $M_i'\geq(1-\varepsilon)M_i$, the loss in~\eqref{eq:loss-total}
divided by $K\eta$ is at most $(\eta/a+o(1))\sum_{i<j}u_iu_j$.
Combining~\eqref{eq:loss-total} with the lower bound on
$(W_0-h_r^*(n,e))/(K\eta)$ and using $N_r(G)\leq h_r^*(n,e)$, we obtain
\[
 \frac12\sum_i(z_i-u_i)^2+
 \left(1-\frac{\eta}{a}-o(1)\right)\sum_{i<j}u_iu_j\leq o(h^2).
\]
As $1-\eta/a\to\beta>0$, both sums are $o(h^2)$.
Consequently $U^2-o(h^2)=\sum_i u_i^2\leq U\max_i u_i$.
For one index $i$ we therefore have $u_i\sim z_i\sim h$, while
$z_j=o(h)$ uniformly for $j\ne i$. Since $x_1\leq\cdots\leq x_p$, this
index is $1$ and $x_j-x_1\geq(1-o(1))M'/\eta$ for every $j>1$.

Put $M_o'=\sum_{j>1}M_j'$ and $M_o=\sum_{j>1}M_j$. By~\eqref{eq:class-extensions}
and $C_1-C_j=(x_j-x_1)E_{r-3}(x_{\widehat 1\widehat j})$, we have
\[
 W_0-(E_r(x,s)-M'C_1)=\sum_{j>1}M_j'(C_1-C_j)
 \geq (1-o(1))KM'M_o'/\eta .
\]
As $M_o\leq M_o'/(1-\varepsilon)$ and $\sum_{i<j}M_iM_j\leq M M_o$,
it follows from~\eqref{eq:loss-total} that
\[
 N_r(G)-(E_r(x,s)-M'C_1)
 \geq\frac{KM'M_o'}{\eta}\left(1-\frac{\eta}{a}-o(1)\right).
\]
By~\eqref{eq:host-lower}, $N_r(G)\leq h_r^*(n,e)\leq E_r(x,s)-M'C_1$.
Since $1-\eta/a\to\beta>0$, we must have $M_o'=M_o=0$. Thus all missing
crossing edges and all internal edges lie in $A_1\cup S$. In particular,
every edge $vw$ of $G[S]$ has $i(v)=1$ and $W(vw)\geq C_1$.

Suppose now that $h=O(1)$. Then $M=O(a)$ and (iii) applies.
Put $\theta=m^*/\eta\in[0,1]$. Since $V=O(1)$, by~\eqref{eq:host-difference}
we have $U=h+\theta+O(1/a)$, with $U=\Omega(1)$ since $M'\sim M\geq\delta a$.
To round the $u_i$ to integers while controlling their sum, set
$\tau_i=u_i(h+\theta)/U=(1+O(1/a))u_i$ and partition $[0,h+\theta)$ into
successive half-open intervals of lengths $\tau_i$.
Choose $\xi$ uniformly in $[0,1)$ and let $N_i$ count the points of
$\mathbb Z+\xi$ in interval $i$. Then $\mathbb E N_i=\tau_i$ for each
$i\in[p]$. The total number of points in $[0,h+\theta)$ is $h$ or $h+1$
with probabilities $1-\theta$ and $\theta$, respectively. Hence
\[
 \mathbb E\binom{\sum_i N_i}{2}
 =(1-\theta)\binom h2+\theta\binom{h+1}{2}
 =\binom h2+h\theta .
\]
Since $\max_i|d_i|=O(1)$, replacing $u_i$ by $\tau_i$ changes
$\sum_i d_i u_i$ by $O(1/a)$. We may therefore write~\eqref{eq:expansion} as
\[
 \frac{W_0-h_r^*(n,e)}{K\eta}
 =V+\mathbb E\left[\binom{\sum_i N_i}{2}+\sum_i d_i N_i\right]+o(1).
\]
Expanding the binomial coefficient and using $V=\sum_i\binom{d_i}{2}$,
we obtain
\[
 V+\binom{\sum_i N_i}{2}+\sum_i d_i N_i
 =\sum_i\binom{d_i+N_i}{2}+\sum_{i<j}N_iN_j .
\]
Since $d_i+N_i$ is an integer, $\binom{d_i+N_i}{2}\geq0$ even when
$d_i+N_i<0$. Taking expectations, we conclude that
\[
 \frac{W_0-h_r^*(n,e)}{K\eta}\geq\sum_{i<j}\mathbb E(N_iN_j)+o(1).
\]

It remains to compare $\sum_{i<j}\mathbb E(N_iN_j)$ with the losses in
\eqref{eq:base-count}. By (ii), (iii) and $M=O(a)$, only $O(1)$ vertices
are incident with edges of $G[S]$, and each has an index. If $i(v)=i(w)=i$,
then $W(vw)\geq C_i$. To treat the other edges, split each interval $i$
with $M_i>0$ into subintervals of lengths $\ell_{v,i}=\tau_i m_i(v)/M_i$
for $v\in S$. Write $N_{v,i}$ for the corresponding point counts.
For $vw$ with $i=i(v)\ne i(w)=j$, count extensions meeting at most
one of $A_i,A_j$ as in the proof of~\eqref{eq:loss-total}.
Since $\ell_{v,i}=m_i(v)/\eta+o(1)$ uniformly, we have
\[
 \frac{C_i-W(vw)}{K\eta}
 \leq\ell_{v,i}+\ell_{w,j}-a/\eta+o(1).
\]

If $X,Y$ count points of the same randomly translated lattice in two half-open
intervals of lengths $l_1,l_2$, respectively, then
\[
 \mathbb E(XY)\geq l_1+l_2-\max\{1,l_1,l_2\}.
\]
If both lengths are at most one or both at least one, then
$(X-1)(Y-1)\geq0$ pointwise. For $l_1\geq1\geq l_2$ we have $XY\geq Y$, and the
remaining case is symmetric. Applying the bound to the subintervals for
$v,w$ and subtracting the estimate for $C_i-W(vw)$, we obtain
\[
 \mathbb E(N_{v,i}N_{w,j})-\frac{C_i-W(vw)}{K\eta}
 \geq \frac a\eta-\max\{1,\ell_{v,i},\ell_{w,j}\}-o(1).
\]
By (iii), both subintervals have length at most $(1-\rho)a/\eta+o(1)$.
Since $\eta/a\to1-\beta$, the difference is at least
$\min\{\beta,\rho\}/(1-\beta)-o(1)$, uniformly bounded away from zero.

On expanding $\sum_{i<j}N_iN_j$, each edge with distinct indices accounts
for a different product $N_{v,i}N_{w,j}$. All other products are nonnegative.
If even one edge had distinct indices, the lower bound for
$(W_0-h_r^*(n,e))/(K\eta)$ would exceed the sum of the losses
$(C_{i(v)}-W(vw))/(K\eta)$ by a positive constant for large $a$.
By~\eqref{eq:base-count}, this would imply $N_r(G)>h_r^*(n,e)$.

In both cases every edge $vw$ of $G[S]$ satisfies $W(vw)\geq C_{i(v)}$.
Combining~\eqref{eq:base-count} and~\eqref{eq:host-lower} with
$N_r(G)\leq h_r^*(n,e)$, we obtain
\[
 N_r(G)=W_0=E_r(x,s)-M'C_1=h_r^*(n,e).
\]
If only one index $i$ has $M_i>0$, then all internal and missing crossing
edges lie in $A_i\cup S$. Replace $G[A_i\cup S]$ by a bipartite graph
on the same parts with the same $sx_i-M'$ edges. This preserves the
number of $r$-cliques meeting $A_i\cup S$ in at most two vertices.
Any triangle in $G[A_i\cup S]$ would extend through $r-3$ other classes,
so the replacement would strictly decrease $N_r(G)$. Thus $G\in\mathcal K$,
contrary to Theorem~\ref{thm:restricted}.

It remains to consider at least two indices with $M_i>0$, so $h=O(1)$.
No vertex of $S$ misses neighbours in two large classes, since two such
missing edges would extend to a common transversal $K_r$ in the host,
making the bound in~\eqref{eq:base-count} strict. Whenever $M_i>0$,
we have $M_i'>0$, so equality in~\eqref{eq:host-lower} forces $C_i=C_1$
and hence $x_i=x_1$. In particular $x_1=x_2$.

We next show that $M<x_1$. Apply Lemma~\ref{lem:transfer} to
$(s,x_1,x_2,\ldots,x_p)$ with $t=1$. Since $x_1=x_2$, the new number
of deletions is $M'-1=\Theta(a)<s(x_1-1)$ for large $a$.
Before the transfer the clique count is $E_r(x,s)-M'C_1=h_r^*(n,e)$.
Afterwards it is at least $h_r^*(n,e)$, so~\eqref{eq:transfer} yields
\[
 0\leq E_{r-3}(x_3,\ldots,x_p)(x_2-s+1-M').
\]
As $k\geq r$, the factor $E_{r-3}(x_3,\ldots,x_p)$ is positive.
Thus $M'\leq x_2-s+1=\eta+O(1)$. Since $M\sim M'$
and $\eta/a\to1-\beta<1$, we have $M<x_1$ for large $a$.

An edge $vw$ of $G[S]$ with common index $i$ would have a common
neighbour in $A_i$ since $M<x_i$. Hence $W(vw)>C_i$, contradicting
equality. For an edge in $A_i$, choose a vertex of $S$ missing a neighbour
in some $A_j$ with $j\ne i$. This vertex is complete to $A_i$, so it
forms a triangle with the edge. Extending through $r-3$ large classes
other than $A_i,A_j$ yields a clique omitted in~\eqref{eq:base-count}.
Thus $G$ has no internal edges, contrary to our initial assumption.
\end{proof}

\section{The exact minimum for a growing Tur\'an index}\label{sec:growth}

We now determine the minimum number of $r$-cliques and all extremal
graphs when $k$ and $n/k$ are sufficiently large and $r/k$ is small.
For an extremal graph $G$, Theorem~\ref{thm:near} covers edge counts near
$t_{k-1}(n)$ or $t_k(n)$. In the remaining range we use a bound on
$\mathcal E_a(\overline G)$, where $a=a_{k-1}^*$, to obtain the partition
required by Lemma~\ref{thm:compare}.

\begin{theorem}\label{thm:growing}
There is an absolute constant $c>0$ such that if
\[
 t_{k-1}(n)<e\leq t_k(n),\qquad 4\leq r\leq ck,\qquad k\leq cn,
\]
then $g_r(n,e)=h_r^*(n,e)$ and the extremal graphs are precisely the members of
$\mathcal H_1^*\cup\mathcal H_2^*$.
\end{theorem}

\begin{proof}
Suppose the theorem fails. Taking $c\to0$, we obtain counterexamples
with $r/k\to0$ and $k/n\to0$. For each triple $(n,k,r)$, choose $e$
maximising $h_r^*(n,e)-g_r(n,e)$ over $t_{k-1}(n)<e\leq t_k(n)$.
If the maximum is zero, choose $e$ for which the classification fails.
By Theorem~\ref{thm:restricted}, in either case there is a minimiser
$G\notin\mathcal H_1^*\cup\mathcal H_2^*$. Put $H=\overline G$,
$a=a_{k-1}^*\sim n/k$ and $b=b^*$.

Pass to a subsequence with $b/a\to\beta$. We first exclude the two
endpoints $\beta=0,1$ in order to apply Lemma~\ref{thm:compare}.
By the formula for $F_k(\ell)-F_k(\ell-1)$ in Section~\ref{sec:preliminaries},
each increment is $O(a)$. Thus $b=o(a)$ would give $e-t_{k-1}(n)=o(a^2)$.
If $b/a\to1$, only $o(a)$ increments remain after $b$, so
$t_k(n)-e=o(a^2)$ since $m^*=O(a)$. Theorem~\ref{thm:near} excludes
both possibilities unless $e=t_k(n)$. In that case Lemma~\ref{thm:coefficient}
with $H_0=\overline{T_k(n)}$ and $D=\lfloor n/k\rfloor$ forces
$\mathcal E_D(H)=0$. All components of $H$ are then cliques of order $D$
or $D+1$, and their number is $k$ by the edge count. Thus $G=T_k(n)$,
a contradiction.

Let $J^*$ be the complement of a canonical $(n,e)$-graph.
Since $e(H)\leq an$, $\Delta(J^*)\leq2a$ and $ra/n=o(1)$,
Lemma~\ref{thm:coefficient} with $D=a$ gives $\Delta(H)=O(a)$ and
$\mathcal E_a(H)=O(a^3)$ by~\eqref{eq:canonical-cost-explicit}.
We need the leading term of the bound on $\mathcal E_a(H)$.
For the interpolation in Lemma~\ref{thm:coefficient} with $H_0=J^*$,
we have $f_r(1)=i_r(H)\leq i_r(J^*)=f_r(0)$. By the mean value theorem
$f_r'(t)\leq0$ for some $t\in(0,1)$. Since $f_{r-3}(t)>0$ and
$ra/n=o(1)$, the derivative estimate in Lemma~\ref{thm:coefficient} yields
$(\mathcal E_a(H)-\mathcal E_a(J^*))/3\leq o(a^3)$.
Substituting $b/a\to\beta$ and $m^*=O(a)$ into~\eqref{eq:canonical-cost-explicit},
we obtain
\begin{equation}\label{eq:cost-interior}
 \mathcal E_a(H)\leq\mathcal E_a(J^*)+o(a^3)
   =\bigl(\beta(1-\beta)^2+o(1)\bigr)a^3 .
\end{equation}
We next compare changes in $i_r(H)$ with the corresponding changes
in $h_r^*$. Write $K=i_{r-3}(J^*)$, $B=i_{r-2}(J^*)$ and
$U(i,j)=|N_H[i]\cup N_H[j]|$. By Lemma~\ref{thm:toggle}, inserting
or deleting $ij$ in $H$ changes $i_r(H)$ in absolute value by
$B-U(i,j)K+o(aK)$.

For every integer $e'$ with $|e'-e|=O(a)$ we have
\begin{equation}\label{eq:interior-increment}
 h_r^*(n,e')-h_r^*(n,e'-1)=B-(1+\beta)aK+o(aK).
\end{equation}
Indeed, $F_k(\ell)-F_k(\ell-1)=\Theta(a)$ whenever $\ell/a$ is
sufficiently close to $\beta\in(0,1)$. There are $\Omega(a)$ such
increments on each side of $b$, so both Tur\'an numbers are
$\Omega(a^2)$ edges away from $e$. As $|e'-e|=O(a)$, we have
$b^*(n,e')=b+O(1)$. Balancing the other $k-1$ parts after changing $b$
by $O(1)$ leaves all but $O(1)$ of their sizes unchanged. Hence the
canonical complement for $e'$ has maximum degree $O(a)$, and
\eqref{eq:clique-cost} bounds the contribution of its initial cliques
to $\mathcal E_a$ by $O(a^3)$. Each of the $O(a)$ added edges changes
$\mathcal E_a$ by $O(a)$, by~\eqref{eq:edge-insertion}.
By Lemma~\ref{lem:first-difference}, the increment in~\eqref{eq:interior-increment}
counts the independent $r$-sets lost on inserting an edge in this complement.
The closed neighbourhoods of its endpoints have union of size
$(1+\beta+o(1))a$ by~\eqref{eq:canonical-union}. Thus Lemma~\ref{thm:toggle} with $V=J^*$ proves~\eqref{eq:interior-increment}.

For each $n$-vertex graph $L$ with $t_{k-1}(n)<e(\overline L)\leq t_k(n)$,
put $\mathcal D(L)=i_r(L)-h_r^*(n,e(\overline L))$. The choice of $e$
and the extremality of $G$ imply
\[
 \mathcal D(L)\geq g_r(n,e(\overline L))-h_r^*(n,e(\overline L))
 \geq g_r(n,e)-h_r^*(n,e)=\mathcal D(H).
\]
Adding a nonedge $ij$ to $H$ decreases the number of edges of the
complement by one. Subtracting the loss of independent sets in
Lemma~\ref{thm:toggle} from the increment in~\eqref{eq:interior-increment},
we obtain
\[
 \mathcal D(H+ij)-\mathcal D(H)
 =\bigl(U(i,j)-(1+\beta)a\bigr)K+o(aK).
\]
For $ij\in E(H)$, deleting $ij$ reverses the sign of the main term,
since $N_H[i]\cup N_H[j]$ is unchanged. Neither operation can decrease
$\mathcal D(H)$. Thus
\begin{equation}\label{eq:interior-unions}
 \begin{aligned}
 U(i,j)&\leq (1+\beta+o(1))a &&(ij\in E(H)),\\
 U(i,j)&\geq (1+\beta-o(1))a &&(ij\notin E(H),\ i\ne j).
 \end{aligned}
\end{equation}
To locate the small class we also compare $H$ with graphs obtained by
changing the entire neighbourhood of a vertex. Fix $w\in V(H)$, put
$N=N_H(w)$ and write $d'(v)=d_{H-w}(v)$ for $v\ne w$.
For $T\subseteq V(H)\setminus\{w\}$ define
\[
 f(T)=\overline e_{H-w}(T)+\sum_{v\in T}\bigl(d'(v)-(1+\beta)a\bigr).
\]
We claim that
\begin{equation}\label{eq:neighbourhood-test}
 f(N)\leq f(T)+o(a^2)\qquad\text{whenever } |T|=O(a).
\end{equation}
To prove~\eqref{eq:neighbourhood-test}, replace $N$ by $T$ one vertex
at a time. If $T_0$ is the current neighbourhood and $v$ is added, then
\[
 f(T_0\cup\{v\})-f(T_0)
 =|T_0\setminus N_{H-w}(v)|+d'(v)-(1+\beta)a.
\]
The union of the closed neighbourhoods of $w$ and $v$ has size
$2+d'(v)+|T_0\setminus N_{H-w}(v)|$. The extra $2$ contributes
$2K=o(aK)$, so the change in $\mathcal D$ equals $K$ times the change
in $f$ up to $o(aK)$. The same estimate holds for a deletion by reversing
the insertion. Lemma~\ref{thm:toggle} and~\eqref{eq:interior-increment}
apply uniformly, since there are $O(a)$ changes and all degrees remain
$O(a)$. Summing over the changes and using the minimality of $\mathcal D(H)$,
we obtain $K(f(T)-f(N))+o(a^2K)\geq0$, proving~\eqref{eq:neighbourhood-test}.

\subsection{The minimum closed degree}

The canonical complement contains a clique of order $b$ with only
$O(a)$ edges leaving it. To locate the small class in $H$, we prove that
$\min_v\widehat d_v=(\beta+o(1))a$, where $\widehat d_v=|N_H[v]|$.

Let $P_v$ count the induced three-vertex paths in $H$ containing $v$.
These correspond to missing pairs in $N_H[v]$ and edges leaving $N_H[v]$,
according as $v$ is the middle vertex or an endpoint. Since $\sum_vP_v=3P(H)$
and $n/a\to\infty$, the estimate~\eqref{eq:cost-interior} implies that
all but $o(n)$ vertices satisfy $\widehat d_v=a+o(a)$ and $P_v=o(a^2)$,
with uniform errors. Indeed, for each fixed $\epsilon>0$, vertices with
$|\widehat d_v-a|>\epsilon a$ or $P_v>\epsilon a^2$ contribute
$\Omega_\epsilon(a^2)$ each to the sum of the degree terms and the $P_v$.
There are only $O_\epsilon(a)=o(n)$ such vertices.

For any $w$, choose a vertex $v\notin N_H[w]$ with
$\widehat d_v=a+o(a)$ and $P_v=o(a^2)$, possible since $\Delta(H)=o(n)$.
By~\eqref{eq:interior-unions},
$\widehat d_w+\widehat d_v\geq(1+\beta-o(1))a$, so
$\widehat d_w\geq(\beta-o(1))a$. Moreover, taking $T=N_H[v]$,
we have $\sum_{u\in T}d'(u)=|T|(|T|-1)+O(P_v)$. Hence for every $w$,
\begin{equation}\label{eq:neighbourhood-upper}
 f(N_H(w))\leq f(T)+o(a^2)=(-\beta+o(1))a^2
\end{equation}
by~\eqref{eq:neighbourhood-test}.

For the reverse bound, suppose along a subsequence that
$\widehat d_v\geq(\beta+\delta)a$ for every $v$, where $\delta>0$ is fixed.
We first show that any vertex $v$ with $\widehat d_v=a+o(a)$ and
$P_v=o(a^2)$ lies in a clique component. This will allow us to apply
the weighted inequality to the remaining $O(a)$ vertices.
Discard from $N_H[v]$ the vertices incident with more than $\sqrt{P_v+1}$
missing pairs inside $N_H[v]$ or edges leaving it. At most $2\sqrt{P_v+1}=o(a)$
vertices are discarded. The remaining set $A$ contains $v$, has size
$(1+o(1))a$ and each vertex of $A$ has $o(a)$ neighbours outside $A$.
Thus two vertices of $A$ have closed union of size at most $(1+o(1))a$
and are adjacent by~\eqref{eq:interior-unions}.

For $i\notin A$ adjacent to a vertex of $A$ put
$l=|N_H(i)\cap A|/a$ and $y=|N_H[i]\setminus A|/a$.
The edge bound in~\eqref{eq:interior-unions} gives $y\leq\beta+o(1)$.
To bound $f(N_H(i))$ from below, split $N_H(i)$ according to membership
in $A$. The closed degrees inside $A$ are $(1+o(1))a$ and those outside
are at least $(\beta+\delta)a$. Since only $o(a^2)$ edges leave $A$,
at least $(ly-o(1))a^2$ pairs between the two groups are missing.
Dividing by $a^2$ and using~\eqref{eq:neighbourhood-upper}, we obtain
\[
 -\beta+o(1)\geq-\beta l-(1-\delta)y+ly
             =-\beta+(\beta-y)(1-l)+\delta y .
\]
Since $l\leq1+o(1)$ and $y\leq\beta+o(1)$, we have $y=o(1)$ and
$l=1+o(1)$ uniformly. By~\eqref{eq:interior-unions}, all such vertices
are therefore complete to $A$ and pairwise adjacent. A vertex with no
neighbours in $A$ cannot be adjacent to any of them, as the closed
union would have size at least $(1+\beta+\delta-o(1))a$.
This proves that $v$ lies in a clique component.

Let $J$ be the union of the noncomplete components of $H$.
For some fixed $\epsilon>0$ we have
\begin{equation}\label{eq:nonclique-cost}
 (\widehat d_v/a-1)^2+P_v/a^2\geq\epsilon\qquad(v\in V(J)).
\end{equation}
Otherwise we could choose $v\in V(J)$ with $\widehat d_v=a+o(a)$ and
$P_v=o(a^2)$, forcing $v$ into a clique component. Thus $v(J)=O(a)$
by~\eqref{eq:cost-interior}, using $u^2\leq2u(u-1)+2$ for integers $u$ and
$\sum_vP_v=3P(H)$. If $J$ is empty, then $G\in\mathcal K$, contrary to
Theorem~\ref{thm:restricted}. Hence $v(J)\geq(\beta+\delta)a$.

To bound $\mathcal E_a(J)$ from below, we determine how much of the
residue of $H$ comes from its clique components. Put $C=\binom{a+1}{2}$
and $y_0=(1-\beta)^2$. As $H$ and $J^*$ have the same numbers of vertices
and edges, $h_a(H)=h_a(J^*)=\mathsf T_{a-b}+m^*$ by the calculation
leading to~\eqref{eq:canonical-cost}. In particular $h_a(H)/C\to y_0$.
For a clique component $K_s$, write $w_s=(a+1-s)(a-s)/2$.
By~\eqref{eq:clique-cost} its cost is $2sw_s$ and its residue is $w_s\bmod C$.
Sum over all clique components $K_s$ of $H$, counting each component
once. As $s\geq(\beta+\delta)a$ and $\mathcal E_a(J)\geq0$, we obtain
from~\eqref{eq:cost-interior}
\[
 (\beta+\delta)\frac{\sum_s w_s}{C}
 \leq\frac{\sum_s2sw_s}{2aC}
 \leq\frac{\mathcal E_a(H)}{2aC}\leq\beta y_0+o(1).
\]
Pass to a subsequence with $\sum_s w_s/C\to z$. Then $z<y_0$, so
$0<h_a(H)-\sum_s w_s<C$ eventually. Since $e(H)-av(H)$ is additive over
components, $h_a(J)\equiv h_a(H)-\sum_s w_s\pmod C$. Consequently
$h_a(J)=h_a(H)-\sum_s w_s$ and $h_a(J)/C\to y_0-z$.

We now apply the weighted inequality of Section~\ref{sec:weighted}
to $J$ with masses $\mu_i=1/a$. Put $d_i^\mu=\widehat d_i/a$,
$N=v(J)/a$, $B_J=\sum_i\mu_i d_i^\mu$ and $\kappa=\kappa_a(J)$.
Since $v(J)=O(a)$ and $e(J)=O(a^2)$, the integer $\kappa$ is bounded
and we may take it to be fixed along a subsequence.
As $a^2B_J=2e(J)+v(J)$ and $e(J)-av(J)=-\kappa C+h_a(J)$, the
argument of $\rho$ in~\eqref{eq:weighted-bound} is
\[
 y_J:=B_J-2N+\kappa
 =\frac{2h_a(J)+v(J)-\kappa a}{a^2}\longrightarrow y_0-z.
\]
Each induced path in $J$ contributes $1/a^3$ to the weighted path count.
Expanding the degree terms in~\eqref{eq:intro-cost} gives
\[
 \mathcal E=\frac{\mathcal E_a(J)}{a^3}+\frac{B_J-N}{a}.
\]
Subtracting the costs of the clique components from~\eqref{eq:cost-interior}
and applying~\eqref{eq:weighted-bound} to $J$, we obtain
\[
 \beta y_0\geq(\beta+\delta)z+\rho(y_0-z)\geq\beta y_0+\delta z,
\]
since $\rho(y)=y(1-\sqrt y)\geq\beta y$ on $[0,y_0]$.
It follows that $z=0$. Thus $\rho(y_J)\to\rho(y_0)=\beta y_0$ and
$\mathcal E\leq\beta y_0+o(1)$ by~\eqref{eq:cost-interior}.
Consequently $\Psi_{\mathrm w}=\mathcal E-\rho(y_J)=o(1)$.

The first derivatives of $\Psi_{\mathrm w}$ now determine $N$ and $B_J$
up to $o(1)$. Put $X=\sqrt{y_J}\to1-\beta$, $\beta'=1-X$ and
$a_i=d_i^\mu-\beta'\geq\delta/2$ for $i\in V(J)$. We apply
\eqref{eq:derivatives} with $\beta'$ in place of $\beta$.
The double integral in $g_i$, including the factor $1/2$, equals
$\overline e_H(N_H(i))/a^2$. The single integral sums over $N_H[i]$.
Omitting $i$ changes it by $O(1/a)$, and $d_{H-i}(j)=\widehat d_j-2$
for $j\in N_H(i)$. Since $\beta'=\beta+o(1)$, we therefore have
\[
 g_i=\frac{f(N_H(i))}{a^2}+\beta+o(1)\leq o(1)
\]
uniformly in $i$, by~\eqref{eq:neighbourhood-upper} with $w=i$.

To determine $\int g$, multiply all masses by $1\pm s$ for small $s>0$.
The second derivatives along these directions are uniformly bounded
since $N=O(1)$ and $y_J$ stays in a compact subinterval of $(0,1)$.
By~\eqref{eq:weighted-bound} and~\eqref{eq:derivatives},
\[
 0\leq\Psi_{\mathrm w}\pm3s\int g+O(s^2)
\]
for both signs. As $\Psi_{\mathrm w}=o(1)$, letting $a\to\infty$ and
then $s\downarrow0$ yields $\int g=o(1)$. The uniform upper bound on
$g_i$ also implies $\int |g|=2\int\max\{g,0\}-\int g=o(1)$.

Since $X$ is bounded away from zero, it follows from
\eqref{eq:weighted-g-sum} that $B_J-N=-\beta' X+o(1)$.
Subtracting $B_J-2N+\kappa=X^2$ and using $X+\beta'=1$, we obtain
\[
 N=\kappa-1+\beta+o(1),\qquad B_J=\kappa-1+\beta^2+o(1).
\]
As $J$ has a nonedge, \eqref{eq:interior-unions} implies
$N\geq1+\beta-o(1)$, so $\kappa\geq2$.
If $\kappa=2$, then $e(\overline J)/a^2=(N^2-B_J)/2\to\beta<(1+\beta)^2/4$.
Since $v(J)/a\to1+\beta$, we can replace $\overline J$ in $G$ by a
bipartite graph with the same numbers of vertices and edges. Every vertex
of $\overline J$ is adjacent in $G$ to every vertex outside $\overline J$,
so the replacement preserves the number of $r$-cliques meeting this block
in at most two vertices. A triangle in $\overline J$ would extend to an
$r$-clique, since there are $\Omega(n/a)$ clique components of $H$ outside
$J$ and $r=o(n/a)$. The replacement would then strictly decrease $N_r(G)$.
Hence $\overline J$ is triangle-free and $G\in\mathcal K$, contrary to
Theorem~\ref{thm:restricted}.

Suppose $\kappa\geq3$. We use the second derivatives to partition
$J$ into two sets of positive limiting mass with only $o(a^2)$ edges
between them. Theorem~\ref{thm:connected} used a positive semidefinite
Hessian at equality. Here $\Psi_{\mathrm w}$ need only tend to zero,
so we choose feasible perturbations whose negative entries are bounded
by a constant multiple of the corresponding masses.

Let $A$ be the adjacency matrix of $J$ with ones on the
diagonal, and let $U_{ij}$ be the mass of $N_J[i]\cup N_J[j]$. Put
\[
 H_{ij}=(1-A_{ij})(U_{ij}-1-\beta')_+,\qquad
 h_{ij}=\frac{H_{ij}}{a_i a_j},\qquad b_i=\sum_j A_{ij}a_j\mu_j .
\]
All $a_i,b_i$ are bounded above and away from zero since
$d_i^\mu\geq\beta+\delta$. For a nonedge $ij$,
\eqref{eq:interior-unions} implies $U_{ij}\geq1+\beta'-o(1)$.
Taking the positive part of $U_{ij}-1-\beta'$ therefore changes the
corresponding entry in~\eqref{eq:weighted-hessian} by $o(1)$.
Thus $\nabla^2\Psi_{\mathrm w}/3$ differs entrywise by $o(1)$ from
the matrix $Q$ with entries $Q_{ij}=a_i a_j/X-H_{ij}$.

The limits of $N,B_J,\mathcal E$ determine the limit of $\mathcal T$
by~\eqref{eq:weighted-triples}. Substituting in~\eqref{eq:integrals}
with $1+\beta'$ in place of $K$, we obtain
\[
 \iint H_{ij}
 \geq\iint (1-A_{ij})(U_{ij}-1-\beta')
 =(\kappa-1)(\kappa-2)(1-\beta)+o(1).
\]
Since $\kappa\geq3$, the integral is bounded away from zero.
As $N$ and the $a_i$ are bounded, we may choose $z\in V(J)$ such that
the column $p_i=h_{iz}$ satisfies $\int p\geq c_*$ for some fixed $c_*>0$.
The column vanishes on $N_J[z]$. To separate this neighbourhood from
vertices with large $p_i$, we show that $p_i$ is at most a weighted
average of $p$ over $N_J[i]$, up to $o(1)$. For $i,j\in V(J)$ define
\[
 d_i(j)=\frac{\mathbf 1_{\{j=i\}}}{a_i}-\frac{A_{ij}\mu_j}{b_i},
 \qquad P_{ij}=\frac{A_{ij}a_j\mu_j}{b_i}.
\]
Then $\sum_j a_jd_i(j)=0$ and $P$ is stochastic.

We estimate the mixed term of $Q$ in the directions $d_i$ and $e_z/a_z$,
where $e_z$ is the unit vector at $z$. For $0<\lambda<1$ put
$d=d_i+\lambda e_z/a_z$. Since the $a_i$ and $b_i$ are bounded away
from zero, there is a constant $C'$ such that $\|d\|_1\leq C'$ and
$d(j)\geq-C'\mu_j$ uniformly in $i,j,z,\lambda$.
Hence $\mu+sd$ is feasible for all sufficiently small positive $s$.
The third directional derivatives are bounded uniformly, as the polynomial terms
have bounded kernels and degree at most three, and the argument of $\rho$
stays in a compact subinterval of $(0,1)$.

Choose $\varepsilon>0$ tending to zero with
$\Psi_{\mathrm w},\int|g|,\max_i(g_i)_+\leq\varepsilon$.
The positive point masses in $d$ contribute at most $O(\varepsilon)$
to $\nabla\Psi_{\mathrm w}\cdot d$ and the neighbourhood term is
$O(\int|g|)$ in absolute value. Expanding $\Psi_{\mathrm w}(\mu+sd)\geq0$
to second order and dividing by $s^2/2$, we obtain
\[
 d^{\mathsf T}\nabla^2\Psi_{\mathrm w}\,d\geq
 -O\bigl(\varepsilon/s^2+\varepsilon/s+s\bigr).
\]
Taking $s=\varepsilon^{1/3}$, we obtain $d^{\mathsf T}Qd\geq-\zeta$
for some $\zeta>0$ tending to zero uniformly in $i,z,\lambda$, since
the entrywise error contributes at most $o(1)\|d\|_1^2$.

The relation $\sum_j a_jd_i(j)=0$ eliminates the rank-one term of $Q$
when one of the directions is $d_i$. Since $H_{ij}=0$ for $j\in N_J[i]$,
\[
 d_i^{\mathsf T}Qd_i
 =-\frac1{b_i^2}\sum_{j,l\in N_J[i]}\mu_j\mu_l H_{jl}\leq0 .
\]
For the mixed term, the definitions of $p$ and $P$ yield
\[
 \frac{d_i^{\mathsf T}Qe_z}{a_z}
 =-\frac{H_{iz}}{a_i a_z}+\sum_j\frac{A_{ij}\mu_jH_{jz}}{b_i a_z}
 =(Pp)_i-p_i.
\]
As $Q_{zz}/a_z^2=1/X$, expansion in $\lambda$ now gives
\[
 -\zeta\leq d^{\mathsf T}Qd
 \leq 2\lambda\bigl((Pp)_i-p_i\bigr)+\lambda^2/X .
\]
Taking $\lambda=\sqrt{\zeta}$ and dividing by $2\lambda$, we obtain
$p_i\leq(Pp)_i+o(1)$ uniformly in $i$.

To bound the variation of $p$ across edges, put $\pi_i=\mu_i a_i b_i$.
Since $\pi_iP_{ij}=\mu_i\mu_j A_{ij}a_i a_j$
is symmetric and $p_i$ is nonnegative and bounded,
\[
 \frac12\sum_{i,j}\pi_iP_{ij}(p_i-p_j)^2
 =\sum_i\pi_i p_i\bigl(p_i-(Pp)_i\bigr)=o(1).
\]
Indeed, the sum on the left is nonnegative and the sum on the right
is at most $o(1)\sum_i\pi_i p_i=o(1)$. As $a_i\geq\delta/2$, we have
$\iint A_{ij}(p_i-p_j)^2=o(1)$. By Cauchy--Schwarz and
$N=O(1)$, also $\iint A_{ij}|p_i-p_j|=o(1)$. Now $p$ vanishes
on $N_J[z]$, whose mass is at least $\beta+\delta$. As $\int p$
is bounded away from zero and $p$ is bounded,
we may choose $c_0>0$ such that $\{i:p_i>2c_0\}$ also has
mass bounded below. Put $S_t=\{i:p_i>t\}$. An edge $ij$ crosses this
partition only for $t$ between $p_i$ and $p_j$. Integrating over the
thresholds and counting each unordered edge once, we have
\[
 \int_{c_0}^{2c_0}\sum_{i\in S_t,\,j\notin S_t} A_{ij}\mu_i\mu_j\,dt
 \leq \frac12\iint A_{ij}|p_i-p_j|=o(1).
\]
Thus some $t$ gives a cut of weight $o(1)$ with both sides of mass
bounded away from zero.

Finally we show that this cut contradicts $\Psi_{\mathrm w}=o(1)$.
Deleting its crossing edges changes $B_J$ and $\mathcal E$ by $o(1)$,
since each affected term contains a crossing pair and $N=O(1)$.
Both sides have cost bounded away from zero. Indeed, integrate
\eqref{eq:nonclique-cost} over each side before deletion. Paths meeting
both sides have total weight $o(1)$ and each internal path contributes
three times, so the integral is at most three times the cost of the
side plus $o(1)$.

Pass to a subsequence on which the two costs converge to $c_1,c_2$
and the corresponding residues $B_i-2N_i$ modulo one converge to
$y_1,y_2\in[0,1]$, where $B_i,N_i$ refer to side $i$. Then
$c_1+c_2=\rho(y_0)$ and $y_1+y_2\equiv y_0\pmod 1$.
Strict concavity of $\rho$ on $[0,1]$ and $\rho(0)=0$ imply
$\rho(y_1)+\rho(y_2)\geq\rho(y_1+y_2)$ for $y_1+y_2\leq1$, strictly
if $y_1,y_2\in(0,1)$. For $y_1+y_2>1$, apply the same argument to
$\rho(1-y)$ at $1-y_1,1-y_2$. By~\eqref{eq:weighted-bound},
\[
 \rho(y_0)=c_1+c_2\geq\rho(y_1)+\rho(y_2)\geq\rho(y_0).
\]
Thus $\rho(y_i)=c_i>0$ for both $i$, forcing $y_1,y_2\in(0,1)$ and
contradicting strictness. This proves $\min_v\widehat d_v=(\beta+o(1))a$.

\subsection{Recovering the partition}

We use the minimum closed degree to locate $S$, then recover the large
classes from the remaining vertices. Choose $w$ with
$\widehat d_w=(\beta+o(1))a$ minimum and put $S_0=N_H[w]$.
For $u\in N_H(w)$ we have $d_{H-w}(u)=\widehat d_u-2$.
Using $|N_H(w)|=\beta a+o(a)$ in the definition of $f$, we obtain
\[
 f(N_H(w))=\overline e_H(S_0)-\beta a^2
            +\sum_{u\in N_H(w)}(\widehat d_u-\beta a)+o(a^2).
\]
By minimality of $\widehat d_w$, the negative terms in the sum
have total absolute value $o(a^2)$. Comparing with~\eqref{eq:neighbourhood-upper},
we conclude that
\[
 \overline e_H(S_0)=o(a^2),\qquad
 \sum_{u\in S_0}|\widehat d_u-\beta a|=o(a^2).
\]
Summing the degrees in $S_0$ and subtracting $2e(H[S_0])$, we obtain
$e_H(S_0,V(H)\setminus S_0)=o(a^2)$. Since $\Delta(H)=O(a)$, the degree
terms for $S_0$ contribute $(\beta(1-\beta)^2+o(1))a^3$ to $\mathcal E_a(H)$.
By~\eqref{eq:cost-interior},
\[
 P(H)+\sum_{u\notin S_0}(\widehat d_u-a)(\widehat d_u-a-1)=o(a^3).
\]

Call $v\notin S_0$ regular if $\widehat d_v=a+o(a)$, $P_v=o(a^2)$ and
$|N_H(v)\cap S_0|=o(a)$. The bounds on $P(H)$, the degree terms and the
edges leaving $S_0$ allow uniform tolerances tending to zero so slowly
that only $o(a)$ vertices outside $S_0$ are irregular. For regular $v$,
each vertex in $N_H[u]\mathbin{\triangle}N_H[v]$ forms an induced path
with $u,v$ whenever $u\in N_H(v)$. Each such path occurs at most twice, so
\[
 \sum_{u\in N_H(v)}|N_H[u]\mathbin{\triangle} N_H[v]|\leq 2P_v .
\]
If regular vertices $v,w$ have $\Omega(a)$ common neighbours, averaging
the two sums for $v$ and $w$ over those neighbours yields a common neighbour
$u$ with $|N_H[u]\triangle N_H[v]|+|N_H[u]\triangle N_H[w]|=o(a)$.
Hence $|N_H[v]\triangle N_H[w]|=o(a)$.
By~\eqref{eq:interior-unions}, adjacent regular vertices have at least
$(1-\beta-o(1))a$ common neighbours, whereas two distinct regular vertices
with closed neighbourhoods differing in $o(a)$ entries must be adjacent.
Thus if $v,w$ and $w,u$ are adjacent pairs of regular vertices,
then $|N_H[v]\triangle N_H[u]|=o(a)$, and $v,u$ are adjacent whenever
$v\ne u$. The regular vertices therefore induce disjoint cliques.
Each regular vertex has only $o(a)$ neighbours in $S_0$ and only $o(a)$
irregular neighbours outside $S_0$, so each clique has $a+o(a)$ vertices.

It remains to assign the exceptional vertices to classes.
Since $\overline e_H(S_0)=o(a^2)$ and only $o(a^2)$ edges leave $S_0$,
we may retain all but $o(a)$ of its vertices so that each retained vertex
has $o(a)$ nonneighbours in $S_0$ and $o(a)$ neighbours outside.
For an unassigned vertex $v$, let $t_i$ and $y$ be its numbers of neighbours
in the $i$th regular clique and in the retained set, respectively, divided
by $a$. Write $z=\sum_i t_i=O(1)$. Then $t_i\leq1+o(1)$ and
$y\leq\beta+o(1)$.

Apply~\eqref{eq:neighbourhood-upper} with $w=v$. After division by $a^2$,
the degree sum in $f(N_H(v))$ is at least $-\beta z-y-o(1)$, since
the closed degrees in the regular cliques and in the retained set are
$(1+o(1))a$ and $(\beta+o(1))a$, respectively. Pairs between different
groups contribute at least $zy+\sum_{i<j}t_it_j-o(1)$ to the normalised
number of missing pairs. Adding these lower bounds and comparing
with $-\beta+o(1)$, we obtain
\[
 (1-z)(\beta-y)+\sum_{i<j}t_it_j\leq o(1).
\]
We first deduce $z\leq1+o(1)$. Take independent events with
probabilities $\min\{t_i,1\}$. Since $z=O(1)$, truncating the $t_i$ at
one changes their sum by $o(1)$. The first two terms of
inclusion--exclusion bound the probability of the union from below
by $z-\sum_{i<j}t_it_j-o(1)$. Thus $\sum_{i<j}t_it_j\geq z-1-o(1)$,
which for $z\geq1$ yields $(1-\beta)(z-1)\leq o(1)$.

If $y\to\beta$, then $v$ misses only $o(a)$ vertices of the retained set.
On any subsequence with $y$ bounded away from $\beta$, the bound
$z\leq1+o(1)$ forces $z\to1$ and $\sum_{i<j}t_it_j=o(1)$. Since
$z\max_i t_i\geq\sum_i t_i^2=z^2-o(1)$, we have $\max_i t_i\to1$.
Thus every unassigned vertex has only $o(a)$ nonneighbours in some
group. Assign each to a group minimising this number.

Let $S$ be the resulting small class and $p'$ the number of large classes.
Then $s=|S|=b+o(a)$ and the large classes have sizes $x_i=a+o(a)$
for $1\leq i\leq p'$.
Every internal degree in $G$ is $o(a)$, and $H$ differs from the disjoint
union of the class cliques in $o(a^2)$ pairs. Indeed, no edge joins
distinct regular cliques, and the retained small group has $o(a^2)$
missing pairs and $o(a^2)$ edges to regular cliques. Each of the $o(a)$
newly assigned vertices contributes $O(a)$ further discrepancies since
both its degree in $H$ and the size of its class are $O(a)$.

To determine $p'$, replace each closed degree in a large class by its
class size. The total absolute change is $o(a^2)$, so the quadratic
degree sum changes by $o(a^3)$. The degree sum in~\eqref{eq:intro-cost}
outside $S_0$ is $o(a^3)$, and moving $o(a)$ vertices contributes $o(a^3)$.
As every large class has at least $a/2$ vertices,
$\sum_i(x_i-a)(x_i-a-1)=o(a^2)$.
With $C=\binom{a+1}2$, expand each $\binom{x_i}2$ as
$ax_i-C+(x_i-a)(x_i-a-1)/2$. Counting edges in the partition of $H$
and allowing for the $o(a^2)$ discrepancies, we obtain
\[
 e(H)=a(n-s)-p'C+\binom{s}{2}+o(a^2).
\]
In $J^*$ each large clique has size $a$ or $a+1$, so
$e(J^*)=a(n-b)-(k-1)C+\binom b2+m^*$. Since $s-b=o(a)$ and $m^*=O(a)$,
subtracting the two edge counts gives $(p'-k+1)C=o(a^2)$.
As $C=\Theta(a^2)$, the integer $p'-(k-1)$ tends to zero.
Thus $p'=k-1$ for all sufficiently large $a$.

Order the large classes $A_1,\ldots,A_{k-1}$ by size and use $m_i(v),M_i,M$
as in Lemma~\ref{thm:compare}. We verify its three hypotheses.
An edge of $H$ joining two large classes would have closed union of size
at least $(2-o(1))a$, contrary to~\eqref{eq:interior-unions}. For any internal
edge of $G$, the union in $H$ contains at least $(\beta-o(1))a$ vertices
outside its class, so one endpoint has at least $\beta a/3$ neighbours
there in $H$. This proves (i). If $m_i(v)>0$, take $u\in A_i$ adjacent to
$v$ in $H$. Since $N_H[u]\cup N_H[v]$ contains all but $o(a)$ vertices
of $S\cup A_i$, by~\eqref{eq:interior-unions} it contains only $o(a)$
other vertices. This proves (ii).

For (iii), pass to a subsequence with $M/a\to\infty$ or $M=O(a)$.
If $M/a\to\infty$, condition (iii) is vacuous and Lemma~\ref{thm:compare}
applies. Suppose therefore that $M=O(a)$. We first adjust $S$ to ensure
that no vertex of $S$ misses almost all of a large class in $G$.
Only $O(1)$ vertices $v\in S$ satisfy $\max_i m_i(v)\geq a/2$. Passing to
a further subsequence, we may assume that their number is fixed and that
each corresponding ratio $\max_i m_i(v)/a$ converges. Whenever this
limit is one, move $v$ into a class $A_i$ attaining the maximum.

Each moved vertex has $o(a)$ neighbours in $G$ in its new class.
As only $O(1)$ vertices move, all internal degrees remain $o(a)$ and
$M=O(a)$ still holds. An edge of $H$ between two large classes would
again contradict~\eqref{eq:interior-unions}. Reorder the classes by size.
The same argument using~\eqref{eq:interior-unions} proves (i) and (ii)
for the new partition. Since each remaining ratio has limit strictly
below one or is at most $1/2+o(1)$, there is a fixed $\rho>0$ such that
$m_i(v)\leq(1-\rho)a$ for every $v\in S$ and $i\in[k-1]$.

Finally, if $vw\in E(G[S])$, then $N_H[v]\cup N_H[w]$ contains at least
$a+b-o(a)$ vertices by~\eqref{eq:interior-unions}. At least $a-o(a)$
of these lie outside $S$. By (ii) and the bound on $m_i$, each endpoint
has at most $(1-\rho)a+o(a)$ neighbours outside $S$ in $H$. Hence
each has at least $\rho a-o(a)$ such neighbours. Taking
$\delta=\min\{\beta/3,\rho/2\}$ proves (iii) while preserving (i).
Lemma~\ref{thm:compare} now contradicts our choice of $G$.
\end{proof}

\section{The exact minimum for a fixed Tur\'an index}\label{sec:fixed}

For fixed $k\geq r\geq4$, we prove that $g_r(n,e)=h_r^*(n,e)$ and
determine all extremal graphs for sufficiently large $n$. The stability
theorem for clique densities supplies an approximate partition of an
extremal graph. To apply Lemma~\ref{thm:balanced} or Lemma~\ref{thm:compare},
we need to control the neighbours of each vertex in the parts of
this partition.

\subsection{Density and stability}

When the edge density stays bounded away from the lower endpoint
$1-1/(k-1)$, we use stability to obtain a partition of $G$ from an
estimate on $N_r(G)$. We first express the lower bound
in~\eqref{eq:finite-density-bound} in terms of the part sizes
so that we can compare it with $h_r^*(n,e)$.
For $x>0$ and $(1-1/(k-1))x^2/2<y\leq(1-1/k)x^2/2$, let $A\geq B>0$
satisfy $(k-1)A+B=x$ and $E_2(A^{[k-1]},B)=y$. Taking $a=A/x$ and $b=B/x$
in~\eqref{eq:continuous-clique-count}, we obtain
\[
 \Phi(x,y):=E_r(A^{[k-1]},B)=\frac{x^r}{r!}\phi_r(2y/x^2).
\]

\begin{theorem}[\cite{KLPS, Reiher}]\label{thm:density}
Fix $k\geq r\geq4$ and suppose $(1-1/(k-1))n^2/2<e\leq t_k(n)$.
Let $A\geq B>0$ satisfy $(k-1)A+B=n$ and $E_2(A^{[k-1]},B)=e$.
Every $(n,e)$-graph $G$ satisfies $N_r(G)\geq\Phi(n,e)$.
Suppose $n\to\infty$, $B/A\to\beta\in(0,1]$ and $N_r(G)=\Phi(n,e)+o(n^r)$. By changing $o(n^2)$
adjacencies we can obtain a graph consisting of $k-2$ independent parts of size $A+o(n)$ and a
triangle-free block of size $A+B+o(n)$ with $AB+o(n^2)$ edges. All edges between distinct parts
and between each part and the block are present. If $\beta=1$, we can obtain $T_k(n)$.
\end{theorem}

\begin{proof}
The inequality follows from~\eqref{eq:finite-density-bound}.
To deduce the stability assertion from the graphon characterisation
in~\cite{KLPS}, we use compactness and continuity in the cut distance
(see~\cite{LovaszGraphLimits}).
A graphon is a symmetric measurable function $W:[0,1]^2\to[0,1]$.
Its clique density is
\[
 t(K_r,W)=\int_{[0,1]^r}\prod_{1\leq i<j\leq r}W(x_i,x_j)\,dx_1\cdots dx_r.
\]
A graph $G$ on $n$ vertices is represented by the step graphon $W_G$ obtained from
its adjacency matrix using $n$ equal intervals. Thus $t(K_r,W_G)=r!N_r(G)/n^r$,
the clique density used in~\eqref{eq:clique-density-function}.

For an integrable function $U:[0,1]^2\to\mathbb R$, the cut norm of $U$
is defined by
\[
 \|U\|_{\square}=\sup_{S,T\subseteq[0,1]}
       \left|\int_{S\times T}U(x,y)\,dx\,dy\right|,
\]
where the supremum is taken over all pairs of measurable subsets $S,T$
of $[0,1]$. The cut distance between two graphons is the infimum of the
cut norm of their difference over measure-preserving relabellings.

From any subsequence we may extract a further subsequence along which
$W_G$ converges in cut distance to a graphon $W$. Since $B/A\to\beta$
and $(k-1)A+B=n$, the edge density $2e/n^2$ has a limit, denoted by $p_0$.
By continuity of clique densities and the assumption on $N_r(G)$,
\[
 t(K_2,W)=p_0,\qquad
 t(K_r,W)=\lim_{n\to\infty}\frac{r!N_r(G)}{n^r}=\phi_r(p_0).
\]
Thus $W$ minimises the $K_r$-density at edge density $p_0$.
As $\beta>0$ and $k\geq r$, we have $p_0>1-1/(r-1)$.
If $\beta=1$, then $W$ is the balanced complete $k$-partite graphon
by~\cite[Lemma~2.9]{KLPS}. For $0<\beta<1$, it follows from
\cite[Definition~1.3 and Theorem~1.6]{KLPS} that $W$ consists of $k-2$
independent parts and a triangle-free block of the stated limiting
proportions, with all edges between distinct parts and between each
part and the block.

We transfer the partition of $W$ to $G$ as in~\cite[Lemma~2.12 and
Section~2.4]{KLPS}. Relabel $W_G$ so that $\|W_G-W\|_\square=o(1)$.
Let $P,Q$ be parts of the partition of $W$, possibly with $P=Q$.
Whenever $W$ is identically zero or one on $P\times Q$,
$W_G-W$ has constant sign on that rectangle. Hence the integral
of $|W_G-W|$ over each such rectangle is $o(1)$.
Assign each vertex independently to a part of $W$ with probability
equal to the fraction of its relabelled vertex set in that part.
Each class size has expectation $n$ times the corresponding measure
and variance $O(n)$. For distinct vertices, independence bounds the
expected number of pairs violating a prescribed adjacency by $n^2$
times the sum of the integrals over these rectangles. Since $k$ is
fixed, this expectation is $o(n^2)$. By Chebyshev's and Markov's
inequalities, there is a partition with all class sizes within $o(n)$
of their expectations and only $o(n^2)$ pairs to correct.
When $\beta=1$, moving $o(n)$ vertices to balance the classes costs
only $o(n^2)$ further changes and yields $T_k(n)$.

Suppose now that $0<\beta<1$. Subtracting the edges outside the block
from the new edge count $e+o(n^2)$ leaves $AB+o(n^2)$ edges in the
block. To see that the block has few triangles, put $y=(A^{[k-2]})$.
The number of $r$-cliques meeting the block in at most two vertices is
\[
 E_r(y)+(A+B)E_{r-1}(y)+AB E_{r-2}(y)+o(n^r)
 =\Phi(n,e)+o(n^r).
\]
Since changing $o(n^2)$ pairs affects only $o(n^r)$ copies of $K_r$,
there are $o(n^r)$ further $r$-cliques. Each triangle in the block
extends to an $r$-clique through $r-3$ distinct independent parts in
$\Omega(n^{r-3})$ ways, and each such clique determines its triangle.
The block therefore contains $o(n^3)$ triangles. By the triangle
removal lemma~\cite{Fox}, deleting $o(n^2)$ edges makes it triangle-free.
Since every subsequence admits such a further subsequence,
the stability assertion holds along the original sequence.
\end{proof}

\begin{theorem}\label{thm:fixed}
For fixed $k\geq r\geq4$ and all sufficiently large $n$, every $e$ with
$t_{k-1}(n)<e\leq t_k(n)$ satisfies $g_r(n,e)=h_r^*(n,e)$. The extremal
graphs are precisely the members of $\mathcal H_1^*\cup\mathcal H_2^*$.
\end{theorem}

\begin{proof}
Suppose that the theorem fails along a sequence with $n\to\infty$.
As in the proof of Theorem~\ref{thm:growing}, for each $n$ choose $e$
maximising $h_r^*(n,e)-g_r(n,e)$ over $t_{k-1}(n)<e\leq t_k(n)$.
If the maximum is zero, choose $e$ for which the classification fails.
Since every member of $\mathcal H_1^*\cup\mathcal H_2^*$ has
$h_r^*(n,e)$ copies of $K_r$ by Theorem~\ref{thm:restricted}, in either
case there is a minimiser $G\notin\mathcal H_1^*\cup\mathcal H_2^*$.
By Lov\'asz and Simonovits~\cite{LS2} (see also~\cite[Theorem~1.3]{LPS}),
there is an $\eta=\eta(k,r)>0$ such that every minimiser with
$0<e-t_{k-1}(n)\leq\eta n^2$ belongs to $\mathcal K$ or is $k$-partite.
Both possibilities contradict the choice of $G$ by Theorem~\ref{thm:restricted}
and Lemma~\ref{thm:multipartite}. Thus $e-t_{k-1}(n)>\eta n^2$ and
$e-1$ lies in the same Tur\'an interval.

Put $p=k-1$. Since $t_p(n)=(1-1/p)n^2/2+O(1)$, we have
$e>(1-1/p)n^2/2$ for large $n$. Let $A,B$ be as in
Theorem~\ref{thm:density}. If $B=o(n)$, then $A=n/p+o(n)$ and
$e=E_2(A^{[p]},B)=t_p(n)+o(n^2)$, contrary to the choice of $\eta$.
Passing to a subsequence, we may therefore assume $B/A\to\beta\in(0,1]$.
All estimates for individual vertices and pairs below are uniform,
since otherwise we could choose a sequence of exceptions.

To apply Theorem~\ref{thm:density} to $G$, we first compare the canonical
part sizes with $A$ and $B$. For $0\leq s\leq n/k$, the value of $E_2$
when the last part has size $s$ and the first $p$ parts have equal
size $(n-s)/p$ is
\[
 f(s)=s(n-s)+\frac{p-1}{2p}(n-s)^2.
\]
When $s$ is an integer, rounding the first $p$ coordinates to balanced
integers reduces $E_2$ by half the sum of the squared rounding errors.
This sum is at most $p/4$. Hence $f(s)-p/8\leq F_k(s)\leq f(s)$.
Since $f$ is increasing on $[0,n/k]$ and $f(B)=e\leq F_k(b^*)$,
we have $b^*\geq B$.

For the reverse estimate, note that
\[
 f(B+t)-e=(A-B)t-\frac{k}{2p}t^2.
\]
If $A-B$ exceeds a sufficiently large constant depending on $k$, then
$s=\lceil B\rceil+1\leq n/k$ since $n/k-B=p(A-B)/k$.
Taking $t=s-B\in[1,2)$, we obtain $f(s)\geq e+p/8$, so $F_k(s)\geq e$
and $b^*\leq s$. Otherwise $b^*\leq n/k=B+O(1)$. Thus $b^*=B+O(1)$.
As the other $p$ part sizes are balanced, $a_i^*=A+O(1)$ for
$i\in[p]$, and~\eqref{EQ:bound-m*} yields $m^*=O(n)$.

We next estimate the change in the clique count due to rounding.
Let $y_0=(A^{[p]},B)$, $y=(a_1^*,\ldots,a_p^*,b^*)$ and
$\lambda=\binom{k-2}{r-2}A^{r-2}$. For any $z\in\mathbb R^k$
and distinct $i,j\in[k]$,
\[
 (\partial_i-\partial_j)(E_r-\lambda E_2)(z)
 =(z_j-z_i)\bigl(E_{r-2}(z_{\widehat i\widehat j})-\lambda\bigr).
\]
At $z=y_0$, either $z_i=z_j$ or the remaining $k-2$ coordinates all
equal $A$. Hence the partial derivatives of $E_r-\lambda E_2$ at
$y_0$ are equal. Since the coordinates of $y-y_0$ sum to zero, the
linear term in the Taylor expansion of $E_r-\lambda E_2$ vanishes.
The second derivatives along the segment from $y_0$ to $y$ are
$O_k(n^{r-2})$. Recalling that $E_2(y)-E_2(y_0)=m^*$, we obtain
\[
 E_r(y)-\Phi(n,e)=\lambda m^*+O_k(n^{r-2}).
\]
By Theorem~\ref{thm:restricted}, the $m^*$ deletions reduce $E_r(y)$ by
$m^*E_{r-2}(a_1^*,\ldots,a_{k-2}^*)=\lambda m^*+O_k(n^{r-2})$.
Thus the terms $\lambda m^*$ cancel. Since $G$ is extremal,
Theorem~\ref{thm:density} now yields
\begin{equation}\label{eq:fixed-approx}
 0\leq N_r(G)-\Phi(n,e)\leq h_r^*(n,e)-\Phi(n,e)=O_k(n^{r-2}).
\end{equation}
In particular, $N_r(G)=\Phi(n,e)+o(n^r)$, as required for stability.

To refine the partition supplied by stability, we need bounds for
individual pairs of vertices. For distinct $u,v$, let $c_r(u,v)$ count
the $(r-2)$-cliques in their common neighbourhood. We claim that
\begin{equation}\label{eq:pair-counts}
 \begin{aligned}
 c_r(u,v)&\leq\lambda+o(n^{r-2}) &&(uv\in E(G)),\\
 c_r(u,v)&\geq\lambda-o(n^{r-2}) &&(uv\notin E(G),\ e<t_k(n)).
 \end{aligned}
\end{equation}
Suppose $uv\in E(G)$. Deleting $uv$ destroys exactly $c_r(u,v)$
copies of $K_r$. Since $N_r(G-uv)\geq g_r(n,e-1)$ and $e$ maximises
$h_r^*(n,e)-g_r(n,e)$, we have
\[
 c_r(u,v)\leq g_r(n,e)-g_r(n,e-1)\leq h_r^*(n,e)-h_r^*(n,e-1).
\]
If $uv\notin E(G)$ and $e<t_k(n)$, adding $uv$ creates $c_r(u,v)$
copies of $K_r$. Since $N_r(G+uv)\geq g_r(n,e+1)$, the maximality
of $h_r^*(n,e)-g_r(n,e)$ now yields
\[
 c_r(u,v)\geq g_r(n,e+1)-g_r(n,e)\geq h_r^*(n,e+1)-h_r^*(n,e).
\]
By Lemma~\ref{lem:first-difference}, both differences of canonical
counts are $\lambda+O_k(n^{r-3})$, since the large canonical part
sizes are $A+O(1)$ and change by at most one when the number of
edges increases by one. This proves~\eqref{eq:pair-counts}.

When $\beta<1$, we also need a bound on the number $c_r(v)$ of
$r$-cliques containing a given vertex $v$. We claim that
\begin{equation}\label{eq:fixed-vertex}
 c_r(v)\leq E_{r-1}(A^{[p]})+\lambda(d_G(v)-pA)+O(n^{r-2}).
\end{equation}
To prove~\eqref{eq:fixed-vertex}, we compare $G$ with $G-v$.
As $0<\beta<1$, both $e/n^2$ and $(e-d_G(v))/(n-1)^2$ lie in a compact
subinterval of $\bigl((1-1/p)/2,(1-1/k)/2\bigr)$ for large $n$.
Thus Theorem~\ref{thm:density} applies to $G-v$. Together
with~\eqref{eq:fixed-approx}, it yields
\[
 c_r(v)=N_r(G)-N_r(G-v)
 \leq\Phi(n,e)-\Phi(n-1,e-d_G(v))+O(n^{r-2}).
\]
The partial derivatives of $E_r-\lambda E_2$ at $y_0$ have common value
$E_{r-1}(A^{[p]})-\lambda pA$, as seen from the last coordinate.
Along the family $(A^{[p]},B)$, the coordinate sum is $n$ and $E_2=e$.
Taking differentials at $y_0$, we obtain
\[
 d\Phi=\bigl(E_{r-1}(A^{[p]})-\lambda pA\bigr)\,dn+\lambda\,de.
\]
Since $\Phi(n,e)=n^r\Phi(1,e/n^2)$ and $d_G(v)=O(n)$, the second-order
error in the Taylor expansion at $(n,e)$ is $O(n^{r-2})$. Substituting
the first-order terms in the bound for $c_r(v)$ proves~\eqref{eq:fixed-vertex}.

\subsection{Nearly balanced partitions at the upper endpoint}

Suppose that $\beta=1$. By Theorem~\ref{thm:density}, changing $o(n^2)$
adjacencies in $G$ yields $T_k(n)$. To apply Lemma~\ref{thm:balanced},
we need control of the internal degrees and of the missing crossing
edges at the endpoints of each internal edge.

Choose a partition $V_1,\ldots,V_k$ maximising the number of crossing
edges, and order the parts so that $x_i=|V_i|$ satisfies
$x_1\leq\cdots\leq x_k$. The partition supplied by
Theorem~\ref{thm:density} has at least $t_k(n)-o(n^2)$ crossing edges.
Thus $E_2(x)\geq t_k(n)-o(n^2)$ for $x=(x_1,\ldots,x_k)$, and
\[
 \sum_{i=1}^k(x_i-n/k)^2=(1-1/k)n^2-2E_2(x)=o(n^2).
\]
In particular, $x_i=n/k+o(n)$ for every $i\in[k]$. Since both $e$
and $E_2(x)$ are at most $t_k(n)$, the numbers $J$ of internal edges
and $M$ of missing crossing edges are both $o(n^2)$.

Let $b(v)$ be the internal degree of $v$. We first prove that
$\max_v b(v)=o(n)$. Otherwise choose $v\in V_i$ with $b(v)=\Omega(n)$
and pass to a subsequence on which $d_G(v,V_j)/(n/k)\to z_j$ for each
$j\in[k]$. Moving $v$ from $V_i$ to any other part cannot increase
the number of crossing edges, so $z_j\geq z_i>0$ for all $j\in[k]$.

Among all possible neighbourhoods of $v$ of size $d_G(v)$, the set
$N_G(v)$ must minimise the number of $(r-1)$-cliques, since changing
the edges incident with $v$ affects only $r$-cliques containing $v$.
For any $y\in[0,1]^k$ with $\sum_j y_j=\sum_j z_j$, we can choose
a set of $d_G(v)$ vertices other than $v$ containing $y_j n/k+o(n)$
vertices of $V_j$ for each $j$. Its number of $(r-1)$-cliques is
\[
 (n/k)^{r-1}E_{r-1}(y)+o(n^{r-1}),
\]
since the $J+M$ pairs on which $G$ differs from the complete
$k$-partite graph affect at most $O((J+M)n^{r-3})$ such cliques.
Consequently $z=(z_1,\ldots,z_k)$ minimises $E_{r-1}$ subject to
the prescribed coordinate sum.

If $z_j<1$ for some $j\ne i$, transferring a small positive amount
from $z_i$ to $z_j$ decreases their product while preserving their sum.
The coefficient $E_{r-3}(z_{\widehat i\widehat j})$ of their product
is positive because every coordinate is positive. This contradicts
minimality, so $z_j=1$ for every $j\ne i$.
As $J+M=o(n^2)$, all but $o(n)$ vertices are incident with $o(n)$
internal edges and missing crossing edges. Choose such a vertex $u$
among the internal neighbours of $v$. Counting extensions through
$r-2$ distinct classes other than $V_i$, we obtain
\[
 c_r(u,v)\geq\Bigl(\binom{k-1}{r-2}-o(1)\Bigr)(n/k)^{r-2},
\]
contrary to~\eqref{eq:pair-counts}, since $A\sim n/k$ and
$\binom{k-1}{r-2}>\binom{k-2}{r-2}$. This proves $\max_v b(v)=o(n)$.

We next show that there exists a fixed $\delta>0$ such that every
internal edge in $V_i$ has an endpoint $u$ missing at least $\delta n$
neighbours in some $V_j$ with $j\ne i$. Indeed, if both endpoints miss
fewer than $\delta n$ neighbours in each of the other parts, they have
at least $n/k-2\delta n-o(n)$ common neighbours in each such part.
Choosing vertices in $r-2$ distinct parts and excluding the choices
containing a missing crossing edge, we obtain at least
\[
 \left(\binom{k-1}{r-2}-O_k(\delta)-o(1)\right)(n/k)^{r-2}
\]
extensions. For sufficiently small $\delta$ this contradicts
the upper bound in~\eqref{eq:pair-counts}.

To use the lower bound in~\eqref{eq:pair-counts}, we must exclude
$e=t_k(n)$. At most $2M/(\delta n)$ vertices are incident with
at least $\delta n$ missing crossing edges. Since every internal
edge has such an endpoint,
\[
 J\leq \frac{2M}{\delta n}\max_v b(v)=o(1)M .
\]
If $e=t_k(n)$, then $J-M=t_k(n)-E_2(x)\geq0$, forcing $J=M=0$.
Lemma~\ref{thm:multipartite} would then contradict the choice of $G$.
Hence $e<t_k(n)$ and both bounds in~\eqref{eq:pair-counts} apply.

Fix an internal edge in $V_i$ and choose $u$ and $V_j$ as above.
To apply Lemma~\ref{thm:balanced}, it remains to show that all
nonneighbours of $u$ outside $V_i$ lie in $V_j$. Suppose that
$uw$ is missing with $w\in V_\ell$ and $\ell\notin\{i,j\}$.
The bound on internal degrees implies that $u,w$ have only $o(n)$
common neighbours in $V_i\cup V_\ell$. Hence $o(n^{r-2})$ extensions
meet either part. Extensions repeating a part contribute at most
$O(Jn^{r-4})=o(n^{r-2})$.

For each choice of $r-2$ of the remaining $k-2$ parts, there are at most
$(n/k)^{r-2}+o(n^{r-2})$ choices of vertices. Whenever $V_j$ is among
the chosen parts, at least $\delta n$ vertices of $V_j$ are unavailable.
Consequently
\[
 c_r(u,w)\leq
 \binom{k-2}{r-2}(n/k)^{r-2}
 -\binom{k-3}{r-3}\delta n(n/k)^{r-3}+o(n^{r-2}).
\]
Since $\lambda=\binom{k-2}{r-2}(n/k)^{r-2}+o(n^{r-2})$, this contradicts
the lower bound in~\eqref{eq:pair-counts}. The partition therefore
satisfies the hypotheses of Lemma~\ref{thm:balanced} with $\bar a=n/k$,
contradicting the choice of $G$.

\subsection{The partition at interior densities}

Suppose that $0<\beta<1$. To apply Lemma~\ref{thm:compare}, we need
$k-1$ large classes and one smaller class. By Theorem~\ref{thm:density},
changing $o(n^2)$ adjacencies in $G$ produces $d=k-2$ independent
classes of size $A+o(n)$ and a triangle-free block $U$ on
$(1+\beta+o(1))A$ vertices with $(\beta+o(1))A^2$ edges, with all
crossing edges present. We first prove that changing $o(n^2)$
adjacencies in $U$ yields a complete bipartite graph with parts of
sizes $A+o(n)$ and $B+o(n)$. This will provide the two remaining
classes. Put $L=\binom{d}{r-2}$, so that $\lambda=LA^{r-2}$.

Suppose otherwise and pass to a subsequence on which the required number
of changes is $\Omega(n^2)$. We claim that no set $Z\subseteq V(U)$
of size at least $A-o(n)$ spans $o(n^2)$ edges.
Indeed, let $T=V(U)\setminus Z$ and let $m$ count the missing pairs
between $Z$ and $T$. For each edge of $U[T]$ its endpoints have disjoint
neighbourhoods in $Z$ and hence miss at least $|Z|$ vertices of $Z$
in total. Each missing pair is counted at most $|T|$ times, so
$|Z|e(U[T])\leq|T|m$. Thus, if $e(U[Z])=o(n^2)$, then
\[
 e(U)\leq |Z||T|-(1-|T|/|Z|)m+o(n^2).
\]
As $|T|\leq\beta A+o(n)$ and $\beta<1$, the product $|Z||T|$ is at
most $\beta A^2+o(n^2)$, with equality to this order only for
$|Z|=A+o(n)$. Since $1-|T|/|Z|\geq1-\beta-o(1)$, comparing with
$e(U)$ forces $|Z|=A+o(n)$ and $m=o(n^2)$. Then $e(U[T])=o(n^2)$
as well. Deleting the edges inside $Z$ and $T$ and adding the $m$
missing pairs between them would give the required complete bipartite
graph, a contradiction. Since every neighbourhood in $U$ is independent,
we conclude that $\Delta(U)\leq(1-\varepsilon)A$ for some fixed
$0<\varepsilon<1$.

Under this degree bound, we use~\eqref{eq:fixed-vertex} to determine how
the neighbours of each vertex are distributed among the $d$ classes and
the block. Denote the independent classes by $C_1,\ldots,C_d$.
For any sequence of vertices $v$, let $W=N_G(v)\cap V(U)$. Passing
to a subsequence on which the limits exist, put
\[
 w_i=\lim\frac{d_G(v,C_i)}{A}\quad(i\in[d]),\qquad
 z=\lim\frac{|W|}{A},\qquad f=\lim\frac{e(U[W])}{A^2}.
\]
Write $w=(w_1,\ldots,w_d)$. Removing $V(U)\setminus W$
destroys at most $\Delta(U)|V(U)\setminus W|$ edges, so
\[
 0\leq z\leq1+\beta,\qquad
 \beta\geq f\geq\beta-(1-\varepsilon)(1+\beta-z).
\]
We count the $(r-1)$-cliques on the fixed vertex set $N_G(v)$
after the $o(n^2)$ changes from Theorem~\ref{thm:density}. These changes
affect only $o(n^{r-1})$ such cliques. Since $U$ is triangle-free,
a clique meets $U$ in zero, one or two vertices. Accordingly,
\[
 \lim\frac{c_r(v)}{A^{r-1}}
 = E_{r-1}(w)+zE_{r-2}(w)+fE_{r-3}(w).
\]
As $d_G(v)/A\to\sum_{i=1}^d w_i+z$, dividing~\eqref{eq:fixed-vertex}
by $A^{r-1}$ and using $p=d+1$ yields $F(w)\leq0$, where
\[
 F(w)=E_{r-1}(w)+zE_{r-2}(w)+fE_{r-3}(w)
       -L\Bigl(\sum_{i=1}^d w_i+z-d\Bigr)-\binom{d}{r-1}.
\]

To determine the possible values of $w$, we first evaluate $F$ on
$\{0,1\}^d$ with $z,f$ fixed. At the all-ones vector,
$F$ equals $\binom{d}{r-3}f$. At a vector with exactly one zero, $F$ equals
\[
 \binom{d-1}{r-3}(1-z+f)\geq
 \binom{d-1}{r-3}\varepsilon(1+\beta-z),
\]
by the lower bound on $f$. If at least two coordinates are zero,
changing one zero to one strictly decreases $F$. Indeed, since
$z\leq1+\beta$ and $f\leq\beta$, the change in $F$ is at most
\[
 \binom{d-2}{r-2}+(1+\beta)\binom{d-2}{r-3}
 +\beta\binom{d-2}{r-4}-L
 =-(1-\beta)\binom{d-1}{r-3}<0.
\]
Hence $F$ is nonnegative on $\{0,1\}^d$ and strictly positive at
every vector with at least two zeros.

Let $\xi_1,\ldots,\xi_d$ be independent Bernoulli variables with
means $w_1,\ldots,w_d$, respectively, and put $\xi=(\xi_1,\ldots,\xi_d)$.
Since $F$ is affine in each coordinate separately,
$\mathbb E F(\xi)=F(w)\leq0$. Thus $F$ vanishes on the support of $\xi$.
If the all-ones vector belongs to the support, then $f=0$ and the
lower bound on $f$ implies $z\leq1-\varepsilon\beta/(1-\varepsilon)$.
A vector with one zero, on the other hand, requires $z=1+\beta$.
The two types cannot occur together. Moreover, if two distinct vectors
with one zero belonged to the support, independence would put a vector
with two zeros in the support. Thus the support consists of a single
vector, which must equal $w$.

We now assign the vertices of $G$ to parts according to these two
possibilities for $w$. For each vertex $v$, choose the vector in
$\{0,1\}^d$ with at most one zero closest to
$(d_G(v,C_i)/A)_{i\in[d]}$. Assign $v$ to the block for the all-ones
vector and to class $i$ for the vector with a zero at $i$.
The distances tend to zero uniformly by the subsequence argument.
All but $o(n)$ vertices are incident with $o(n)$ changed pairs and
therefore stay in their original parts. Moving $o(n)$ vertices changes
each neighbourhood size by $o(n)$. Hence every vertex has only $o(n)$
nonneighbours outside its part, and the internal degrees in the $d$
classes are $o(n)$.

The new block has $\beta A^2+o(n^2)$ edges. By the bounds on $z$
and $f$ for the all-ones vector, its maximum internal degree is at most
$(1-\varepsilon')A$ for some fixed $\varepsilon'>0$, and every
neighbourhood within the block spans $o(n^2)$ edges.
The block differs in $o(n^2)$ pairs from the triangle-free graph
obtained by restricting $U$ and adding isolated vertices for the new
members. Hence $(r-2)$-cliques using at least three block vertices contribute
only $o(n^{r-2})$ choices.

Since $\beta<1$, we have $e<t_k(n)$ for large $n$. We claim that
all crossing edges of $G$ are present. Suppose first that $uv$ is
missing between two of the $d$ classes. Up to $o(n^{r-2})$ exceptions,
an extension avoids the two endpoint classes, uses at most one vertex
from each other class and contains at most two block vertices. Hence
\[
 \frac{c_r(u,v)}{A^{r-2}}\leq
 \binom{d-2}{r-2}+(1+\beta)\binom{d-2}{r-3}
 +\beta\binom{d-2}{r-4}+o(1).
\]
The sum of the three leading terms is $L-(1-\beta)\binom{d-1}{r-3}$,
contrary to the lower bound in~\eqref{eq:pair-counts}.

If $uv$ is missing between a class and the block, the common neighbours
in the block lie in a neighbourhood of size at most $(1-\varepsilon')A$
spanning $o(n^2)$ edges. Thus
\[
 \frac{c_r(u,v)}{A^{r-2}}\leq
 \binom{d-1}{r-2}+(1-\varepsilon')\binom{d-1}{r-3}+o(1)
 =L-\varepsilon'\binom{d-1}{r-3}+o(1),
\]
again contradicting~\eqref{eq:pair-counts}. With all crossing edges
present, an internal edge in one of the $d$ classes has at least
\[
 \left(\binom{d-1}{r-2}+(1+\beta)\binom{d-1}{r-3}+o(1)\right)A^{r-2}
\]
extensions using at most one block vertex. The coefficient of $A^{r-2}$
tends to $L+\beta\binom{d-1}{r-3}>L$, contrary to the upper bound
in~\eqref{eq:pair-counts}. Thus all $d$ classes are independent in $G$.

It remains to show that the new block is triangle-free. Since
$(1+\beta)^2/4>\beta$, we can replace it by a bipartite graph on
the same vertices with the same number of edges. This preserves the
number of $r$-cliques using at most two block vertices and eliminates
all others. Any triangle in the block would extend through $r-3$
independent classes, so the replacement would strictly decrease
$N_r(G)$. Hence $G\in\mathcal K$, contrary to
Theorem~\ref{thm:restricted} and the choice of $G$.

This contradiction proves that $U$ can be made complete bipartite
by changing $o(n^2)$ pairs. Consequently $G$ differs in $o(n^2)$ pairs
from a complete multipartite graph with $p=k-1$ classes of size $A+o(n)$
and one of size $B+o(n)$. To apply Lemma~\ref{thm:compare}, we first
refine the partition so that every internal degree is $o(n)$.

For an arbitrary sequence of
vertices, pass to a subsequence along which the neighbourhood sizes
divided by $A$ converge in each part. Denote the limits for the large
classes by $w=(w_1,\ldots,w_p)\in[0,1]^p$ and the limit for the small
class by $z\in[0,\beta]$. Counting $(r-1)$-cliques in the neighbourhood
according to whether they use the small class, we obtain
from~\eqref{eq:fixed-vertex}
\[
 E_{r-1}(w)+zE_{r-2}(w)-L\Bigl(\sum_{i=1}^p w_i+z\Bigr)
       \leq \binom{d}{r-1}-Ld.
\]
At a vector in $\{0,1\}^p$ with one zero, equality holds. At the
all-ones vector the excess over $\binom{d}{r-1}-Ld$ is $z\binom d{r-3}$.
If at least two coordinates are zero, changing one zero to one
decreases the left-hand side by at least $(1-\beta)\binom{d-1}{r-3}$.
Taking independent Bernoulli variables with means $w_i$ as before,
we conclude that equality holds at every vector in their joint support.
By independence, two coordinates with means less than one would
both vanish with positive probability. Hence at least $p-1$ of the
means equal one. If $z>0$, the all-ones vector is excluded from the
support, so the remaining mean must be zero.

Thus every vertex has $o(n)$ neighbours in some part, uniformly over
all vertices. Assign each vertex to a part where it has fewest neighbours,
retaining its original part in case of a tie whenever possible.
Only $o(n)$ vertices move, since all others are incident with $o(n)$ edits.
The resulting parts $A_1,\ldots,A_p,S$ have internal degrees $o(n)$
and sizes $x_i=|A_i|=A+o(n)$ for $i\in[p]$ and $s=|S|=B+o(n)$.
Order the large classes so that $x_1\leq\cdots\leq x_p$.

We next prove that the large classes are pairwise completely joined.
If $uv$ is missing between two large classes, then $o(n^{r-2})$
extensions use a vertex in either endpoint class or two vertices
from the same class, by the internal degree bound. Counting the
remaining extensions through the other $k-3$ large classes and $S$,
we obtain
\[
 c_r(u,v)\leq\lambda-(A-B)\binom{k-3}{r-3}A^{r-3}+o(n^{r-2}).
\]
Since $A-B=\Theta(n)$, this contradicts~\eqref{eq:pair-counts}.

For $v\in S$ and $i\in[p]$, put $m_i(v)=|A_i\setminus N_G(v)|$ and
$M=\sum_{v\in S}\sum_i m_i(v)=o(n^2)$. If $m_i(v)\geq\delta n$
for some fixed $\delta>0$, then $v$ is complete to every other large
class. Indeed, for a nonedge from $v$ to $A_j$ with $j\ne i$, at least
$\delta n$ choices in $A_i$ are excluded. This leaves at most
$\lambda-\Omega(n^{r-2})$ extensions, contrary to~\eqref{eq:pair-counts}.
We call $i$ the index of such a vertex $v$.

Before checking the conditions of Lemma~\ref{thm:compare}, we adjust
the partition to ensure the first bound in~(iii) when $M=O(n)$.
Pass to a subsequence on which $M/n$ is bounded or tends to infinity.
In the latter case no adjustment is needed.

Suppose $M=O(n)$. Only $O(1)$ vertices $v\in S$ have $m_i(v)\geq A/2$
for some $i$. Pass to a further subsequence fixing their number,
their indices and the limits of $m_i(v)/A$. Move each such vertex
with limit one into $A_i$. It has $o(n)$ neighbours there, so
internal degrees remain $o(n)$. The class sizes change by $O(1)$
and $M$ remains $O(n)$. The estimate for $c_r(u,v)$ between large
classes still applies, even if both vertices have moved. Thus these
classes remain completely joined. Reorder them and update $m_i(v)$
and $M$. Applying~\eqref{eq:pair-counts} to the new partition as before,
we find that if $m_i(v)\geq\delta n$ for some fixed $\delta>0$, then
$v$ is complete to every other large class.
Among the vertices retained in $S$, those with
$m_i(v)\geq A/2$ before the moves all have limiting ratios less than
one. Since there are only $O(1)$ such vertices, some fixed $\rho>0$
satisfies
\[
 m_i(v)\leq(1-\rho)A\qquad(v\in S,\ i\in[p]).
\]

In both cases we now verify conditions~(i) and~(ii) of
Lemma~\ref{thm:compare} with $a=a_p^*=A+O(1)$ and $b=b^*=B+O(1)$.
Fix a sufficiently small $\delta>0$. If both endpoints of an edge
in $A_i$ miss fewer than $\delta n$ neighbours in $S$, they have
$\Omega(n)$ common neighbours there since $B=\Theta(n)$.
The other $p-1$ large classes alone yield $\lambda+o(n^{r-2})$
extensions. Those using one common neighbour in $S$ and $r-3$ of
these large classes yield $\Omega(n^{r-2})$ more, since the $M$
missing crossing edges exclude only $O(Mn^{r-4})=o(n^{r-2})$ choices.
This contradicts~\eqref{eq:pair-counts}.

Similarly, if both endpoints of an edge in $G[S]$ miss fewer than
$\delta n$ neighbours in each large class, the large classes alone
yield at least
\[
 \left(\binom p{r-2}-O_k(\delta)-o(1)\right)A^{r-2}
\]
extensions. As $\binom p{r-2}>L$, this again contradicts
\eqref{eq:pair-counts}. This proves~(i). For~(ii), if $m_i(v)>0$,
then $m_j(v)=o(n)$ for every $j\ne i$, since otherwise the property
of the index $j$ would force $m_i(v)=0$. As $p$ is fixed,
$\sum_{j\ne i}m_j(v)=o(n)=o(a)$, proving~(ii).

When $M=O(n)$, the bound $m_i(v)\leq(1-\rho)A$ proves the first part
of~(iii) after decreasing $\rho$ if necessary. It remains to find a
fixed $\delta'>0$ such that each endpoint of every edge in $G[S]$
misses at least $\delta'a$ neighbours outside $S$. Otherwise, along a
subsequence there is an edge $uv$ of $G[S]$ for which $u$ misses only
$o(n)$ neighbours in the large classes. By~(i),
$\sum_j m_j(v)\geq\delta a$, so $m_i(v)\geq\delta a/p$ for some $i$.
Since $p$ is fixed and $a=\Theta(n)$, the vertex $v$ has index $i$.
Thus $v$ has at least $\rho A/2$
neighbours in $A_i$ and is complete to every other large class.
Counting extensions of $uv$ through the large classes other than
$A_i$ yields $\lambda+o(n^{r-2})$ choices. Using one common
neighbour in $A_i$ yields $\Omega(n^{r-2})$ more, contrary
to~\eqref{eq:pair-counts}. Hence after decreasing $\delta$, both
endpoints miss at least $\delta a$ neighbours outside $S$.
Lemma~\ref{thm:compare} now contradicts the choice of $G$.
\end{proof}

For fixed $r\geq4$ and $\varepsilon>0$, Theorem~\ref{thm:fixed} covers
$t_{r-1}(n)<e\leq(1-\varepsilon)\binom n2$ for large $n$, since
$t_j(n)>(1-\varepsilon)\binom n2$ for any fixed $j>1/\varepsilon$ and large $n$.
\begin{proof}[Proof of Theorem~\ref{thm:main}]
Part~\ref{thm:main:i} follows from Theorem~\ref{thm:residue}
and Corollary~\ref{thm:components}.

Suppose that no absolute constant $c>0$ satisfies~\ref{thm:main:ii}.
For each integer $j\geq1$, choose a counterexample with $c=1/j$.
Then $k\geq jr\geq4j$ and $r/k\to0$. Passing to a subsequence, we may
assume that $n/k$ is bounded or tends to infinity.
Proposition~\ref{thm:bounded} excludes the first case. In the second,
both $r/k$ and $k/n$ tend to zero, so Theorem~\ref{thm:growing}
applies for all sufficiently large $j$, again a contradiction.

For fixed $r\geq4$, part~\ref{thm:main:ii} covers $k\geq r/c$.
Only finitely many indices $r\leq k<r/c$ remain. Taking the largest
threshold for $n$ in Theorem~\ref{thm:fixed} over these indices
proves~\ref{thm:main:iii}.
\end{proof}

\section*{Acknowledgments}
J.~H. was supported by the National Key R\&D Program of China (No.~2023YFA1010202).

\section*{AI Use Declaration}
Generative AI tools were used to assist in checking calculations,
literature searches, and revising the mathematical exposition and language
of this manuscript. In particular, they assisted in formulating and
explaining the degree-based triangle identity~\eqref{eq:intro-triangle-defect}
and its derivation in the introduction, and in explaining the relationship
between the arithmetic structural inequality and the logarithmic coefficients
in the introduction. They also assisted in auditing proof steps,
checking the arithmetic inequality and connected equality cases by
small-graph enumeration, and supplementing several estimates and
finite-partition rounding arguments. The authors take full responsibility
for the mathematical content, correctness, and accuracy of the references.

\bibliographystyle{abbrv}
\bibliography{Minimum_Clique_Counts}

@article {Erdos,
    AUTHOR = {Erd\H{o}s, Paul},
     TITLE = {Some theorems on graphs},
   JOURNAL = {Riveon Lematematika},
  FJOURNAL = {Riveon Lematematika},
    VOLUME = {9},
      YEAR = {1955},
     PAGES = {13--17},
  LANGUAGE = {Hebrew},
   MRCLASS = {54.0X},
  MRNUMBER = {81469},
MRREVIEWER = {T.\ S.\ Motzkin},
}

@article {Fox,
    AUTHOR = {Fox, Jacob},
     TITLE = {A new proof of the graph removal lemma},
   JOURNAL = {Ann. of Math. (2)},
  FJOURNAL = {Annals of Mathematics. Second Series},
    VOLUME = {174},
      YEAR = {2011},
    NUMBER = {1},
     PAGES = {561--579},
      ISSN = {0003-486X,1939-8980},
   MRCLASS = {05C35 (11B75)},
  MRNUMBER = {2811609},
MRREVIEWER = {G\'abor\ N.\ S\'ark\"ozy},
       DOI = {10.4007/annals.2011.174.1.17},
       URL = {https://doi.org/10.4007/annals.2011.174.1.17},
}

@article {KLPS,
    AUTHOR = {Kim, Jaehoon and Liu, Hong and Pikhurko, Oleg and Sharifzadeh,
              Maryam},
     TITLE = {Asymptotic structure for the clique density theorem},
   JOURNAL = {Discrete Anal.},
  FJOURNAL = {Discrete Analysis},
      YEAR = {2020},
       EID = {19},
      NOTE = {Paper No.~19, 26~pp.},
      ISSN = {2397-3129},
   MRCLASS = {05C35 (28A35)},
  MRNUMBER = {4196784},
MRREVIEWER = {Ko-Wei\ Lih},
       DOI = {10.19086/da.18559},
       URL = {https://doi.org/10.19086/da.18559},
}

@article {LPS,
    AUTHOR = {Liu, Hong and Pikhurko, Oleg and Staden, Katherine},
     TITLE = {The exact minimum number of triangles in graphs with given
              order and size},
   JOURNAL = {Forum Math. Pi},
  FJOURNAL = {Forum of Mathematics. Pi},
    VOLUME = {8},
      YEAR = {2020},
     PAGES = {e8},
      NOTE = {144~pp.},
      ISSN = {2050-5086},
   MRCLASS = {05C35},
  MRNUMBER = {4089395},
MRREVIEWER = {Xihe\ Li},
       DOI = {10.1017/fmp.2020.7},
       URL = {https://doi.org/10.1017/fmp.2020.7},
}

@misc {LLWW,
    AUTHOR = {Li, Jiaao and Li, Xinyuan and Wang, Yan and Wang, Zhouningxin},
     TITLE = {A local clique density theorem in {$H$}-free graphs},
HOWPUBLISHED = {\href{https://arxiv.org/abs/2608.18663}{arXiv:2608.18663}},
      YEAR = {2026},
    EPRINT = {2608.18663},
ARCHIVEPREFIX = {arXiv},
PRIMARYCLASS = {math.CO},
}

@misc {LLZ,
    AUTHOR = {Li, Heng and Liu, Hong and Zhang, Yixiao},
     TITLE = {A higher-order clique density theorem},
HOWPUBLISHED = {\href{https://arxiv.org/abs/2607.06545}{arXiv:2607.06545}},
      YEAR = {2026},
    EPRINT = {2607.06545},
ARCHIVEPREFIX = {arXiv},
PRIMARYCLASS = {math.CO},
}

@misc {MWZ,
    AUTHOR = {Ma, Jie and Wang, Tianhen and Zhu, Tianming},
     TITLE = {On clique-to-clique densities},
HOWPUBLISHED = {\href{https://arxiv.org/abs/2606.31967}{arXiv:2606.31967}},
      YEAR = {2026},
    EPRINT = {2606.31967},
ARCHIVEPREFIX = {arXiv},
PRIMARYCLASS = {math.CO},
}

@article {LP,
    AUTHOR = {Liu, Xizhi and Pikhurko, Oleg},
     TITLE = {A note on extremal constructions for the
              {Erd\H{o}s--Rademacher} problem},
   JOURNAL = {Combin. Probab. Comput.},
  FJOURNAL = {Combinatorics, Probability and Computing},
    VOLUME = {34},
      YEAR = {2025},
    NUMBER = {1},
     PAGES = {52--62},
      ISSN = {0963-5483,1469-2163},
   MRCLASS = {05C35},
  MRNUMBER = {4837031},
MRREVIEWER = {W.\ G.\ Brown},
       DOI = {10.1017/S0963548324000269},
       URL = {https://doi.org/10.1017/S0963548324000269},
}

@inproceedings {LS1,
    AUTHOR = {Lov\'asz, L\'aszl\'o and Simonovits, Mikl\'os},
     TITLE = {On the number of complete subgraphs of a graph},
 BOOKTITLE = {Proceedings of the {F}ifth {B}ritish {C}ombinatorial
              {C}onference ({U}niv. {A}berdeen, {A}berdeen, 1975)},
    SERIES = {Congress. Numer.},
    NUMBER = {XV},
     PAGES = {431--441},
 PUBLISHER = {Utilitas Math.},
   ADDRESS = {Winnipeg, MB},
      YEAR = {1976},
   MRCLASS = {05C30},
  MRNUMBER = {392664},
MRREVIEWER = {J.\ W.\ Moon},
}

@incollection {LS2,
    AUTHOR = {Lov\'asz, L\'aszl\'o and Simonovits, Mikl\'os},
     TITLE = {On the number of complete subgraphs of a graph. {II}},
 BOOKTITLE = {Studies in {P}ure {M}athematics},
     PAGES = {459--495},
 PUBLISHER = {Birkh\"auser},
   ADDRESS = {Basel},
      YEAR = {1983},
      ISBN = {3-7643-1288-2},
   MRCLASS = {05C35},
  MRNUMBER = {820244},
MRREVIEWER = {J.\ W.\ Moon},
}

@article {Nikiforov,
    AUTHOR = {Nikiforov, V.},
     TITLE = {The number of cliques in graphs of given order and size},
   JOURNAL = {Trans. Amer. Math. Soc.},
  FJOURNAL = {Transactions of the American Mathematical Society},
    VOLUME = {363},
      YEAR = {2011},
    NUMBER = {3},
     PAGES = {1599--1618},
      ISSN = {0002-9947,1088-6850},
   MRCLASS = {05C30 (05C69)},
  MRNUMBER = {2737279},
       DOI = {10.1090/S0002-9947-2010-05189-X},
       URL = {https://doi.org/10.1090/S0002-9947-2010-05189-X},
}

@article {PR,
    AUTHOR = {Pikhurko, Oleg and Razborov, Alexander},
     TITLE = {Asymptotic structure of graphs with the minimum number of
              triangles},
   JOURNAL = {Combin. Probab. Comput.},
  FJOURNAL = {Combinatorics, Probability and Computing},
    VOLUME = {26},
      YEAR = {2017},
    NUMBER = {1},
     PAGES = {138--160},
      ISSN = {0963-5483,1469-2163},
   MRCLASS = {05C35},
  MRNUMBER = {3579594},
MRREVIEWER = {Michael\ J.\ Ferrara},
       DOI = {10.1017/S0963548316000110},
       URL = {https://doi.org/10.1017/S0963548316000110},
}

@article {Razborov,
    AUTHOR = {Razborov, Alexander A.},
     TITLE = {On the minimal density of triangles in graphs},
   JOURNAL = {Combin. Probab. Comput.},
  FJOURNAL = {Combinatorics, Probability and Computing},
    VOLUME = {17},
      YEAR = {2008},
    NUMBER = {4},
     PAGES = {603--618},
      ISSN = {0963-5483,1469-2163},
   MRCLASS = {05C35},
  MRNUMBER = {2433944},
MRREVIEWER = {Peter\ D.\ Johnson, Jr.},
       DOI = {10.1017/S0963548308009085},
       URL = {https://doi.org/10.1017/S0963548308009085},
}

@article {Reiher,
    AUTHOR = {Reiher, Christian},
     TITLE = {The clique density theorem},
   JOURNAL = {Ann. of Math. (2)},
  FJOURNAL = {Annals of Mathematics. Second Series},
    VOLUME = {184},
      YEAR = {2016},
    NUMBER = {3},
     PAGES = {683--707},
      ISSN = {0003-486X,1939-8980},
   MRCLASS = {05C35 (05C69 05E15)},
  MRNUMBER = {3549620},
MRREVIEWER = {Jerrold\ W.\ Grossman},
       DOI = {10.4007/annals.2016.184.3.1},
       URL = {https://doi.org/10.4007/annals.2016.184.3.1},
}

@article {Turan,
    AUTHOR = {Tur\'an, Paul},
     TITLE = {Egy gr\'afelm\'eleti sz\'els{\H{o}}\'ert\'ek feladatr\'ol},
   JOURNAL = {Mat. Fiz. Lapok},
  FJOURNAL = {Matematikai \'es Fizikai Lapok},
    VOLUME = {48},
      YEAR = {1941},
     PAGES = {436--452},
  LANGUAGE = {Hungarian},
      ISSN = {0302-7317},
   MRCLASS = {56.0X},
  MRNUMBER = {18405},
MRREVIEWER = {P.\ Erd\H{o}s},
       URL = {https://real-j.mtak.hu/7297/},
}

@article {Goodman,
    AUTHOR = {Goodman, A. W.},
     TITLE = {On sets of acquaintances and strangers at any party},
   JOURNAL = {Amer. Math. Monthly},
    VOLUME = {66},
      YEAR = {1959},
    NUMBER = {9},
     PAGES = {778--783},
  MRNUMBER = {107610},
       DOI = {10.2307/2310464},
       URL = {https://doi.org/10.2307/2310464},
}

@article {NordhausStewart,
    AUTHOR = {Nordhaus, E. A. and Stewart, B. M.},
     TITLE = {Triangles in an ordinary graph},
   JOURNAL = {Canad. J. Math.},
    VOLUME = {15},
      YEAR = {1963},
     PAGES = {33--41},
  MRNUMBER = {151957},
       DOI = {10.4153/CJM-1963-004-7},
       URL = {https://doi.org/10.4153/CJM-1963-004-7},
}

@inproceedings {Bollobas,
    AUTHOR = {Bollob\'as, B\'ela},
     TITLE = {Relations between sets of complete subgraphs},
 BOOKTITLE = {Proceedings of the {F}ifth {B}ritish {C}ombinatorial
              {C}onference ({U}niv. {A}berdeen, {A}berdeen, 1975)},
    SERIES = {Congress. Numer.},
    NUMBER = {XV},
     PAGES = {79--84},
 PUBLISHER = {Utilitas Math.},
   ADDRESS = {Winnipeg, MB},
      YEAR = {1976},
  MRNUMBER = {396327},
}

@article {Mubayi,
    AUTHOR = {Mubayi, Dhruv},
     TITLE = {Counting substructures {I}: Color critical graphs},
   JOURNAL = {Adv. Math.},
    VOLUME = {225},
      YEAR = {2010},
    NUMBER = {5},
     PAGES = {2731--2740},
       DOI = {10.1016/j.aim.2010.05.013},
       URL = {https://doi.org/10.1016/j.aim.2010.05.013},
}

@article {PY,
    AUTHOR = {Pikhurko, Oleg and Yilma, Zelealem B.},
     TITLE = {Supersaturation problem for color-critical graphs},
   JOURNAL = {J. Combin. Theory Ser. B},
    VOLUME = {123},
      YEAR = {2017},
     PAGES = {148--185},
       DOI = {10.1016/j.jctb.2016.12.001},
       URL = {https://doi.org/10.1016/j.jctb.2016.12.001},
}

@article {CR,
    AUTHOR = {Cutler, Jonathan and Radcliffe, A. J.},
     TITLE = {Extremal problems for independent set enumeration},
   JOURNAL = {Electron. J. Combin.},
    VOLUME = {18},
      YEAR = {2011},
    NUMBER = {1},
     PAGES = {P169},
       DOI = {10.37236/656},
       URL = {https://doi.org/10.37236/656},
}

@article {SS,
    AUTHOR = {Scott, Alexander D. and Sokal, Alan D.},
     TITLE = {The repulsive lattice gas, the independent-set polynomial,
              and the {Lov\'asz} local lemma},
   JOURNAL = {J. Stat. Phys.},
    VOLUME = {118},
      YEAR = {2005},
    NUMBER = {5-6},
     PAGES = {1151--1261},
       DOI = {10.1007/s10955-004-2055-4},
       URL = {https://doi.org/10.1007/s10955-004-2055-4},
}

@article {PatelRegts,
    AUTHOR = {Patel, Viresh and Regts, Guus},
     TITLE = {Deterministic polynomial-time approximation algorithms
              for partition functions and graph polynomials},
   JOURNAL = {SIAM J. Comput.},
    VOLUME = {46},
      YEAR = {2017},
    NUMBER = {6},
     PAGES = {1893--1919},
       DOI = {10.1137/16M1101003},
       URL = {https://doi.org/10.1137/16M1101003},
}

@book {LovaszGraphLimits,
    AUTHOR = {Lov\'asz, L\'aszl\'o},
     TITLE = {Large Networks and Graph Limits},
    SERIES = {American Mathematical Society Colloquium Publications},
    VOLUME = {60},
 PUBLISHER = {American Mathematical Society},
   ADDRESS = {Providence, RI},
      YEAR = {2012},
      ISBN = {978-0-8218-9085-1},
  MRNUMBER = {3012035},
       DOI = {10.1090/coll/060},
       URL = {https://doi.org/10.1090/coll/060},
}
\end{document}